\documentclass[a4paper,11pt,reqno]{amsart}
\usepackage[margin=2.5cm]{geometry}

\usepackage{amsmath,amssymb,amsthm}
\usepackage{mathrsfs}
\usepackage{indentfirst,color}
\usepackage[colorlinks,citecolor=red,linkcolor=blue,urlcolor=cyan]{hyperref}
\usepackage{graphicx}
\usepackage{tikz,tikz-cd}
\usepackage{bm}

\theoremstyle{plain}%
\newtheorem{theorem}{Theorem}[section]%
\newtheorem{conjecture}[theorem]{Conjecture}%
\newtheorem{proposition}[theorem]{Proposition}%
\newtheorem{lemma}[theorem]{Lemma}%
\newtheorem{question}[theorem]{Question}%

\theoremstyle{definition}%
\newtheorem{remark}[theorem]{Remark}%
\newtheorem{example}[theorem]{Example}%

\makeatletter
\newsavebox{\@brx}
\newcommand{\llangle}[1][]{\savebox{\@brx}{\(\m@th{#1\langle}\)}%
    \mathopen{\copy\@brx\kern-0.5\wd\@brx\usebox{\@brx}}}
\newcommand{\rrangle}[1][]{\savebox{\@brx}{\(\m@th{#1\rangle}\)}%
    \mathclose{\copy\@brx\kern-0.5\wd\@brx\usebox{\@brx}}}
\makeatother

\newcommand{\Vol}{{\operatorname{Vol}}}%
\newcommand{\supp}{\operatorname{supp}}%
\newcommand{\loc}{\textup{loc}}%
\newcommand{\Pic}{\textup{Pic}}%
\newcommand{\Bl}{\textup{Bl}}%
\newcommand{\lc}{\textup{lc}}%
\newcommand{\Res}{\textup{Res}}%
\newcommand{\Ker}{{\operatorname{Ker}}}%
\newcommand{\codim}{{\operatorname{codim}}}%
\newcommand{\sgn}{\textup{sgn}}%

\newcommand{\inner}[1]{\langle#1\rangle}%
\renewcommand{\bar}[1]{\overline{#1}}%
\newcommand{\ddbar}{i\partial\bar{\partial}}%

\renewcommand{\leq}{\leqslant}%
\renewcommand{\geq}{\geqslant}%

\numberwithin{equation}{section}

\begin{document}

\title[An injectivity theorem for lc pairs]{An injectivity theorem for log canonical pairs}

\author[Chenghao Qing]{Chenghao Qing}
\address{Chenghao Qing: Yau Mathematical Sciences Center, Tsinghua University, Beijing 100084, China.}
\email{qingchenghao@amss.ac.cn}

\author[Hongzhao Sun]{Hongzhao Sun}
\address{Hongzhao Sun: School of Mathematical Sciences, Peking University, Beijing, 100871, China.}
\email{sunhongzhao@amss.ac.cn}

\author[Xiangyu Zhou]{Xiangyu Zhou}
\address{Xiangyu Zhou: Institute of Mathematics, Academy of Mathematics and Systems Science, Chinese Academy of Sciences, Beijing 100190, China.}
\email{xyzhou@math.ac.cn}

\date{}

\thanks{The first author was supported by the China Postdoctoral Science Foundation (No. 2025M773087).
The third author was supported by National Key R\&D Program of China (No. 2021YFA1003100) and by the National Natural Science Foundation of China (No. 12288201).}

\begin{abstract}
    In this paper, we establish an injectivity theorem for log canonical pairs with multiplier ideal sheaves on holomorphically convex K\"ahler manifolds. 
    This gives an answer to a question posed by Cao and P\u{a}un.
    We give a counterexample to Cao-P\u{a}un's question, showing that their condition alone does not ensure injectivity, and introduce new natural condition to ensure the truth of their question.
\end{abstract}



\maketitle

\section{Introduction}

Vanishing theorem and injectivity theorem play an important role in higher dimensional algebraic geometry. 
In this paper, we study the injectivity theorem from the viewpoint of several complex variables and complex differential geometry.

It is significant to study singularities in several complex variables and complex geometry. 
A holomorphic line bundle is said to be pseudo-effective if it admits a singular Hermitian metric with semi-positive curvature current.
In this paper, we obtain an injectivity theorem for log canonical pairs with multiplier ideal sheaves of singular metrics. 
We deal with singularities of Hermitian metrics and log canonical pairs simultaneously. 
In particular, we use analytic methods to consider log canonical singularities in algebraic geometry.
One of our motivations is Cao--P\u{a}un's injectivity conjecture (\cite[Question 1.3]{CP23}). 
\\

Let us first recall some definitions.

Let $X$ be a complex manifold.
A singular Hermitian metric $h$ on a holomorphic line bundle $L\to X$ is simply a Hermitian metric which can be expressed locally as
$e^{-\varphi_U}$ on $U$ such that $\varphi_U$ is $L^1_\loc$, where
$U\subset X$ is a local coordinate chart such that $L|_U\simeq U\times\mathbb{C}.$
It has a well-defined curvature current $i\Theta_{L,h}:=\ddbar\varphi_U.$ We also use the notation $i\Theta_h(L)$ in this paper.

If $\varphi$ is a quasi-plurisubharmonic (quasi-psh for short) function on $X$, the multiplier ideal sheaf $\mathcal{I}(\varphi)$ is the ideal subsheaf of $\mathcal{O}_X$ defined by
$$\mathcal{I}(\varphi)_x=\{f\in\mathcal{O}_{X,x}~|~\exists\ U\ni x\  \text{such that}\ \int_U|f|^2e^{-\varphi}d\lambda<+\infty  \},$$
where $U$ is an open coordinate neighborhood of $x$ and $d\lambda$ is the Lebesgue measure in $\mathbb{C}^n.$

A singular Hermitian metric $h$ on $L$ satisfying $i\Theta_{L,h}\geq\gamma$ in the sense of currents, for some smooth real $(1,1)$-form $\gamma$, determines a well-defined multiplier ideal sheaf $\mathcal{I}(h)$ on $X$.
This sheaf is coherent by \cite{Nad90}.\\

We now state Fujino's conjecture here, which can be seen as the smooth version of Cao--P\u{a}un's conjecture.

\begin{conjecture}[See \cite{Fuj17}]
    Let $X$ be a compact K\"{a}hler manifold of dimension $n$ and
    $D=\sum_{j=1}^{N}D_j$ a reduced divisor on $X$ with simple normal crossings (SNC for short).
    Suppose that $F$ is a semi-positive holomorphic line bundle and
    $s$ is a nonzero holomorphic section of $F^m$ on $X$ such that $s^{-1}(0)$ contains no log canonical (lc for short) centers (i.e. an irreducible component of $D_{i_1}\cap\cdots\cap D_{i_k}$) of the lc pair $(X,D)$.
    Then, the multiplication map induced by $\otimes s$
    $$ \otimes s: H^q(X, K_X\otimes D\otimes F)\longrightarrow
    H^q(X, K_X\otimes D\otimes F^{m+1})$$
    is injective for every $q\geq 0.$
\end{conjecture}

A full solution of Fujino's conjecture was given by Cao-P\u{a}un in \cite{CP23} (see \cite{CCM23} for a different proof given by Chan-Choi-Matsumura).
Both approaches rely on the Hodge decomposition and $L^2$ theory.
According to \cite[Remark 3.4.3]{CCM23}, Fujino's conjecture also holds when the Hermitian metric has neat analytic singularities with some additional assumptions (see \cite{CC23} for the purely log terminal case).
Their results were generalized to holomorphically convex K\"ahler manifolds in \cite{CCM24}.
For singular Hermitian metrics with arbitrary singularities, Cao and P\u{a}un proposed the following question in \cite{CP23}.

\begin{question}[See \cite{CP23}]\label{Conj:CP}
    Let $X$ be a compact K\"ahler manifold of dimension $n$ and
    $D$ a reduced divisor on $X$ with simple normal crossings.
    Suppose that $F$ is a holomorphic line bundle on $X$,
    endowed with a possibly singular metric $h$  such that $i\Theta_{F,h}\geq 0$.
    Assume that
    \begin{align}\label{Condition: S}
        \mathcal{I}(h)=\mathcal{I}(hg_0^{1-\varepsilon}) \text{ for all } \varepsilon\in(0,1), \tag{S}
    \end{align}
    where $g_0$ is the metric induced by the canonical section $s_D$ of $D$.
    
    Let $s$ be a nonzero holomorphic section of $F^m$ for some $m\in\mathbb{N}$ such that $\sup_X|s|_{h^m}<+\infty$ 
    and $s^{-1}(0)$ contains no lc centers of the lc pair $(X,D)$.
    Then, the multiplication map induced by $\otimes s$
    $$ \otimes s: H^q(X, K_X\otimes D\otimes F\otimes\mathcal{I}(h))\longrightarrow
    H^q(X, K_X\otimes D\otimes F^{m+1}\otimes\mathcal{I}(h^{m+1}))$$
    is injective for every $q\geq 0.$
\end{question}

The following theorem, which is one of the main results in this paper, can be seen as a generalization of Chan-Choi-Matsumura's and Cao-P\u{a}un's results to singular metrics with transcendental singularities. 

\begin{theorem}\label{MainThm1}
    Let $X$ be a holomorphically convex K\"ahler manifold of dimension $n$ and
    $D$ a reduced divisor on $X$ with simple normal crossings.
    Suppose that $(F,h)$ is a pseudo-effective line bundle on $X$. 
    
    Let $s$ be a nonzero holomorphic section of $F^m$ for some $m\in\mathbb{N}$ such that $\sup_{K}|s|_{h^m}<+\infty$ for any compact subset $K\subset X$
    and $s^{-1}(0)$ contains no lc centers of the lc pair $(X,D)$.
    
    Assume that for any lc center $Z$, the multiplier ideal sheaves satisfy
    \begin{align}\label{Condition: R1}
        h|_Z\not\equiv+\infty, \quad 
        \mathcal{I}(h^k)\otimes\mathcal{O}_Z=\mathcal{I}(h^k)\cdot\mathcal{O}_Z=\mathcal{I}(h^k|_Z) \quad \text{for } k=1,m+1, \tag{R1}
    \end{align}
    where the isomorphism is induced by restriction of functions.
    Then, the multiplication map induced by the tensor product with $s$
    $$ \otimes s: H^q(X, K_X\otimes D\otimes F\otimes\mathcal{I}(h))\longrightarrow
    H^q(X, K_X\otimes D\otimes F^{m+1}\otimes\mathcal{I}(h^{m+1}))$$
    is injective for every $q\geq 0.$
\end{theorem}

Note that condition~\eqref{Condition: R1} is automatically satisfied when $h$ is the singular metric investigated in \cite{CC23,CCM23,CCM24}, that is, $h$ has divisorial singularities whose support has no common irreducible component with $D$ and forms an SNC divisor together with $D$.

We also obtain the following relative version of
Theorem~\ref{MainThm1}.

\begin{remark}
    Actually, Example~\ref{Example: R1 necessary} shows that the condition~(\ref{Condition: S}) is not sufficient to imply the injectivity. Therefore, we introduce new condition to ensure the injectivity. 
    By Proposition~\ref{prop:R1 stronger than S}, the condition~(\ref{Condition: R1}) for $k=1$ (that is, the condition~(\ref{Condition: R2}) below) is stronger than the condition~(\ref{Condition: S}).
\end{remark}
We also provide a relative version.
\begin{theorem}\label{MainThm1 relative version}
    Let $\pi:X\rightarrow S$ be a proper locally K\"ahler morphism from a complex manifold $X$ to a complex analytic space $S$.
    Let $D,F,h,m,s$ satisfy the local assumptions in Theorem~\ref{MainThm1}.
    Then, the multiplication map induced by the tensor product with $s$ 
    $$ \otimes s: R^q\pi_*(K_X\otimes D\otimes F\otimes\mathcal{I}(h))\longrightarrow
    R^q\pi_*(K_X\otimes D\otimes F^{m+1}\otimes\mathcal{I}(h^{m+1}))$$
    is injective for every $q\geq 0.$
\end{theorem}

By a similar arguments, we obtain the following theorem. 

\begin{theorem}\label{MainThm2}
    Let $X$ be a holomorphically convex K\"ahler manifold of dimension $n$ and
    $D$ a reduced divisor on $X$ with simple normal crossings.
    Suppose that $(F,h)$ is a pseudo-effective line bundle on $X$. 
    Let $M$ be a line bundle on $X$ endowed with a smooth Hermitian metric $h_M$ such that
    $$i\Theta_{F,h}-bi\Theta_{M,h_M}\geq0 \quad \text{for some $b>0$}.$$
    
    Let $s$ be a nonzero holomorphic section of $M$ such that $s^{-1}(0)$ contains no lc centers of the lc pair $(X,D)$.
    
    Assume that for any lc center $Z$, the multiplier ideal sheaf satisfies
    \begin{align}\label{Condition: R2}
        h|_Z\not\equiv+\infty, \quad 
        \mathcal{I}(h)\otimes\mathcal{O}_Z=\mathcal{I}(h)\cdot\mathcal{O_Z}=\mathcal{I}(h|_Z), \tag{R2}
    \end{align}
    where the isomorphism is induced by restriction of functions.
    
    Then the map induced by the tensor product with $s$
    $$ \otimes s: H^q(X, K_X\otimes D\otimes F\otimes\mathcal{I}(h))\longrightarrow
    H^q(X, K_X\otimes D\otimes F\otimes M\otimes\mathcal{I}(h))$$
    is injective for every $q\geq 0.$
\end{theorem}

When $D=0$, Zhou and Zhu established a general injectivity theorem for two holomorphic line bundles equipped with singular Hermitian metrics on holomorphically convex K\"ahler manifolds in \cite[Theorem~2.1]{ZZ22}, which unifies some previous injectivity theorems (see \cite[Remarks~2.1--2.3]{ZZ22}), e.g., \cite{Eno93,Fuj12,Fuj13,FM21,Kol86-a,Mat18,Mat22,Ohs05,Tak95} and the references therein.
In particular, Theorems~\ref{MainThm1} and~\ref{MainThm2} are both special cases of \cite[Theorem~2.1]{ZZ22} when $D=0$.
For injectivity theorems when $D$ is not empty, we refer to \cite{CP23,CC23,CCM23,Fuj17,GM17,Mat19,QZ26} and references therein.
One can also investigate injectivity theorems for vector bundles equipped with singular Hermitian metrics by using \cite{LXYZ26} \cite{LQ25}.

Our main tools are harmonic representatives, weak limit argument and computation in \cite{DPS01,Mat22} on hard Lefschetz theorem and injectivity theorem, {the optimal $L^2$-extension in \cite{GZ15-b,ZZ18}, and the generalized Siu's lemma \cite[Theorem~1.2]{ZZ20}}.
In \cite{QZ26}, the first and third authors obtained the following structure theorem, which gave a positive answer to a question posed by Matsumura in \cite{Mat19}. 
For the definition of the set of harmonic forms $\mathscr{H}^{n,q}_{h,\omega}(X,L)$, we refer to Section~\ref{Sec:Pre}.

\begin{theorem}[{\cite[Theorem 1.1]{QZ26}}]\label{thm:structure theorem}
    Let $(X,\omega)$ be a holomorphically convex K\"ahler manifold of dimension $n$ and $(L,h)$ a pseudo-effective line bundle on $X$.
    For any smooth plurisubharmonic exhaustion function $\Phi$, the natural quotient map
    $$\iota: \mathcal{H}^{n,q}(X,L,h,\Phi):=\bigcap_{c\in\mathbb{R}}{\mathscr{H}^{n,q}_{h,\omega}(X_c,L)} \rightarrow H^q(X, K_X\otimes L\otimes \mathcal{I}(h))$$
    is an isomorphism, where $X_c=\{\Phi<c\}$ is the sublevel set given by $\Phi$.
    For any two smooth plurisubharmonic exhaustion functions $\Phi$ and $\Phi'$, we have
    $$\mathcal{H}^{n,q}(X,L,h,\Phi)=\mathcal{H}^{n,q}(X,L,h,\Phi').$$
    For any $u\in \mathcal{H}^{n,q}(X,L,h,\Phi)$, we have
    $$*u\in H^0(X,\Omega_X^{n-q}\otimes L\otimes \mathcal{I}(h)),$$
    where $*$ is the Hodge star operator related to the K\"ahler metric $\omega$.
\end{theorem}

We establish strong convergence for the harmonic approximations used in the hard
Lefschetz theorem and apply it to prove our injectivity results.

The remaining parts of this paper are organized as follows. In Section~\ref{Sec:Pre}, we briefly recall some basic preparatory results.
In Section~\ref{Sec:Surj}, we establish strong convergence of harmonic approximations and show that the residue map preserves harmonicity. 
Then in Section~\ref{Sec:Inj}, we prove Theorem~\ref{MainThm1} by $L^2$ theory for the $\bar\partial$-operator, harmonic integrals and the induction argument in \cite{CCM24}.
We finally give some examples and remarks in Section~\ref{Sec:Examples} to illustrate the assumptions of the main theorems.

\subsection*{Acknowledgments}

After we got the idea to negatively answer to Question 1.2, AI was used to assist in constructing the examples in Section 5. 
The authors verified the constructions and take full responsibility for the mathematical content.

\section{Preliminaries} \label{Sec:Pre}

In this section, we recall and obtain some basic results used in the proofs of the main results in the present paper.

\subsection{$L^2$-spaces of differential forms}

Let $(X,\omega)$ be a Hermitian manifold of dimension $n$,
and let $(L,h)$ be a Hermitian holomorphic line bundle over $X$.
Let $D$ be the Chern connection of $(L,h)$.
It decomposes uniquely as $D=D_h'+\bar\partial$.

For $L$-valued $(p,q)$-forms $u$ and $v$, the global inner product
$\llangle u,v\rrangle_{h,\omega}$ is defined by
$$\llangle u,v\rrangle_{h,\omega}:=\int_X\langle u,v\rangle_{h,\omega} dV_\omega,$$
where $\inner{u,v}_{h,\omega}$ denotes the pointwise inner product induced by $h$ and $\omega$, and $dV_\omega$ is the volume form associated with $\omega$.
The $L^2$ space of $L$-valued $(p,q)$-forms with respect to $h$ and $\omega$ is defined by
$$L^{p,q}_{(2)}(X,L)_{h,\omega}:= \{u\ |\ u\ \text{is an $L$-valued $(p,q)$-form with}\  \|u\|_{h,\omega}<+\infty\}.$$

Then $\bar{\partial}$ can be seen as a densely defined closed operator on $L^{p,q}_{(2)}(X,L)_{h,\omega}$ with the domain
$$\operatorname{Dom}\bar\partial:=\{u\in L^{p,q}_{(2)}(X,L)_{h,\omega}|\ \bar\partial u\in L^{p,q+1}_{(2)}(X,L)_{h,\omega} \}.$$
We always have the orthogonal decomposition even if $\omega$ is not complete (see \cite{DemBig})
$$L^{p,q}_{(2)}(X,L)_{h,\omega}=\overline{\operatorname{Im}\bar\partial}
\oplus\mathscr{H}^{p,q}_{h,\omega}(X,L)
\oplus\overline{\operatorname{Im}\bar\partial^\ast_{h,\omega}},$$
where $\bar\partial^\ast_{h,\omega}$ is the Hilbert adjoint of $\bar\partial$,
and $\mathscr{H}^{p,q}_{h,\omega}(X,L)$ is the set of harmonic forms with respect to $h$ and $\omega$, that is,
$$\mathscr{H}^{p,q}_{h,\omega}(X,L):=\{u\in L^{p,q}_{(2)}(X,L)_{h,\omega}|\ \bar\partial u=0\ and\
\bar\partial^\ast_{h,\omega}u=0\}.$$
In general, the above decomposition is also true when $h$ is a singular metric such that $i\Theta_{L,h}\geq\gamma$ for some smooth $(1,1)$-form $\gamma$ (see \cite{Mat19,Tak97}).

We consider the Hodge star operator $\ast$ with respect to $\omega$ $$\ast=\ast_\omega:C^{p,q}_\infty(X,L)\longrightarrow C^{n-q,n-p}_\infty(X,L).$$
If $\omega$ is complete and $h$ is smooth, the Hilbert adjoints of $\bar\partial$ and $D'_h$ coincide with their formal adjoints (see \cite[Chapter~VIII, Theorem~(3.2)]{DemBig}), that is,
$$D'^\ast_{h,\omega}=-\ast\bar\partial\ast\ \text{and}\
\bar\partial^\ast_{h,\omega}=-\ast D'_h\ast.$$

We use the following conventions often. For any non-negative integer $p$, put $c_p=\sqrt{-1}^{p^2}=\sqrt{-1}^p(-1)^{p(p-1)/2}$.
For an $L$-valued $(p,q)$-form $u$ and an $L$-valued $(s,t)$-form $v$, one can obtain a $\mathbb{C}$-valued $(p+t,q+s)$-form $\{u,v\}$ given by (see \cite[Chapter 5]{DemBig})
$$\{u, v\}_h=u_L\wedge \bar{v}_L|e|^2_h,$$
where $u=u_L\otimes e$ and $v=v_L\otimes e$ for a local frame $\{e\}$ of $L$.

Next, a differential $(s,t)$-form $\theta$ can be seen as an operator acting on $C_\infty^{p,q}(X,L)$ by left exterior product.
Its adjoint operator is defined by
$$\theta^\ast=(-1)^{(p+q)(s+t+1)}\ast\bar\theta\ast.$$

\begin{proposition}\label{prop:computation}
    Let $X$ be a complex manifold of dimension $n$ with a Hermitian metric $\omega$, and let $L$
    be a holomorphic line bundle on $X$ with a Hermitian metric $h$. Let $u$ and $v$ be $L$-valued $(n,q)$-forms on $X$. Then we have 
    \begin{itemize}
        \item[(1)] $u=(c_{n-q}/q!)\omega^q\wedge *u$, 
        \item[(2)] $\llangle u,v \rrangle_{h,\omega}=\int_{X}(c_{n-q}/{q!})\{ *u, *v\}_h\wedge\omega^q$,
        \item[(3)] $\Lambda_\omega:=\omega^*=(-1)^{(n+q)}*\omega*$ acting on $(n,q)$-forms,
        \item[(4)] $\Lambda_\omega u=(c_{n-q}/{(q-1)!})\omega^{q-1}\wedge*u$ for $q\geq 1$.
    \end{itemize}
\end{proposition}

Let us recall the Bochner--Kodaira--Nakano identity on complete K\"ahler manifolds.

\begin{proposition}[See \cite{DemBig}] \label{prop:BKN}
Let $(X,\omega)$ be a complete K\"{a}hler manifold, and let $(L,h)$ be a Hermitian holomorphic line bundle over $X$
such that $h$ is smooth and the curvature possesses a uniform lower bound $i\Theta_{L,h}\geq-C\omega.$
Then we have the following identity:
$$[\bar\partial,\bar\partial^\ast_{h,\omega}]=
[D'_h,D'^\ast_{h,\omega}]+[i\Theta_{L,h},\Lambda_\omega].$$

Moreover, for every $L$-valued $(n,q)$-form $u\in\operatorname{Dom}\bar\partial\cap
\operatorname{Dom}\bar\partial^\ast_{h,\omega},$ we have
$$\|\bar\partial u\|^2_{h,\omega}+
\|\bar\partial^\ast_{h,\omega}u\|^2_{h,\omega}=
\|D'^\ast_{h,\omega}u\|^2_{h,\omega}+
\llangle {[i\Theta_{L,h},\Lambda_\omega]}u, u\rrangle_{h,\omega}.$$

\end{proposition}
We also recall the following twisted Bochner--Kodaira--Nakano identity, which plays an important role in the proof of Theorem~\ref{MainThm1} (\cite[Theorem 2.2]{Tak95} \cite{Ohs05,ZGZ12}).

\begin{proposition} \label{prop:tBKN}
    Let $(X,\omega)$ be a complete K\"{a}hler manifold of dimension $n$, and let $(L,h)$ be a Hermitian holomorphic line bundle over $X$
    such that $h$ is smooth and the curvature possesses a uniform lower bound $i\Theta_{L,h}\geq-C\omega.$
    Let $\Phi$ be a bounded smooth function on $X$ such that $\sup_{X}|d\Phi|_\omega<+\infty$ and $\ddbar\Phi\geq-C_1\omega$ for some constant $C_1$.
    Define $\eta:=e^\Phi.$
    
    Then for every $L$-valued $(n,q)$-form $u\in\operatorname{Dom}\bar\partial\cap
    \operatorname{Dom}\bar\partial^\ast_{h,\omega}\subset L^{n,q}_{(2)}(X,L)_{h,\omega},$ we have
    \begin{multline*}
        \|\sqrt{\eta}(\bar\partial+\bar\partial\Phi)u\|^2_{h,\omega}+
        \|\sqrt{\eta}\bar\partial^\ast_{h,\omega}u\|^2_{h,\omega}\\=
        \|\sqrt{\eta}(D'^\ast_{h,\omega}-(\partial\Phi)^\ast)u\|^2_{h,\omega}+
        \llangle\eta(i\Theta_{L,h}+\ddbar\Phi)\Lambda_\omega u,u\rrangle_{h,\omega}.
    \end{multline*}
\end{proposition}
The following useful lemma can be obtained by simple computations.

\begin{lemma}[See \cite{Tak95,Mat22,DemBig}]\label{lemma:computation}
    If $\omega$ is a K\"{a}hler form, then we have the following identities:
    \begin{itemize}
        \item[$\bullet$] $\theta^\ast=i[\bar\theta,\Lambda_\omega]$ for a $(1,0)$-form $\theta$,
        \item[$\bullet$] $\eta^\ast=-i[\bar\eta,\Lambda_\omega]$ for a $(0,1)$-form $\eta$,
        \item[$\bullet$] $[\bar\partial,(\bar\partial\Phi)^\ast]+[D'^\ast_{h,\omega},\partial\Phi]=[\ddbar\Phi,\Lambda_\omega]$ for a smooth function $\Phi$.
    \end{itemize}
    If $\widetilde{\omega}$ is a K\"ahler form such that $\widetilde{\omega}\geq\omega,$ then
    \begin{itemize}
        \item[$\bullet$] There exists a $C>0$ such that $|\theta^\ast u|_\omega\leq C|\theta|_\omega|u|_\omega$ for differential forms $\theta$ and $u$.
        \item[$\bullet$] $|u|_{\widetilde{\omega}}\leq |u|_\omega$ for any differential form $u$.
        \item[$\bullet$] $|u|^2_{\widetilde{\omega}}dV_{\widetilde{\omega}}\leq |u|^2_\omega dV_\omega$ for any $(n,q)$ form $u$.
        \item[$\bullet$] $|u|^2_{\widetilde{\omega}}dV_{\widetilde{\omega}}\geq |u|^2_\omega dV_\omega$ for any $(p,0)$ form $u$.
    \end{itemize}
\end{lemma}

\begin{lemma}[{\cite[Lemma 6.9]{Dem82}}] \label{lemma:extension}
    Let $\Omega$ be an open subset of
    $\mathbb{C}^n$ and $Z$ be a complex analytic subset of $\Omega$.
    Assume that $u$ is a $(p,q-1)$-form with $L^2_{\loc}$
    coefficients and $g$ is a $(p,q)$-form with $L^1_{\loc}$
    coefficients such that $\bar\partial u=g$ on $\Omega\setminus Z$ (in the sense of currents). Then $\bar\partial u=g$ on
    $\Omega$.
\end{lemma}

\subsection{Regularization of quasi-plurisubharmonic functions}

We now turn to singular Hermitian metrics. We recall Demailly's equisingular approximation theorem (see \cite[Theorem~2.3]{DPS01}) in the following relatively compact version, which is important in the proof of Theorem \ref{MainThm1}.

\begin{theorem}[{\cite[Theorem 2.3]{DPS01}}] \label{thm:equisingular}
Let $(X,\omega)$ be a Hermitian manifold, $\varphi$ a quasi-psh function on $X$ and $\gamma$ a continuous real $(1,1)$-form such that $\ddbar\varphi\geq\gamma$ on $X$.
Then on any relatively compact open subset $\Omega$, there is a sequence of quasi-psh functions $\{\varphi_k\}_{k=1}^{+\infty}$ such that
\begin{itemize}
    \item[(1)] $\varphi_k$ is smooth in the complement $\Omega\setminus Z_k$ of an analytic subset $Z_k$, and $Z_k\subset Z_{k+1}$ for all $k$,
    \item[(2)] $\varphi_k$ decreases to $\varphi$ as $k\to\infty$,
    \item[(3)] $\mathcal{I}(\varphi_k)=\mathcal{I}(\varphi)$ for all $k$,
    \item[(4)] $\ddbar\varphi_k\geq\gamma-\varepsilon_k\omega$, where $\{\varepsilon_k\}$ is a sequence of positive numbers decreasing to $0$.
\end{itemize}
\end{theorem}

At the end of this subsection, we recall the strong openness property of multiplier ideal sheaves proved by Guan and Zhou.

\begin{theorem}[{\cite[Theorem 1.1]{GZ15-a}}] \label{thm:strong openness}
    Let $\varphi$ be a negative plurisubharmonic function on $\Delta^n\subset \mathbb{C}^n$, and let $\varphi_0\not\equiv-\infty$ be a negative plurisubharmonic function on $\Delta^n$. 
    Then $\mathcal{I}(\varphi)=\bigcup_{\varepsilon>0}\mathcal{I}(\varphi+\varepsilon\varphi_0)$.
\end{theorem}

\subsection{Some results on holomorphically convex manifolds}\label{topology}

Now we consider the topological structures of cohomology groups (cf. \cite{GR:Stein,MZ19,Mat18,Mat22,ZZ22,QZ26}).

\begin{theorem}[Remmert reduction theorem \cite{GR:Coh}] \label{thm:reduction}
    For every holomorphically convex complex space $X$, there exist a Stein space $Y$ and a proper holomorphic surjection $\rho:X\to Y$ such that the sheaf homomorphism $\mathcal{O}_Y\to\rho_\ast\mathcal{O}_X$ is an isomorphism.
    The space $Y$ and the map $\rho$ are uniquely determined up to an isomorphism, and all fibers of $\rho$ are connected.
\end{theorem}

\begin{lemma}[Prill {\cite[Lemma II.1]{Pri71}}] \label{lemma:Prill}
    Let $X$ and $Y$ be complex spaces, and let $f:X\to Y$ be a proper holomorphic map. Let $\mathscr{F}$ be a coherent analytic sheaf on $X$, and suppose $Y$ is a Stein space.
    Then the canonical map $f_\ast:H^q(X,\mathscr{F})\to H^0(Y,R^qf_\ast\mathscr{F})$ is an isomorphism of topological vector spaces for every $q\geq 0.$
    In particular, each $H^q(X,\mathscr{F})$ is Hausdorff.
\end{lemma}

Let $(X,\omega)$ be an $n$-dimensional complex manifold, and let $(L,h)$ be a singular Hermitian holomorphic line bundle on $X$.
Assume that $i\Theta_{L,h}\geq-C\omega$ for some constant $C>0$.
Let $Z$ be a proper subvariety in $X$ and $\widetilde{\omega}$ be a K\"{a}hler form on $Y:=X\setminus Z$ such that $\widetilde{\omega}\geq\omega$ on $Y$,
and $\widetilde{\omega}=\ddbar\Phi$ for some bounded function $\Phi$ on a neighborhood of every $p\in X$.
Define the local $L^2$-space
$$L^{p,q}_{(2,\loc)}(X,L)_{h,\widetilde{\omega}}:= \{u\ |\ u\ \text{is an $L$-valued $(p,q)$-form with}\  \|u\|_{K,h,\widetilde{\omega}}<+\infty,\  \forall K\Subset X\},$$
where $\|u\|^2_{K,h,\widetilde{\omega}}=\int_{K\setminus Z} |u|^2_{h,\widetilde{\omega}} dV_{\widetilde{\omega}}$.

Then we have a topological isomorphism between the sheaf cohomology group and the $L^2_{\loc}$ Dolbeault cohomology group (see \cite{Mat18,Mat22,QZ26,ZZ22} for more details).

\begin{lemma}[{\cite[Proposition 2.16]{Mat22}},  {\cite[Lemma 3.12]{ZZ22}}] \label{lemma:topo}
    The group isomorphism
    $$H^q(X,K_X\otimes L\otimes\mathcal{I}(h))\simeq H^{n,q}_{(2),\rm{loc}}(X,L,h):=\frac{\operatorname{Ker}\bar\partial}{\operatorname{Im}\bar\partial}\ \text{of}\ L^{n,q}_{(2,\rm{loc})}(X,L)_{h,\widetilde{\omega}}$$
    is a topological isomorphism for every $0\leq q\leq n$.
\end{lemma}
Roughly speaking, let $\mathcal{U}=\{U_i\}_{i\in I}$ be a Stein covering of $X$, and let $\{\xi_i\}_{i\in I}$ be a partition of unity subordinate to $\mathcal{U}$. 
Then the following morphism is a topological isomorphism
\begin{align*}
    \check{H}^q(\mathcal{U},\mathcal{O}_X(K_X\otimes L)\otimes\mathcal{I}(h))&\rightarrow H^{n,q}_{(2),\loc}(X,L,h) \\
    [\{c_{i_0\cdots i_q}\}]&\mapsto [\sum c_{i_0\cdots i_q}\xi_{i_q}\bar\partial\xi_{i_0}\wedge\cdots\wedge\bar\partial\xi_{i_{q-1}}].
\end{align*}

Hence by Remmert reduction theorem and Prill's lemma, we have

\begin{lemma}[{\cite[Proposition 2.18]{Mat22}}] \label{lemma:closed}
    When $X$ is holomorphically convex, the $L^2_{\rm{loc}}$ Dolbeault cohomology group $H^{n,q}_{(2),\rm{loc}}(X,L,h)$
    is a Fr\'{e}chet space, and $\operatorname{Im}\bar\partial$ is a closed subspace in $L^{n,q}_{(2,\rm{loc})}(X,L)_{h,\widetilde{\omega}}$.
\end{lemma}
Moreover, we can also compute the cohomology group by smooth forms by the following result (see \cite[Chapter VII, \S 4.(b)]{BS76}).
\begin{lemma}\label{lemma:compute group by smooth forms}
    Let $\mathscr{E}^{p,q}$ be the sheaf of germs of smooth $(p,q)$-forms on $X$ and $\mathscr{F}$ a coherent analytic sheaf on $X$.
    Then the complex
    \begin{align*}
        0\rightarrow\mathscr{F}\rightarrow\mathscr{E}^{0,0}\otimes_{\mathcal{O}_X}\mathscr{F}
        \xrightarrow{ \bar\partial }\mathscr{E}^{0,1}\otimes_{\mathcal{O}_X}\mathscr{F}\xrightarrow{ \bar\partial }\cdots\xrightarrow{ \bar\partial }
        \mathscr{E}^{0,n}\otimes_{\mathcal{O}_X}\mathscr{F}    
    \end{align*}
    is an acyclic resolution of $\mathscr{F}$.
\end{lemma}

We need the following lemma when we consider the weak limit in the proof of Theorem \ref{MainThm1}.

\begin{lemma}[{\cite[Proposition 2.19]{Mat22}}] \label{lemma:operator}
    When $X$ is holomorphically convex, the following composite map is a compact operator from a Hilbert space $\mathcal{H}$ to a Fr\'{e}chet space $\mathcal{F}$ where $\mathcal{F}$ is the inverse limit of Hilbert spaces.
    $$\operatorname{Ker}\bar\partial\ \text{in}\ L^{n,q}_{(2)}(X,L)_{h,\widetilde{\omega}} \to
    \frac{\operatorname{Ker}\bar\partial}{\operatorname{Im}\bar\partial}\ \text{of}\ L^{n,q}_{(2,\rm{loc})}(X,L)_{h,\widetilde{\omega}}.$$
    In particular, if $\{w_k\}_{k=1}^\infty$ weakly converges to $w$ in $\operatorname{Ker}\bar\partial\ \text{in}\ L^{n,q}_{(2)}(X,L)_{h,\widetilde{\omega}}$,
    then the classes $[w_k]$ converge to $[w]$ in $H^{n,q}_{(2),\loc}(X,L,h)$.
\end{lemma}
 
We always work on a relatively compact open subset of $X$.
By the following property, every sublevel set of a smooth psh exhaustion function on a holomorphically convex manifold is still holomorphically convex.
\begin{proposition} \label{prop:Xc holo convex}
    Any smooth psh exhaustion function $\Phi$ on a holomorphically convex manifold $X$ is the pull-back of some continuous psh exhaustion function $\tilde{\Phi}$ on some Stein space $Y$,
    and $X_c=\{\Phi<c\}$ is a holomorphically convex manifold.
\end{proposition}
\begin{proof}
    Actually, one can define $\tilde{\Phi}:=\Phi\circ \rho^{-1}$ since $\Phi$ is constant on any connected compact subvariety,
    where $\rho$ is the proper holomorphic morphism given by Remmert reduction theorem.
    Remmert's proper mapping theorem and the rank theorem ensure that $\tilde{\Phi}$ is psh outside an analytic subset of $Y$.
    Note that $\tilde{\Phi}$ is locally bounded on $Y$ by the construction and psh on normal space $Y$ thanks to the extension theorem of psh functions. 
    
    One can see that $\tilde{\Phi}$ is continuous on $Y$. 
    Actually, for any point $y\in Y$, let $U$ be a small neighborhood of $y$ and $\{y_\nu\}\subset U$ a sequence converging to $y$. 
    Since $\rho$ is proper, $K:=\rho^{-1}(\overline{U})$ is compact. 
    For any $x_\nu\in \rho^{-1}(y_\nu)\subset K$, there is a subsequence of $\{x_\nu\}$ (still denoted by $\{x_\nu\}$) converging to some point $x\in X$. 
    We have $\rho(x)=\lim_{\nu\to+\infty}\rho(x_\nu)=\lim_{\nu\to+\infty}y_\nu=y$. 
    Therefore, we obtain 
    $$\lim_{\nu\to+\infty}\tilde{\Phi}(y_\nu)=\lim_{\nu\to+\infty}\Phi(x_\nu)=\Phi(x)=\tilde{\Phi}(y).$$
    This shows that every subsequence of $\{\tilde{\Phi}(y_\nu)\}$ contains a subsequence converging to $\tilde{\Phi}(y)$. 
    Thus, $$\lim_{\nu\to+\infty}\tilde{\Phi}(y_\nu)=\tilde{\Phi}(y),$$
    that is, $\tilde{\Phi}$ is continuous.
    
    Let $\psi$ be a smooth strictly psh exhaustion function on $Y$.
    Then $\psi+\frac{1}{c-\tilde{\Phi}}$ is a continuous strictly psh exhaustion function on $Y_c$. 
    By the solution of the Levi problem for the complex spaces \cite{FN80,Nar62}, $Y_c$ is Stein. 
    Therefore, $X_c$ is holomorphically convex.
    
\end{proof}

\begin{remark}
    In \cite[Proposition~3.5]{QZ26}, the first and third authors asserted that the function $\tilde{\Phi}$ in Proposition~\ref{prop:Xc holo convex} is smooth.
    However, this is not true in general.
    
    For example, let $\pi:\mathrm{Bl}_0\mathbb{C}^2\to\mathbb{C}^2$ be the blow-up of $\mathbb{C}^2$ at the origin and put
    $$\tilde{\Phi}(z_1,z_2):=\sqrt{|z_1|^4+|z_2|^4}.$$
    Then $\Phi:=\pi^*\tilde{\Phi}$ is a smooth psh exhaustion function on $\mathrm{Bl}_0\mathbb{C}^2$, whereas $\tilde{\Phi}$ is not smooth at the origin.
    
    As shown in Proposition~\ref{prop:Xc holo convex}, the continuity and plurisubharmonicity of $\tilde{\Phi}$ suffice to show that $X_c$ is holomorphically convex.
    The smoothness of $\tilde{\Phi}$ was also used in the proof of \cite[Theorem~3.3~(1), p.~388]{QZ26} to show that $\partial\Phi\wedge *u_0=0$ for an arbitrary smooth psh exhaustion function $\Phi$.
    Following the observation in \cite[p.~389]{QZ26}, we give a direct proof of this equality in Proposition~\ref{prop:weakly convergence 2}~(8), which fills the gap in the proof.
\end{remark}

\subsection{On the restriction condition}\label{Subsec:Restriction condition}
In this subsection, we consider the multiplier ideal sheaf in a small coordinate domain.
We refer to \cite{FM21,GZ20} for some arguments on the restriction formula.
Let $U=\Delta_t\times E$ be a polydisc of dimension $n$ and write $E=\{t=0\}$.
Let $\varphi$ be a plurisubharmonic function on $U$ with $\varphi|_E\not\equiv-\infty$.
Then
$$\mathcal{I}(\varphi)\otimes\mathcal{O}_E=\frac{\mathcal{I}(\varphi)}{\mathcal{I}_E\cdot\mathcal{I}(\varphi)}
\quad\text{and}\quad
\mathcal{I}(\varphi)|_E=\mathcal{I}(\varphi)\cdot\mathcal{O}_E=\frac{\mathcal{I}(\varphi)}{\mathcal{I}_E\cap\mathcal{I}(\varphi)}.$$
Here $\mathcal{I}_E$ is the defining ideal sheaf of $E$,
and the restriction $\mathcal{I}(\varphi)|_E$ of the multiplier ideal sheaf $\mathcal{I}(\varphi)$ to $E$ is defined by the image of $\mathcal{I}(\varphi)$ under the natural surjective morphism $\mathcal{O}_U\rightarrow\mathcal{O}_E$.
By Ohsawa--Takegoshi extension theorem, one has $\mathcal{I}(\varphi|_E)\subset\mathcal{I}(\varphi)|_E$.
Assume the condition~(\ref{Condition: R1}) holds. 
Then for $k=1,m+1$, we have 
\begin{align}\label{formula:restriction condition}
    \mathcal{I}_E\cdot\mathcal{I}(k\varphi)=\mathcal{I}_E\cap\mathcal{I}(k\varphi)
    \quad\text{and}\quad
    \mathcal{I}(k\varphi)\otimes\mathcal{O}_E=\mathcal{I}(k\varphi)|_E=\mathcal{I}(k\varphi|_E).
\end{align}
Moreover, we have the short exact sequence
$$0\rightarrow\mathcal{I}(k\varphi)\otimes\mathcal{O}_X(-E) 
\rightarrow\mathcal{I}(k\varphi)
\rightarrow\mathcal{I}(k\varphi|_E)\rightarrow0.$$

We now reformulate an optimal $L^2$ extension theorem with variable factors of Guan--Zhou in \cite{GZ15-b} and Zhou-Zhu in \cite{ZZ18}.
Throughout this subsection, $d\lambda_n$ and $d\lambda_{n-1}$ denote the standard Lebesgue measures. 
Thus $d\lambda_n=i/2\,dt\wedge d\bar t\,d\lambda_{n-1}$.

\begin{lemma}\label{lemma:optimal L2 extension}
    Let $c:(0,\infty)\rightarrow(0,\infty)$ be a smooth function such that $c(x)e^{-x}$ is decreasing and 
    $$C_c:=\int_0^\infty c(x)e^{-x}dx<\infty.$$
    Then for any holomorphic function $f$ on $E$ with
    $\int_E|f|^2e^{-\varphi}d\lambda_{n-1}<\infty$, there is a holomorphic extension $F$ to $U$ such that
    $$\int_U|F|^2e^{-\varphi}c(-\log |t|^2)d\lambda_n\leq\pi C_c\int_E|f|^2e^{-\varphi}d\lambda_{n-1}.$$
\end{lemma}
\begin{proof}
    Apply \cite[Theorem~2.2]{GZ15-b} with $M=U,S=E, \Psi=\log|t|^2$ and the trivial line bundle endowed with singular metric $h=e^{-\varphi}$.
    The pair $(U,E)$ satisfies the condition (ab) in \cite[Definition~1.1]{GZ15-b}, and $\Psi$ is smooth on $U\setminus E$. 
    Moreover, $he^{-\Psi}$ is semi-positive.
    Therefore, the conclusion holds by \cite[Theorem~2.2]{GZ15-b}.
\end{proof}
Then we have the following proposition (cf. \cite[Lemma~4.12]{GZ20}, see also \cite{Dem00,DemSmall}).

\begin{proposition}\label{prop:R1 stronger than S}
    The condition~(\ref{Condition: R2}), hence the condition~(\ref{Condition: R1}), is stronger than the condition~(\ref{Condition: S}).
\end{proposition}
\begin{proof}
    It is sufficient to show that 
    $$\mathcal{I}(\varphi+a\log|t|^2)=\mathcal{I}(\varphi) \quad \text{for } 0\leq a<1.$$
    Then the assertion holds by induction.
    It is easy to see $\mathcal{I}(\varphi+a\log|t|^2)\subset\mathcal{I}(\varphi)$ by the definition.
    Take $f\in\mathcal{I}(\varphi)$.
    Then by the condition~(\ref{Condition: R2}), we have 
    $f|_E\in\mathcal{I}(\varphi|_E)$.
    Applying Lemma~\ref{lemma:optimal L2 extension} with $c(x)=e^{ax}$, for which $C_c=(1-a)^{-1}$, we obtain a holomorphic function $F$ such that $F|_E=f|_E$ and
    $$\int_U|F|^2e^{-\varphi}|t|^{-2a}d\lambda_n<\infty.$$
    In particular, $F\in\mathcal{I}(\varphi+a\log|t|^2)\subset\mathcal{I}(\varphi)$.
    Note that $f-F\in\mathcal{I}(\varphi)\cap\mathcal{I}_E=t\mathcal{I}(\varphi)$ by (\ref{formula:restriction condition}).
    We may assume that $f-F=tG$ for some $G\in\mathcal{I}(\varphi)$.
    Hence, 
    $$|f-F|^2e^{-\varphi}|t|^{-2a}=|G|^2e^{-\varphi}|t|^{2-2a}$$
    is locally integrable.
    This implies that $f\in\mathcal{I}(\varphi+a\log|t|^2)$.
    Therefore, $$\mathcal{I}(\varphi+a\log|t|^2)=\mathcal{I}(\varphi) \quad \text{for } 0\leq a<1.$$
\end{proof}
We now use the generalized Siu's lemma \cite{ZZ20} to generalize \cite[Proposition~2.3.2]{CCM23}, which plays a key role in the computation in Chan-Choi-Matsumura's injectivity theorem.
\begin{theorem}\label{thm:unified generalized siu's Lemma}
    Assume (\ref{formula:restriction condition}). 
    Let $k_\varepsilon(t)$ be a family of nonnegative, radially nonincreasing kernels satisfying
    $$\int_\Delta k_\varepsilon(t)d\lambda_1(t)=1,\qquad
    \lim_{\varepsilon\to0}\int_{|t|\ge\delta}k_\varepsilon(t)\,d\lambda_1(t)=0
    \quad\text{for every }\delta>0.$$
    Here radially nonincreasing means $k_\varepsilon(t)=h_\varepsilon(|t|)$, where $h_\varepsilon$ is nonincreasing. 
    Then for every $f,g\in H^0(U,\mathcal{I}(\varphi))$ and every family $\rho_\varepsilon \in C_c(U)$ with a common compact support and converging uniformly to $\rho_0$, we have 
    $$\lim_{\varepsilon\to0}\int_U k_\varepsilon(t)\rho_\varepsilon(t,z)f(t,z)\bar{g(t,z)}e^{-\varphi(t,z)}d\lambda_n=\int_E \rho_0(0,z)f(0,z)\bar{g(0,z)}e^{-\varphi|_E}d\lambda_{n-1}.$$
\end{theorem}
\begin{proof}
    By polarization, we may assume $f=g\in\mathcal{I}(\varphi)$. 
    For $0\leq\rho\in C_c(U)$, we first show that
    $$\lim_{r\rightarrow0}\frac{1}{\pi r^2}\int_{\{|t|<r\}}\rho|f|^2e^{-\varphi}d\lambda_n=\int_E\rho|f|^2e^{-\varphi|_E}d\lambda_{n-1}.$$
    By a finite partition of unity, it suffices to prove this formula for $\rho$ with $\supp\rho\subset V\Subset U$ for some sufficiently small product coordinate neighborhood $V$.
    According to the generalized Siu's lemma \cite[Theorem~1.2 and Remark~1.2]{ZZ20} with $p=2$ and $k=1$, we can extend $f|_{E\cap V}$ to a holomorphic function $F\in H^0(V,\mathcal{I}(\varphi))$ satisfying 
    $$\lim_{r\rightarrow0}\frac{1}{\pi r^2}\int_{\{|t|<r\}}\rho|F|^2e^{-\varphi}d\lambda_n=\int_E\rho|f|^2e^{-\varphi|_E}d\lambda_{n-1}.$$
    By the restriction condition, we have $f-F=tG$ for some $G\in H^0(V,\mathcal{I}(\varphi))$.
    Therefore, we have 
    $$\lim_{r\rightarrow0}\frac{1}{\pi r^2}\int_{\{|t|<r\}}\rho|f-F|^2e^{-\varphi}d\lambda_n\leq\lim_{r\rightarrow0}\frac{\|\rho\|_\infty}{\pi}\int_{\supp\rho\cap\{|t|<r\}}|G|^2e^{-\varphi}d\lambda_n=0.$$
    Hence we obtain
    $$\lim_{r\rightarrow0}\frac{1}{\pi r^2}\int_{\{|t|<r\}}\rho|f|^2e^{-\varphi}d\lambda_n=\int_E\rho|f|^2e^{-\varphi|_E}d\lambda_{n-1}.$$  
    Since  $k_\varepsilon$ is radial and nonincreasing, we know that $\{k_\varepsilon(t)>s\}$ is a disk. 
    Set $r_\varepsilon(s)$ satisfying $\{k_\varepsilon(t)>s\}=\Delta_{r_\varepsilon(s)}$. 
    Define
    $$B(r) = \frac{1}{\pi r^2}\int_{\{|t|<r\}}\rho|f|^2e^{-\varphi}d\lambda_n, \quad L=\int_E\rho|f|^2e^{-\varphi|_E}d\lambda_{n-1}.$$
    We can see that $|B(r)-L| <M$ for some constant $M$.
    The layer-cake formula gives 
    $$\int_Uk_\varepsilon\rho|f|^2e^{-\varphi}d\lambda_n=\int_0^\infty\int_{\Delta_{r_\varepsilon(s)}\times E} \rho|f|^2e^{-\varphi}d\lambda_n ds, \quad \int_0^\infty \pi r_\varepsilon^2(s)ds=1,$$
    $$\left|\int_Uk_\varepsilon\rho|f|^2e^{-\varphi}d\lambda_n - L \right|\leq\int_0^\infty\pi r_\varepsilon^2(s)|B(r_\varepsilon(s))-L|ds.$$
    For every $\eta>0$, there is $\delta>0$ such that $|B(r)-L|<\eta$ for any $r\in(0,\delta)$. 
    Hence,
    $$\int_{\{s|r_\varepsilon(s)<\delta\}}\pi r_\varepsilon^2(s)|B(r_\varepsilon(s))-L|ds \leq \eta\int_0^\infty \pi r_\varepsilon^2(s)ds=\eta.$$
    Observe that $\Vol(\Delta_r\setminus\Delta_{\delta/2})\geq\frac{3}{4}\pi r^2$ for any $r>\delta$. 
    Consequently,
    \begin{align*}
        \int_{\{s|r_\varepsilon(s)\geq\delta\}}\pi r_\varepsilon^2(s)|B(r_\varepsilon(s))-L|ds&\leq M\int_{\{s|r_\varepsilon(s)\geq\delta\}}\pi r_\varepsilon^2(s)ds\\
        &\leq \frac{4M}{3}\int_{\{s|r_\varepsilon(s)\geq\delta\}}\Vol(\Delta_{r_\varepsilon(s)}\setminus\Delta_{\frac{\delta}{2}})ds\\
        &\leq\frac{4M}{3}\int_0^\infty\Vol(\Delta_{r_\varepsilon(s)}\setminus\Delta_{\frac{\delta}{2}})ds\\
        &=\frac{4M}{3}\int_{\{|t|>\delta/2\}}\big(\int_0^\infty\mathbb{I}_{\{k_\varepsilon(t)>s\}}ds\big)d\lambda_1(t)\\
        &=\frac{4M}{3}\int_{\{|t|>\delta/2\}}k_\varepsilon(t)d\lambda_1(t)
    \end{align*}
    By the assumption, we obtain
    \begin{equation}\label{equation:siu's lemma}
        \lim_{\varepsilon\to0}\left|\int_Uk_\varepsilon\rho|f|^2e^{-\varphi}d\lambda_n - L \right|=0.
    \end{equation}
    By linearity, the same conclusion holds for every fixed $\rho\in C_c(U)$.
    Let $K\Subset U$ satisfy $\supp\rho_\varepsilon\subset K$ for all $\varepsilon$, and choose $0\leq\chi\in C_c^\infty(U)$ such that $\chi=1$ on a neighborhood of $K$.
    Applying \eqref{equation:siu's lemma} to $\chi$, we obtain
    $$\lim_{\varepsilon\to0}\int_U k_\varepsilon\chi|f|^2e^{-\varphi}d\lambda_n=\int_E\chi|f|^2e^{-\varphi|_E}d\lambda_{n-1}<+\infty.$$
    Hence,
    \begin{align*}
        \left|\int_U k_\varepsilon(\rho_\varepsilon-\rho_0)|f|^2e^{-\varphi}d\lambda_n
        \right|\leq
        \|\rho_\varepsilon-\rho_0\|_\infty\int_U k_\varepsilon\chi|f|^2e^{-\varphi}d\lambda_n\longrightarrow0.
    \end{align*}
    Applying \eqref{equation:siu's lemma} to $\rho_0$, we then complete the proof of Theorem~\ref{thm:unified generalized siu's Lemma}.
\end{proof}

Applying Theorem~\ref{thm:unified generalized siu's Lemma} to $k_\lambda(t)=\frac{\lambda}{\pi}|t|^{-2+2\lambda}$, we obtain the following result.
\begin{theorem}\label{thm:Integral from U to E}
    Under (\ref{formula:restriction condition}), hence under condition~(\ref{Condition: R1}), for $f,g\in H^0(U,\mathcal{I}(\varphi))$ and $\rho\in C_c^\infty(U)$,
    \begin{align}
        \lim_{\lambda\to0^+}\lambda\int_U\rho f\bar{g}e^{-\varphi}|t|^{-2+2\lambda}d\lambda_n
        =\pi\int_E\rho f\bar{g}e^{-\varphi}|_Ed\lambda_{n-1}.
    \end{align}
\end{theorem}

\begin{remark}\label{Rk:volume form}
    Let $\omega=i\sum_{j,k=1}^ng_{j\bar{k}}dz_j\wedge d\bar{z}_k$ be a K\"ahler form on $U$ and $G=(g_{j\bar{k}})$. 
    Let $E=\{z_1=0\}$ be a smooth hypersurface in $U$ and $G_E=(g_{j\bar{k}}|_E)^n_{j,k=2}$. 
    Consider the volume forms 
    $$dV_\omega=2^n\det G\,d\lambda_n\quad\text{and}\quad dV_{\omega|_E}=2^{n-1}\det G_E\,d\lambda_{n-1}.$$
    Then $|dz_1|^2_\omega|_E=\det G_E/\det G$. Theorem~\ref{thm:Integral from U to E} becomes
    \begin{align}
        \lim_{\lambda\to0}\lambda\int_U\rho f\bar{g}e^{-\varphi}|z_1|^{-2+2\lambda}dV_\omega
        =2\pi\int_E\frac{\rho f\bar{g}e^{-\varphi}|_E}{|dz_1|^2_\omega}dV_{\omega|_E}.
    \end{align}    
\end{remark}

\section{Hard Lefschetz theorem and harmonic residue} \label{Sec:Surj}

\subsection{Harmonic representative and Hard Lefschetz theorem}
In this subsection, we study the convergence of harmonic approximations in the proof of the hard Lefschetz theorem.
We first recall the construction of harmonic approximations and the weak convergence arguments in \cite[Steps~1--3 of the proof of Theorem~3.1]{QZ26} (see also \cite[Section~2.4.2]{DPS01} and \cite[Section~3.1, Steps~1 and~2]{Mat22}).
We then establish the strong convergence in Proposition~\ref{prop:strong convergence}..

Fix the following setting and notation.
\begin{itemize}
    \item[$\bullet$] $(X,\omega)$ is a holomorphically convex K\"ahler manifold of dimension $n$,
    \item[$\bullet$] $f:X\to S$ is a proper surjective holomorphic morphism from $X$ to a reduced Stein space $S$ of dimension $m$,
    \item[$\bullet$] $\pi:S\to\mathbb{C}^N$ is a proper embedding of $S$ into $(\mathbb{C}^N,(t^1,\ldots,t^N))$,
    %\item[$\bullet$] $\Psi:S\to[0,+\infty)$ is a smooth strictly psh exhaustion function on $S$ defined by $\Psi:=\pi^\ast(\sum_{j=1}^{N}|t^j|^2)$,
    \item[$\bullet$] $\Phi$ is a smooth psh exhaustion function on $X$ and $X_c:=\{\Phi<c\}$ is a sublevel set on $X$ for every $c\in\mathbb{R}$.
    Note that $X_c$ is also a holomorphically convex manifold and $\sup_{X_c}|\Phi|+|d\Phi|<+\infty$.
    \item[$\bullet$] $(L,h)$ is a pseudo-effective line bundle on $X$, that is, $h$ is a singular Hermitian metric on $L$ with $i\Theta_{L,h}\geq 0.$
\end{itemize}
On $X_c$, we obtain a family of singular Hermitian metrics $\{h_\varepsilon\}_{0<\varepsilon\ll1}$ on $L|_{X_c}$ by Demailly's equisingular approximation Theorem \ref{thm:equisingular} such that
\begin{itemize}
    \item[$\bullet$] $h_\varepsilon$ is smooth on $Y_\varepsilon:=X_c\setminus Z_\varepsilon$ for some proper subvariety $Z_\varepsilon$,
    \item[$\bullet$] $h_{\varepsilon''}\leq h_{\varepsilon'}\leq h$ when $0<\varepsilon'<\varepsilon'',$ and $\lim_{\varepsilon\to0}h_\varepsilon=h,$
    \item[$\bullet$] $\mathcal{I}(h_\varepsilon)=\mathcal{I}(h)$,
    \item[$\bullet$] $i\Theta_{L,h_\varepsilon}\geq-\varepsilon\omega.$
\end{itemize}
Let $\omega_\varepsilon$ be the complete K\"{a}hler metric on $Y_\varepsilon$ constructed in \cite{Dem82,Fuj12}
Then $\omega_{\varepsilon}=\ddbar\Phi_{\varepsilon}$ for some bounded function $\Phi_{\varepsilon}$ on a neighborhood of every $p\in X_c$.
We define $\omega_{\varepsilon,\delta}:=\omega+\delta\omega_\varepsilon$ for $\delta>0$,
then $\omega_{\varepsilon,\delta}$ is also a complete K\"{a}hler metric on $Y_\varepsilon$ such that $\omega_{\varepsilon,\delta}=\ddbar\Phi_{\varepsilon,\delta}$ for some bounded function $\Phi_{\varepsilon,\delta}$ on a neighborhood of every $p\in X_c$, and $\omega_{\varepsilon,\delta}\geq\omega$.
Moreover, $\lim_{\delta\to 0}\omega_{\varepsilon,\delta}=\omega$.

Consider the $L^2$-space
$$L^{n,q}_{(2)}(L)_{\varepsilon,\delta}:=L^{n,q}_{(2)}(Y_\varepsilon,L)_{h_\varepsilon,\omega_{\varepsilon,\delta}}$$
and the orthogonal decomposition
$$L^{n,q}_{(2)}(L)_{\varepsilon,\delta}=\overline{\operatorname{Im}\bar\partial}
\oplus\mathscr{H}^{n,q}_{\varepsilon,\delta}(L)
\oplus\overline{\operatorname{Im}\bar\partial^\ast_{\varepsilon,\delta}}$$
where
$$\mathscr{H}^{n,q}_{\varepsilon,\delta}(L)=\mathscr{H}^{n,q}_{h_\varepsilon,\omega_{\varepsilon,\delta}}(Y_\varepsilon,L)\quad \text{and}\quad
\bar\partial^\ast_{\varepsilon,\delta}:=\bar\partial^\ast_{h_\varepsilon,\omega_{\varepsilon,\delta}}.$$
For any $u\in\operatorname{Ker}\bar\partial\ \text{in}\ L^{n,q}_{(2)}(X_c,L)_{h,\omega}$, we have the following inequality by Lemma~\ref{lemma:computation}:
\begin{equation} \label{inequality}
    \|u\|_{\varepsilon,\delta}:=\|u\|_{h_\varepsilon,{\omega_{\varepsilon,\delta}}}\leq\|u\|_{h,{\omega_{\varepsilon,\delta}}}\leq\|u\|_{h,\omega}<+\infty.
\end{equation} 
Hence $u\in \operatorname{Ker}\bar\partial\ \text{in}\ L^{n,q}_{(2)}(L)_{\varepsilon,\delta}$ and $u$ has the unique decomposition
$$u=P_{\varepsilon,\delta}+u_{\varepsilon,\delta}\ \text{for some } P_{\varepsilon,\delta}\in\overline{\operatorname{Im}\bar\partial}\ \text{and } u_{\varepsilon,\delta}\in\mathscr{H}^{n,q}_{\varepsilon,\delta}(L)$$
for every $\varepsilon,\delta>0$.

We use the notation $\llangle \cdot,\cdot \rrangle_{\varepsilon,\delta}$ to denote the global inner product 
$\llangle \cdot,\cdot \rrangle_{h_\varepsilon,\omega_{\varepsilon,\delta}}$, 
and the notation $*_{\varepsilon,\delta}$ to denote the Hodge star operator with respect to $\omega_{\varepsilon,\delta}$.

\begin{proposition}\label{prop:weakly convergence 1}
    For any $\varepsilon>0$, there exist a subsequence $\{\delta_\nu\}_{\nu=1}^\infty$ of $\{\delta\}$ (for simplicity, we use the same notation $\{\delta\}$ for $\{\delta_\nu\}$) and an $L$-valued $(n,q)$-form
    $u_\varepsilon\in L^{n,q}_{(2)}(L)_{h_\varepsilon,\omega}$ such that
    
    \begin{itemize}
        \item[(1)] for any fixed $\delta_0>0$, 
        $u_{\varepsilon,\delta}$ converges to $u_\varepsilon$ weakly in $L^{n,q}_{(2)}(L)_{\varepsilon,\delta_0}$, as $\delta\to 0$,
        \item[(2)] $ \|u_\varepsilon\|_{h_\varepsilon,\omega}\leq \varliminf\limits_{\delta_0\to 0}\|u_\varepsilon\|_{\varepsilon,\delta_0} \leq \varliminf\limits_{\delta\to 0}\|u_{\varepsilon,\delta}\|_{\varepsilon,\delta}\leq
        \|u\|_{h,\omega}<+\infty$,
        
        \item[(3)] $u-u_\varepsilon\in\operatorname{Im}\bar\partial \text{ in } L^{n,q}_{(2,\loc)}(L)_{h_\varepsilon,\omega}$,
    \end{itemize} 
\end{proposition}

\begin{proof}
     For any fixed $\varepsilon,\delta_0>0$ and $0<\delta<\delta_0,$ Lemma \ref{lemma:computation} and inequality (\ref{inequality}) show that
    $$\|u_{\varepsilon,\delta}\|_{\varepsilon,\delta_0}\leq\|u_{\varepsilon,\delta}\|_{\varepsilon,\delta}\leq\|u\|_{\varepsilon,\delta}\leq\|u\|_{h,\omega}.$$
    Hence $\{u_{\varepsilon,\delta}\}$ is uniformly bounded in $L^{n,q}_{(2)}(L)_{\varepsilon,\delta_0}$.
    Therefore, there exist a subsequence $\{\delta_\nu\}_{\nu=1}^\infty$ of $\{\delta\}$ independent of $\delta_0$ by Cantor's diagonal argument and an element
    $u_\varepsilon^{\delta_0}\in L^{n,q}_{(2)}(L)_{\varepsilon,\delta_0}$ such that
    $u_{\varepsilon,\delta_\nu}$ converges to $u_\varepsilon^{\delta_0}$  weakly in $L^{n,q}_{(2)}(L)_{\varepsilon,\delta_0}$.
    It is easy to see that $u_\varepsilon^{\delta_0}$ does not depend on $\delta_0$, since
    $u_{\varepsilon,\delta_\nu}$ converges to $u_\varepsilon^{\delta_0}$ weakly in not only $L^{n,q}_{(2)}(L)_{\varepsilon,\delta_0}$ but also $L^{n,q}_{(2)}(L)_{\varepsilon,\delta_0'}$ for any $\delta_0'>\delta_0$
    thanks to Lemma \ref{lemma:computation} and the uniqueness of the weak limit. We denote this limit by $u_\varepsilon$.
    Then we have the following estimates:
    $$\|u_\varepsilon\|_{\varepsilon,\delta_0}\leq\varliminf_{\delta_\nu\to 0} \|u_{\varepsilon,\delta_\nu}\|_{\varepsilon,\delta_0}\leq
    \varliminf_{\delta_\nu\to 0}\|u_{\varepsilon,\delta_\nu}\|_{\varepsilon,\delta_\nu}\leq\|u\|_{h,\omega}<+\infty.$$
    Then Fatou's lemma yields
    $$\|u_\varepsilon\|^2_{h_\varepsilon,\omega}=\int_{Y_\varepsilon}|u_\varepsilon|^2_{h_\varepsilon,\omega} dV_\omega\leq
    \varliminf_{\delta_0\to 0}\int_{Y_\varepsilon}|u_\varepsilon|^2_{h_\varepsilon,\omega_{\varepsilon,\delta_0}} dV_{\omega_{\varepsilon,\delta_0}}
    =\varliminf_{\delta_0\to 0}\|u_\varepsilon\|_{\varepsilon,\delta_0}^2.$$
    For simplicity, we use the same notation $\{\delta\}$ for $\{\delta_\nu\}$.

     We consider the following commutative diagram:
    \begin{equation*}
        \begin{tikzcd}
            \operatorname{Ker}\bar\partial\ \text{in}\  L^{n,q}_{(2)}(L)_{\varepsilon,\delta_0}\ar[r,"q_1"]
            & \frac{\operatorname{Ker}\bar\partial}{\operatorname{Im}\bar\partial}\ \text{of}\  L^{n,q}_{(2,\loc)}(L)_{\varepsilon,\delta_0}\ar[r,"f_1","\simeq"']
            & H^q(X_c,K_X\otimes L\otimes\mathcal{I}(h))
            \\
            \operatorname{Ker}\bar\partial\ \text{in}\  L^{n,q}_{(2)}(L)_{h_\varepsilon,\omega}\ar[u,"j_1"]\ar[r,"j_2"]
            &\operatorname{Ker}\bar\partial\ \text{in}\  L^{n,q}_{(2)}(L)_{h_{\varepsilon},\omega}\ar[r,"q_2"]
            &\frac{\operatorname{Ker}\bar\partial}{\operatorname{Im}\bar\partial}\ \text{of}\  L^{n,q}_{(2,\loc)}(L)_{h_{\varepsilon},\omega}.\ar[u,"f_2","\simeq"']
        \end{tikzcd}
    \end{equation*}
    Here $j_1$ and $j_2$ are natural inclusions, $q_1$ and $q_2$ are natural quotient maps, and $f_1$ and $f_2$ are isomorphisms in Lemma \ref{lemma:topo}.
    Note that Lemma \ref{lemma:extension} implies that $\bar\partial$-equations can be extended across analytic subsets.
    Hence all maps in the commutative diagram are well-defined.
    By Lemma \ref{lemma:closed}, we know that
    \begin{align*}
        u-u_{\varepsilon,\delta}\in\overline{\operatorname{Im}\bar\partial}\ \text{in}\ L^{n,q}_{(2)}(L)_{\varepsilon,\delta}&\subset
        \overline{\operatorname{Im}\bar\partial}\ \text{in}\ L^{n,q}_{(2)}(L)_{\varepsilon,\delta_0}\\&\subset
        \overline{\operatorname{Im}\bar\partial}\ \text{in}\ L^{n,q}_{(2,\loc)}(L)_{\varepsilon,\delta_0}=
        \operatorname{Im}\bar\partial\ \text{in}\ L^{n,q}_{(2,\loc)}(L)_{\varepsilon,\delta_0}.
    \end{align*}
    As $\delta\to 0$, we obtain
    $$u-u_\varepsilon\in\overline{\operatorname{Im}\bar\partial}\ \text{in}\ L^{n,q}_{(2)}(L)_{\varepsilon,\delta_0}\subset\operatorname{Im}\bar\partial\ \text{in}\ L^{n,q}_{(2,\loc)}(L)_{\varepsilon,\delta_0}.$$
    It follows that $q_1(u-u_\varepsilon)=0$.
    Hence, we have $q_2(u-u_\varepsilon)=0.$
    This shows that $u-u_\varepsilon\in\operatorname{Im}\bar\partial \text{ in } L^{n,q}_{(2,\loc)}(L)_{h_\varepsilon,\omega}$ by the commutativity of the diagram. This completes the proof of (3).
           
\end{proof}

For simplicity, we denote $$L^{n-q,0}_{(2)}(L)_{\varepsilon,\delta}:=L^{n-q,0}_{(2)}(Y_\varepsilon,L)_{h_\varepsilon,\omega_{\varepsilon,\delta}} \text{ and } L^{n-q,0}_{(2)}(L)_{h_\varepsilon,\omega}:=L^{n-q,0}_{(2)}(X_c,L)_{h_\varepsilon,\omega}.$$
We also denote $\Lambda_{\varepsilon,\delta}:=\Lambda_{\omega_{\varepsilon,\delta}}$.
We have the following proposition.

\begin{proposition}\label{prop:weakly convergence 2}
    Up to a subsequence (for simplicity, we use the same notation), we have the following
    \begin{itemize}
        \item[(1)] for any $\varepsilon>0$,  $*_{\varepsilon,\delta}u_{\varepsilon,\delta}$ converges to $*u_\varepsilon$ weakly in
        $L^{n-q,0}_{(2)}(L)_{h_\varepsilon,\omega}$ as $\delta\to 0,$
        \item[(2)] $\|*u_\varepsilon\|_{h_\varepsilon,\omega}\leq\varliminf_{\delta\to 0}\|*_{\varepsilon,\delta}u_{\varepsilon,\delta}\|_{h_\varepsilon,\omega}\leq
        \varliminf_{\delta\to 0}\|*_{\varepsilon,\delta}u_{\varepsilon,\delta}\|_{\varepsilon,\delta}\leq\|u\|_{h,\omega}$.
    \end{itemize}
    Moreover, there exists an $L$-valued $(n,q)$-form $u_0\in L^{n,q}_{(2)}(X_c,L)_{h,\omega}$ such that,
    \begin{itemize}
        \item[(3)] for any $\varepsilon_0>0$, $*u_\varepsilon$ converges to $*u_0$ weakly in $L^{n-q,0}_{(2)}(L)_{h_{\varepsilon_0},\omega}$,
        \item[(4)] $\|u_0\|_{h,\omega}\leq\varliminf_{\varepsilon\to 0}\|u_\varepsilon\|_{h_\varepsilon,\omega}\leq \|u\|_{h,\omega}$,
        \item[(5)] $\ast u_0\in H^0(X_c,\Omega^{n-q}_X\otimes L\otimes\mathcal{I}(h)),$
        \item[(6)] $u-u_0\in \operatorname{Im}\bar\partial \text{ in } L^{n,q}_{(2,\loc)}(X_c,L)_{h,\omega}$,
        \item[(7)] $u_0\in\mathscr{H}^{n,q}_{h,\omega}(X_c,L)$,
        \item[(8)] Let $\Phi'$ be a smooth psh function on $X_c$ satisfying $\sup_{X_c}|\Phi'|+|d\Phi'|<+\infty$, we have $(\bar\partial\Phi')^\ast u_0=0$. Assume that the sublevel set $W_d:=\{\Phi'<d \}\Subset X_c$ for some $d\in \mathbb{R}$, then 
         $u_0 \in \mathscr{H}^{n,q}_{h,\omega}(W_d,L)$.
        In particular, $u_0\in\mathscr{H}^{n,q}_{h,\omega}(X_b,L)$ for $b\leq c$,
        \item[(9)] if $u\in\bigcap_{b<c}\mathscr{H}^{n,q}_{h,\omega}(X_b,L)$, we have $u=u_0$. 
        In this case, $*u$ is holomorphic.
        \item[(10)] $D'_h*u_0=0$ in the sense of currents on $X_c$.
    \end{itemize}
\end{proposition}

\begin{proof}
    We fix $\varepsilon_0>0$ and consider the weak limit of $u_\varepsilon$ in the $L^2$-space $L^{n,q}_{(2)}(L)_{h_{\varepsilon_0},\omega}$.
    
    For $0<\varepsilon\ll\varepsilon_0$, we have
    $$\|u_\varepsilon\|_{h_{\varepsilon_0},\omega}\leq\|u_\varepsilon\|_{h_\varepsilon,\omega}\leq\|u\|_{h,\omega}.$$
    By taking a subsequence, we assume that
    $u_\varepsilon$ converges to $u_0$ weakly in  $L^{n,q}_{(2)}(L)_{h_{\varepsilon_0},\omega}$ as $\varepsilon\to0$
    according to the same argument as above.
    Actually, we can show that $u_0\in L^{n,q}_{(2)}(L)_{h,\omega}$ by the following estimate:
    $$\int_{X_c}|u_0|^2_{h_{\varepsilon_0},\omega} dV_\omega\leq\varliminf_{\varepsilon\to 0}\int_{X_c}|u_\varepsilon|^2_{h_{\varepsilon_0},\omega} dV_\omega
    \leq\varliminf_{\varepsilon\to 0}\int_{X_c}|u_\varepsilon|^2_{h_\varepsilon,\omega} dV_\omega,$$
    $$\int_{X_c}|u_0|^2_{h,\omega} dV_\omega\leq\varliminf_{\varepsilon_0\to 0}\int_{X_c}|u_0|^2_{h_{\varepsilon_0},\omega} dV_\omega
    \leq\varliminf_{\varepsilon\to 0}\int_{X_c}|u_\varepsilon|^2_{h_\varepsilon,\omega} dV_\omega\leq
    \|u\|^2_{h,\omega}<+\infty.$$

    We now consider $v_{\varepsilon,\delta}:=*_{\varepsilon,\delta} u_{\varepsilon,\delta}\in L^{n-q,0}_{(2)}(L)_{\varepsilon,\delta}.$
    
    Since the Hodge star operator $\ast_{\varepsilon,\delta}$ preserves the pointwise norm, Lemma \ref{lemma:computation} shows that
    $$\|v_{\varepsilon,\delta}\|_{h_\varepsilon,\omega}\leq\|v_{\varepsilon,\delta}\|_{\varepsilon,\delta}=\|u_{\varepsilon,\delta}\|_{\varepsilon,\delta}\leq\|u\|_{h,\omega}<+\infty.$$
    This implies that $\{v_{\varepsilon,\delta}\}$ is uniformly bounded in $L^{n-q,0}_{(2)}(L)_{h_\varepsilon,\omega}$.
    We may assume that $v_{\varepsilon,\delta}$ converges to $v_\varepsilon$ weakly in
    $L^{n-q,0}_{(2)}(L)_{h_\varepsilon,\omega}$ as $\delta\to 0.$ We have
    $$\|v_\varepsilon\|_{h_\varepsilon,\omega}\leq\varliminf_{\delta\to 0}\|v_{\varepsilon,\delta}\|_{h_\varepsilon,\omega}\leq
    \varliminf_{\delta\to 0}\|v_{\varepsilon,\delta}\|_{\varepsilon,\delta}\leq\|u\|_{h,\omega}<+\infty.$$
    Then we fix $\varepsilon_0>0$ and consider the weak limit of $v_\varepsilon$ in $L^{n-q,0}_{(2)}(L)_{h_{\varepsilon_0},\omega}.$
    
    For $0<\varepsilon\ll\varepsilon_0,$ we have
    $$\|v_\varepsilon\|_{h_{\varepsilon_0},\omega}\leq\|v_\varepsilon\|_{h_\varepsilon,\omega}\leq\|u\|_{h,\omega}<+\infty.$$
    By taking a subsequence and Cantor's diagonal argument, we may assume that $v_\varepsilon$ converges to $v_0$ weakly in
    $L^{n-q,0}_{(2)}(L)_{h_{\varepsilon_0},\omega}$ for any $\varepsilon_0>0.$
    The following is the standard procedure in the proof of the hard Lefschetz theorem (see \cite{DPS01,MZ19}).
    
    Bochner-Kodaira-Nakano identity (Proposition \ref{prop:BKN}) implies that
    $$\|D'^\ast_{\varepsilon,\delta}u_{\varepsilon,\delta}\|^2_{\varepsilon,\delta}+\llangle i\Theta_{L,h_\varepsilon}\Lambda_{\varepsilon,\delta} u_{\varepsilon,\delta},u_{\varepsilon,\delta}\rrangle_{\varepsilon,\delta}=
    \|\bar\partial u_{\varepsilon,\delta}\|^2_{\varepsilon,\delta}+\|\bar\partial^\ast_{\varepsilon,\delta}u_{\varepsilon,\delta}\|^2_{\varepsilon,\delta}=0.$$
    The curvature condition $i\Theta_{L,h_\varepsilon}\geq-\varepsilon\omega\geq-\varepsilon\omega_{\varepsilon,\delta}$ shows that
    $$\|D'^\ast_{\varepsilon,\delta}u_{\varepsilon,\delta}\|^2_{\varepsilon,\delta}\leq\varepsilon q\|u\|^2_{h,\omega}.$$
    Thus, $$\|\bar\partial v_{\varepsilon,\delta}\|^2_{\varepsilon,\delta}\leq\varepsilon q\|u\|^2_{h,\omega}.$$
    
    We have $ u_{\varepsilon,\delta}=c_{n-q}\,\omega^q_{\varepsilon,\delta}\wedge v_{\varepsilon,\delta}/q!$ on $Y_\varepsilon$. By taking the limit on $Y_\varepsilon$ in the sense of currents, we obtain $u_{\varepsilon}=c_{n-q}\omega^q\wedge v_{\varepsilon}/q!$ in the sense of currents on $Y_\varepsilon$.
    Thus for any fixed $\varepsilon_0$,
    $$u_{\varepsilon}=c_{n-q}\frac{\omega^q}{q!}\wedge v_{\varepsilon} \in L^{n,q}_{(2)}(X_c,L)_{h_{\varepsilon_0},\omega}.$$
    Similarly, we obtain that 
    $$ u_0=\frac{c_{n-q}}{q!}\omega^q\wedge v_0 \in L^{n,q}_{(2)}(X_c,L)_{h,\omega}.$$
    
    Consider the norm of $L$-valued $(n-q,1)$-forms given by $\int_{Y_\varepsilon} |\bullet|_{\varepsilon,\delta}^2 dV_\omega$, we have
    $$\int_{Y_\varepsilon} |\bar{\partial} v_{\varepsilon, \delta}|_{\varepsilon, \delta}^2 dV_\omega \leq \int_{Y_\varepsilon} |\bar{\partial} v_{\varepsilon, \delta}|_{\varepsilon, \delta}^2 dV_{\omega_{\varepsilon,\delta}} \leq \varepsilon q \|u\|_{h, \omega}^2.$$
    Similar to the argument above, combining with the continuity of the differentiation operator in the sense of currents, we know that for any $\varepsilon > 0$, after taking an appropriate subsequence (for the sake of simplicity, we still use the same notation), for any fixed $\delta_0 > 0$, $\bar{\partial} v_{\varepsilon, \delta}$ weakly converges to $\bar{\partial} v_\varepsilon$ with respect to the norm $\int_{Y_\varepsilon} |\bullet|_{\varepsilon, \delta_0}^2 dV_\omega$ as $\delta \to 0$, and 
    $$\int_{Y_\varepsilon} |\bar{\partial} v_\varepsilon|_{h_\varepsilon, \omega}^2 dV_\omega \leq \varepsilon q \|u\|_{h, \omega}^2.$$
    Similarly, by taking a subsequence, we may assume that $\bar{\partial} v_\varepsilon$ weakly converges to $\bar{\partial} v_0$ with respect to the norm $\int_{X_c} |\bullet|_{h_{\varepsilon_0}, \omega}^2 dV_\omega$ as $\varepsilon \to 0$, and
    $$\int_{X_c} |\bar{\partial} v_0|_{h, \omega}^2 dV_\omega \leq \varliminf_{\varepsilon_0 \to 0} \int_{X_c} |\bar{\partial} v_0|_{h_{\varepsilon_0}, \omega}^2 dV_\omega 
    \leq \varliminf_{\varepsilon \to 0} \int_{X_c} |\bar{\partial} v_\varepsilon|_{h_\varepsilon, \omega}^2 dV_\omega=0.$$
    Therefore, $\ast u_0\in H^0(X_c,\Omega^{n-q}_X\otimes L\otimes\mathcal{I}(h))$. 
    In particular, $u_0$ is a smooth differential form.
    This completes the proof of (1)--(5).\\
    
    (6) We consider the following commutative diagram:
    \begin{equation*}
        \begin{tikzcd}
            \operatorname{Ker}\bar\partial\ \text{in}\  L^{n,q}_{(2)}(L)_{h_{\varepsilon_0},\omega}\ar[r,"q_2"]
            &\frac{\operatorname{Ker}\bar\partial}{\operatorname{Im}\bar\partial} \text{ of }  L^{n,q}_{(2,\loc)}(L)_{h_{\varepsilon_0},\omega}\ar[r,"f_2","\simeq"']
            & H^q(X_c,K_X\otimes L\otimes\mathcal{I}(h_{\varepsilon_0}))
            \\
            \operatorname{Ker}\bar\partial\ \text{in}\  L^{n,q}_{(2)}(L)_{h,\omega}\ar[u,"j_3"]\ar[r,"q_3"]
            &\frac{\operatorname{Ker}\bar\partial}{\operatorname{Im}\bar\partial}\ \text{of}\  L^{n,q}_{(2,\loc)}(L)_{h,\omega}\ar[r,"f_3","\simeq"']
            & H^q(X_c,K_X\otimes L\otimes\mathcal{I}(h)).\ar[u,"="]
        \end{tikzcd}
    \end{equation*}
    Here $j_3$ is the natural inclusion, $q_3$ is the natural quotient map, and $f_3$ is the isomorphism in Lemma \ref{lemma:topo}.
    By the argument in Proposition~\ref{prop:weakly convergence 1}, we know $q_2(u-u_\varepsilon)=0$. 
    Therefore, $q_2(u-u_0)=0$.
    Then by the commutative diagram, we have $q_3(u-u_0)=0$.
    This implies that $u-u_0\in \operatorname{Im}\bar\partial \text{ in } L^{n,q}_{(2,\loc)}(X_c,L)_{h,\omega}$.\\
    
    (7) For every $w \in \operatorname{Dom}\bar\partial\subset L^{n,q-1}_{(2)}(X_c,L)_{h,\omega}$ and $t\in\mathbb C$, the weak convergence in Proposition~\ref{prop:weakly convergence 1}, applied with a fixed $\delta_0>0$, gives
    $$\|u_\varepsilon+t\bar\partial w\|_{\varepsilon,\delta_0}^2\leq\varliminf_{\delta\to0}
    \|u_{\varepsilon,\delta}+t\bar\partial w\|_{\varepsilon,\delta_0}^2 \leq\varliminf_{\delta\to0}\|u_{\varepsilon,\delta}+t\bar\partial w\|_{\varepsilon,\delta}^2.$$
    Letting $\delta_0\to0$ and using Fatou's lemma, we obtain
    $$\|u_\varepsilon+t\bar\partial w\|_{h_\varepsilon,\omega}^2\leq\varliminf_{\delta\to0}\|u_{\varepsilon,\delta}+t\bar\partial w\|_{\varepsilon,\delta}^2.$$
    Similarly, for fixed $\varepsilon_0>0$, using the weak convergence of $u_\varepsilon$ with respect to $h_{\varepsilon_0}$ and letting $\varepsilon_0\to0$,
    we get
    $$\|u_0+t\bar\partial w\|_{h,\omega}^2\leq\varliminf_{\varepsilon\to0} \varliminf_{\delta\to0}\|u_{\varepsilon,\delta}+t\bar\partial w\|_{\varepsilon,\delta}^2.$$
    The harmonicity of $u_{\varepsilon,\delta}$ gives
    $$\llangle\bar\partial w,u_{\varepsilon,\delta}\rrangle_{\varepsilon,\delta}=0.$$
    Consequently, for every $t\in\mathbb C$,
    $$\|u_{\varepsilon,\delta}+t\bar\partial w\|_{\varepsilon,\delta}^2=\|u_{\varepsilon,\delta}\|_{\varepsilon,\delta}^2+|t|^2\|\bar\partial w\|_{\varepsilon,\delta}^2\\
    \leq\|u\|_{h,\omega}^2+|t|^2\|\bar\partial w\|_{h,\omega}^2.$$
    The lower semi-continuity implies
    $$\|u_0+t\bar\partial w\|_{h,\omega}^2\leq\|u\|_{h,\omega}^2+|t|^2\|\bar\partial w\|_{h,\omega}^2.$$
    Hence, we obtain
    $$2\operatorname{Re}\llangle t\bar\partial w,u_0\rrangle_{X_c,h,\omega}\leq\|u\|_{h,\omega}^2-\|u_0\|_{h,\omega}^2.$$
    Since $t\in\mathbb C$ is arbitrary, we have 
    $\llangle\bar\partial w,u_0 \rrangle_{X_c,h,\omega}=0.$\\

    (8) Put $\eta:=e^{\Phi'}$. 
    Since $\Phi'$ and $|d\Phi'|_\omega$ are bounded on $X_c$, there is a constant $C>0$, such that
    $$\|\sqrt\eta\,D_{\varepsilon,\delta}^{\prime *}u_{\varepsilon,\delta}\|^2_{\varepsilon,\delta}\leq Cq\varepsilon\|u\|^2_{h,\omega},
    \quad\text{and}\quad\|\sqrt\eta\,(\partial\Phi')^*u_{\varepsilon,\delta}\|^2_{\varepsilon,\delta}\leq C\|u\|^2_{h,\omega}.$$
    Applying Proposition~\ref{prop:tBKN} on $(Y_\varepsilon,\omega_{\varepsilon,\delta})$ and using the harmonicity of $u_{\varepsilon,\delta}$, we obtain
    \begin{align*}
        \|\sqrt\eta\,\bar\partial\Phi'\wedge u_{\varepsilon,\delta}\|_{\varepsilon,\delta}^2 = &\|\sqrt\eta\,(D_{\varepsilon,\delta}^{\prime\ast}-(\partial\Phi')^\ast) u_{\varepsilon,\delta}\|_{\varepsilon,\delta}^2 
        +\llangle\eta\,i\Theta_{L,h_\varepsilon}\Lambda_{\varepsilon,\delta}u_{\varepsilon,\delta},u_{\varepsilon,\delta}\rrangle_{\varepsilon,\delta}\\   
        &+\llangle\eta\,i\partial\bar\partial\Phi'\Lambda_{\varepsilon,\delta}u_{\varepsilon,\delta},u_{\varepsilon,\delta}\rrangle_{\varepsilon,\delta}.
    \end{align*}
    Since $\Phi'$ is real-valued and $\partial\Phi'\wedge u_{\varepsilon,\delta}=0$, this gives
    $$\|\sqrt\eta\,(\partial\Phi')^*u_{\varepsilon,\delta}\|_{\varepsilon,\delta}^2=\|\sqrt\eta\,\bar\partial\Phi'\wedge u_{\varepsilon,\delta}\|_{\varepsilon,\delta}^2 +\|\sqrt\eta\,(\bar\partial\Phi')^*u_{\varepsilon,\delta}\|_{\varepsilon,\delta}^2.$$
    Then we obtain
    \begin{align*}
        &\|\sqrt\eta\,(\bar\partial\Phi')^*u_{\varepsilon,\delta}\|_{\varepsilon,\delta}^2 +\|\sqrt\eta\,D_{\varepsilon,\delta}^{\prime*}u_{\varepsilon,\delta}\|_{\varepsilon,\delta}^2 
        +\llangle\eta\,i\partial\bar\partial\Phi'\Lambda_{\varepsilon,\delta}u_{\varepsilon,\delta},u_{\varepsilon,\delta}\rrangle_{\varepsilon,\delta}   \\
        \leq&2\operatorname{Re}\llangle\sqrt\eta\,D_{\varepsilon,\delta}^{\prime *}u_{\varepsilon,\delta},\sqrt\eta\,(\partial\Phi')^*u_{\varepsilon,\delta}\rrangle_{\varepsilon,\delta} 
        +\varepsilon q \|\sqrt\eta\,u_{\varepsilon,\delta}\|_{\varepsilon,\delta}^2.
    \end{align*}
    Therefore, we have
    $$\|\sqrt\eta\,(\bar\partial\Phi')^*u_{\varepsilon,\delta}\|_{\varepsilon,\delta}^2
    \leq\bigl(C\sqrt{\varepsilon}+C\varepsilon\bigr)\|u\|_{h,\omega}^2.$$
    Since $\eta$ is bounded below, it follows that
    $$\|(\bar\partial\Phi')^*u_{\varepsilon,\delta}\|_{\varepsilon,\delta}^2\leq C(\sqrt\varepsilon+\varepsilon)\|u\|_{h,\omega}^2.$$
    This implies that
    $$\|\partial\Phi'\wedge*_{\varepsilon,\delta}u_{\varepsilon,\delta}\|_{h_\varepsilon,\omega}^2
    \leq\|\partial\Phi'\wedge*_{\varepsilon,\delta}u_{\varepsilon,\delta}\|_{\varepsilon,\delta}^2
    =\|(\bar\partial\Phi')^*u_{\varepsilon,\delta}\|_{\varepsilon,\delta}^2\leq C(\sqrt\varepsilon+\varepsilon)\|u\|_{h,\omega}^2.$$
    Exterior multiplication by $\partial\Phi'$ is a bounded linear operator.
    Thus, letting $\delta\to0$ and using weak lower semi-continuity, we get
    $$\|\partial\Phi'\wedge *u_\varepsilon\|_{h_\varepsilon,\omega}^2\leq C(\sqrt\varepsilon+\varepsilon)\|u\|_{h,\omega}^2.$$
    Fix $\varepsilon_0>0$.
    For $\varepsilon<\varepsilon_0$, we have $h_{\varepsilon_0}\leq h_\varepsilon$.
    The weak convergence of $*u_\varepsilon$ to $*u_0$ in
    $L^{n-q,0}_{(2)}(L)_{h_{\varepsilon_0},\omega}$ therefore gives
    $$\|\partial\Phi'\wedge *u_0\|_{h_{\varepsilon_0},\omega}^2
    \leq\varliminf_{\varepsilon\to0}\|\partial\Phi'\wedge *u_\varepsilon\|_{h_{\varepsilon_0},\omega}^2
    \leq\varliminf_{\varepsilon\to0}C(\sqrt\varepsilon+\varepsilon)\|u\|_{h,\omega}^2=0.$$
    Hence
    $$\partial\Phi'\wedge *u_0=0.$$
    Equivalently,
    $$(\bar\partial\Phi')^*u_0=0\quad\text{on }X_c.$$
    Choose an arbitrary
    $$w\in\operatorname{Dom}\bar\partial\subset L^{n,q-1}_{(2)}(W_d,L)_{h,\omega}.$$
    Let $\chi_\nu:\mathbb R\rightarrow[0,1]$ be smooth functions such that
    $$\chi_\nu(t)=1\quad\text{for }t\leq d-\frac2\nu,\qquad\chi_\nu(t)=0\quad\text{for }t\geq d-\frac1\nu,$$
    and put $\xi_\nu:=\chi_\nu(\Phi')$.
    Then $\operatorname{supp}\xi_\nu\Subset W_d$ and $\xi_\nu\to1$ pointwise on $W_d$.
    By the orthogonality proved above,
    $$0=\llangle\bar\partial(\xi_\nu w),u_0\rrangle_{X_c,h,\omega}  =\llangle\xi_\nu\bar\partial w,u_0 \rrangle_{W_d,h,\omega}
    +\llangle\bar\partial\xi_\nu\wedge w,u_0\rrangle_{W_d,h,\omega}.$$
    Since $(\bar\partial\Phi')^*u_0=0$,
    $$(\bar\partial\xi_\nu)^*u_0=\chi_\nu'(\Phi')(\bar\partial\Phi')^*u_0=0,$$
    the dominated convergence theorem yields
    $$\llangle\bar\partial w,u_0\rrangle_{W_d,h,\omega}=0.$$
    
    (9) We have the following decomposition on any $X_b$, $b<c$:
    \begin{equation*}
        u_0=u_0-u+u\in\operatorname{Im}\bar\partial\text{ in }L^{n,q}_{(2)}(X_b,L)_{h,\omega}\oplus{\mathscr{H}^{n,q}_{h,\omega}(X_b,L)}.
    \end{equation*}
    Hence $\|u_0\|^2_{X_b,h,\omega}=\|u-u_0\|^2_{X_b,h,\omega}+\|u\|^2_{X_b,h,\omega}$.
    Then by (4), we have
    $$\|u\|^2_{X_c,h,\omega}\geq\|u_0\|^2_{X_c,h,\omega}=\|u-u_0\|^2_{X_c,h,\omega}+\|u\|^2_{X_c,h,\omega}\geq\|u\|^2_{X_c,h,\omega}.$$
    Thus $u=u_0$ on $X_c$.
        
    (10) We may assume that $h=e^{-\varphi}$ locally on a small open set $U$.
    Let $\varphi_\nu$ be smooth psh approximation of $\varphi$ given by convolutions.
    For $0\leq\chi\in C_c^\infty(U)$, we have 
    \begin{align*}
        \int_U\chi e^{\varphi_\nu}i\partial\varphi_\nu\wedge\bar\partial\varphi_\nu\wedge\omega^{n-1}
        \leq\int_U\chi i\partial\bar\partial e^{\varphi_\nu}\wedge\omega^{n-1}=\int_U e^{\varphi_\nu}i\partial\bar\partial\chi\wedge\omega^{n-1}\leq C_\chi
    \end{align*}
    for some constant $C_\chi$, since $\varphi_\nu$ are uniformly bounded above on $\supp\chi$.
    Note that $\varphi_\nu$ converges to $\varphi$ in $W^{1,1}_\loc$.
    By Fatou's lemma, we have 
    $$e^\varphi|\bar\partial\varphi|_\omega^2\in L^1_\loc(U).$$
    For any smooth compactly supported $L$-valued $(n,q-1)$-form $\zeta$ on $U$, define $w=e^\varphi\zeta$, which can be regarded as a form on $X_c$.
    We have
    $$\bar\partial w=e^\varphi(\bar\partial\zeta+\bar\partial\varphi\wedge\zeta).$$
    It is easy to see that both $w$ and $\bar\partial w$ are $L^2$ with respect to $h$ and $\omega$.
    Thus by (7), we obtain
    $$\llangle\bar\partial w,u_0\rrangle_{X_c,h,\omega}=0.$$
    This implies that
    \begin{align*}
        0=\int_U e^{-\varphi}*u_0\wedge\overline{\bar\partial(e^\varphi\zeta)}
        =\int_U*u_0\wedge(\partial\bar\zeta+\partial\varphi\wedge\bar\zeta)
        =(-1)^{n-q+1}\int_U(\partial *u_0-\partial\varphi\wedge *u_0)\wedge\bar\zeta.
    \end{align*}
    Here $\partial\varphi\wedge*u_0$ is locally integrable since $\partial\varphi\in L^1_\loc$ and $*u_0$ is holomorphic.
    Since $\zeta$ is arbitrary, this shows that $D'_h*u_0=0$ in the sense of currents.
        
    This completes the proof.
    
\end{proof}

\begin{remark}
	
A proof of Proposition~\ref{prop:weakly convergence 2}~(10) was sketched in \cite[Step~4 of the proof of Theorem~3.1]{QZ26}.
Here we give a direct proof using the orthogonality established in (7).

\end{remark}
	
Define the space 
$$\mathcal{H}^q_c(X,L,h):=\{u\in L^{n,q}_{(2)}(X_c,L)_{h,\omega}~|~ u|_{X_b}\in\mathscr{H}^{n,q}_{h,\omega}(X_b,L) \text{ for every } b\leq c\}.$$
It is easy to see that $\mathcal{H}^q_c(X,L,h)$ is a closed Hilbert subspace of $\mathscr{H}^{n,q}_{h,\omega}(X_c,L)$.
By Proposition~\ref{prop:weakly convergence 2} (5) and (9), we have for any $u\in\mathcal{H}^q_c(X,L,h)$,
$$*u\in H^0(X_c,\Omega^{n-q}_X\otimes L\otimes\mathcal{I}(h)).$$
Moreover, we can obtain the following results. 
\begin{proposition}\label{prop:strong convergence}
    Assume $u\in\mathcal{H}^q_c(X,L,h)$.  
    We have the following
    \begin{enumerate}
        \item $\lim_{\varepsilon\to 0}\varlimsup_{\delta\to 0} \|u-u_{\varepsilon,\delta}\|_{\varepsilon,\delta}=0$.
        \item $\lim_{\varepsilon\to 0}\varlimsup_{\delta\to 0} \|*_{\varepsilon,\delta}u_{\varepsilon,\delta}-*u\|_{h_\varepsilon,\omega}=0$.
        \item Write $h_\varepsilon=h_0e^{-\varphi_\varepsilon}$ and $h=h_0e^{-\varphi}$ for some fixed smooth metric $h_0$. 
        Then $$\lim_{\varepsilon\to 0}\varlimsup_{\delta\to 0} \|*_{\varepsilon,\delta}u_{\varepsilon,\delta}e^{-\varphi_\varepsilon/2}-*ue^{-\varphi/2}\|_{h_0,\omega}=0$$.
    \end{enumerate} 
\end{proposition}
\begin{proof}
    (1) By Proposition~\ref{prop:weakly convergence 2} (9), we have $u_0=u$.
    Therefore, by Proposition~\ref{prop:weakly convergence 1} (2) and Proposition~\ref{prop:weakly convergence 2} (4), we have
    $$\|u\|_{h,\omega}=\lim_{\varepsilon\to 0}\|u_\varepsilon\|_{h_\varepsilon,\omega}.$$ 
    By the construction of $u_{\varepsilon,\delta}$, 
    $$\|u-u_{\varepsilon,\delta}\|^2_{\varepsilon,\delta}=\|u\|^2_{\varepsilon,\delta}-\|u_{\varepsilon,\delta}\|^2_{\varepsilon,\delta}.$$
    Then by Lemma~\ref{lemma:computation} and Proposition~\ref{prop:weakly convergence 1} (2),
    $$\varlimsup_{\delta\to 0}\|u-u_{\varepsilon,\delta}\|^2_{\varepsilon,\delta}\leq \|u\|^2_{h_\varepsilon,\omega} 
    -\|u_\varepsilon\|^2_{h_\varepsilon,\omega}.$$
    This implies that 
    $$\lim_{\varepsilon\to 0}\varlimsup_{\delta\to 0}\|u-u_{\varepsilon,\delta}\|_{\varepsilon,\delta}=0.$$
    
    (2) By Lemma~\ref{lemma:computation}, 
    \begin{align*}
        \|*_{\varepsilon,\delta}u_{\varepsilon,\delta}-*u\|_{h_\varepsilon,\omega} &\leq
        \|*_{\varepsilon,\delta}u_{\varepsilon,\delta}-*_{\varepsilon,\delta}u\|_{h_\varepsilon,\omega}+
        \|*_{\varepsilon,\delta}u-*u\|_{h_\varepsilon,\omega} \\
        &\leq\|u_{\varepsilon,\delta}-u\|_{\varepsilon,\delta}+
        \|*_{\varepsilon,\delta}u-*u\|_{h_\varepsilon,\omega}
    \end{align*}
    Note that Lemma~\ref{lemma:computation} implies that
    $$|*_{\varepsilon,\delta}u|^2_{h_\varepsilon,\omega}dV_{\omega}\leq
    |*_{\varepsilon,\delta}u|^2_{\varepsilon,\delta}dV_{\omega_{\varepsilon,\delta}}\leq
    |u|^2_{h_\varepsilon,\omega}dV_{\omega}.$$
    Then by the dominated convergence theorem and (1), we obtain
    $$\lim_{\varepsilon\to 0}\varlimsup_{\delta\to 0} \|*_{\varepsilon,\delta}u_{\varepsilon,\delta}-*u\|_{h_\varepsilon,\omega}=0.$$
    
    (3) Again, the dominated convergence theorem implies that
    $$\lim_{\varepsilon\to0}\|*u(e^{-\varphi_\varepsilon/2}-e^{-\varphi/2})\|_{h_0,\omega}=0.$$
    Note that 
    \begin{align*}
        \|*_{\varepsilon,\delta}u_{\varepsilon,\delta}e^{-\varphi_\varepsilon/2}-*ue^{-\varphi/2}\|_{h_0,\omega}\leq
        \|*_{\varepsilon,\delta}u_{\varepsilon,\delta}-*u\|_{h_\varepsilon,\omega}+
        \|*u(e^{-\varphi_\varepsilon/2}-e^{-\varphi/2})\|_{h_0,\omega}.
    \end{align*}
    Then by (2), we obtain
    $$\lim_{\varepsilon\to 0}\varlimsup_{\delta\to 0} \|*_{\varepsilon,\delta}u_{\varepsilon,\delta}e^{-\varphi_\varepsilon/2}-*ue^{-\varphi/2}\|_{h_0,\omega}=0.$$
    
\end{proof}

We now deduce the following theorem from Proposition~\ref{prop:weakly convergence 2} (cf. \cite[Theorem~3.4 and Corollary~3.7~(4)]{QZ26} and \cite[Theorem~5.2~(i), (iv)]{Tak95}).

\begin{theorem} \label{thm:relative compact}
    In the same situation as above, we have the following:
    \begin{itemize}
        \item[(1)] The definition of $\mathcal{H}^{n,q}(X,L,h,\Phi)$ does not depend on the choice of the smooth psh exhaustion function $\Phi$.
        \item[(2)] The natural quotient map
        $$\iota: \mathcal{H}^{n,q}(X,L,h,\Phi)=\bigcap_{c\in\mathbb{R}}{\mathscr{H}^{n,q}_{h,\omega}(X_c,L)} \rightarrow H^q(X, K_X\otimes L\otimes \mathcal{I}(h))$$
        is an isomorphism.
                       
        Every holomorphic $(n-q)$-form $v$ in the diagram satisfies $D'_hv=0$ and $\partial\Phi\wedge v=0$.
                \item[(3)] If $V$ is a Stein open subset of $S$ provided with a smooth strictly psh exhaustion function $\psi$,
        then the restriction homomorphism $r_V:\mathcal{H}^{n,q}(X,L,h,\Phi)\to\mathcal{H}^{n,q}(f^{-1}(V),L,h,f^\ast\psi)$ is well-defined.
    \end{itemize}
\end{theorem}

\begin{proof}
    (1) We need to show $\mathcal{H}^{n,q}(X,L,h,\Phi)=\mathcal{H}^{n,q}(X,L,h,\Phi')$ for any smooth psh exhaustion functions $\Phi$ and $\Phi'$.
    
    For any $u\in\mathcal{H}^{n,q}(X,L,h,\Phi)= \bigcap_{c\in\mathbb{R}}\mathscr{H}^{n,q}_{h,\omega}(X_c,L)$, 
    we can construct an $L$-valued $(n,q)$-form $u_{0,c}$ on $X_c$ for fixed $c$ by Proposition~\ref{prop:weakly convergence 2}. 
    By Proposition~\ref{prop:weakly convergence 2} (9), $u_{0,c}=u$ on $X_c$. 
    Then by Proposition~\ref{prop:weakly convergence 2} (8) proved above,
    $u\in\mathcal{H}^{n,q}(X,L,h,\Phi')$.
    This shows that 
    $$\mathcal{H}^{n,q}(X,L,h,\Phi)\subset\mathcal{H}^{n,q}(X,L,h,\Phi').$$
    The converse holds similarly.
    \\
    
    (2) For any $u\in\operatorname{Ker}\bar\partial$ in $L^{n,q}_{(2,\loc)}(X,L)_{h,\omega}$,
    we have $u\in\operatorname{Ker}\bar\partial$ in $L^{n,q}_{(2)}(X_c,L)_{h,\omega}$ for all $c<+\infty$.
    There exists $u_{0,c}$ on $X_c$ such that
    \begin{equation*}
        \left\{
        \begin{aligned}
            &u|_{X_c}=u-u_{0,c}+u_{0,c}, \\
            &u-u_{0,c}\in\operatorname{Im}\bar\partial\text{ in }L^{n,q}_{(2,\loc)}(X_c,L)_{h,\omega}, \\
            &*u_{0,c}\in H^0(X_c,\Omega_X^{n-q}\otimes L\otimes\mathcal{I}(h)), \\
            &u_{0,c}\in\bigcap_{c'<c}{\mathscr{H}^{n,q}_{h,\omega}(X_{c'},L)},
        \end{aligned}\right.
    \end{equation*}
    according to Proposition~\ref{prop:weakly convergence 2} and (1) proved above.
    Hence for any $c'<c$, we have
    \begin{equation*}
        u|_{X_{c'}}=u-u_{0,c}+u_{0,c}\in\operatorname{Im}\bar\partial\text{ in }L^{n,q}_{(2)}(X_{c'},L)_{h,\omega}\oplus{\mathscr{H}^{n,q}_{h,\omega}(X_{c'},L)}.
    \end{equation*}
    Similarly, for any $c''>c>c'$, there exists $u_{0,c''}$ such that
    \begin{equation*}
        u|_{X_{c'}}=u-u_{0,c''}+u_{0,c''}\in\operatorname{Im}\bar\partial\text{ in }L^{n,q}_{(2)}(X_{c'},L)_{h,\omega}\oplus{\mathscr{H}^{n,q}_{h,\omega}(X_{c'},L)}.
    \end{equation*}
    This means that $u_{0,c''}=u_{0,c}$ on $X_{c'}$. Since $c''$ and $c$ are arbitrary, we get a form $u_0$ defined on the whole $X$ such that
    \begin{equation*}
        \left\{
        \begin{aligned}
            &u=u-u_0+u_0, \\
            &u-u_0\in\operatorname{Im}\bar\partial\text{ in }L^{n,q}_{(2,loc)}(X_c,L)_{h,\omega}, \forall\ c<+\infty, \\
            &\ast u_0\in H^0(X,\Omega_X^{n-q}\otimes L\otimes\mathcal{I}(h)), \\
            &u_0\in\bigcap_{c<+\infty}{\mathscr{H}^{n,q}_{h,\omega}(X_{c},L)}.
        \end{aligned}\right.
    \end{equation*}
    Therefore, we have $[u|_{X_c}]=[u_0|_{X_c}]$. Prill's lemma (Lemma \ref{lemma:Prill}) and the topological structure imply
    $[u]=[u_0]$ in $H^q(X,K_X\otimes L\otimes\mathcal{I}(h))$.
    
    Actually, $u_0|_{X_c}$ is the orthogonal projection of $u|_{X_c}$ onto ${\mathscr{H}^{n,q}_{h,\omega}(X_{c},L)}$.
    Thus we always get the same $u_0$ when we consider $u+\bar\partial v$ for $v\in L^{n,q-1}_{(2,\loc)}(X,L)_{h,\omega}$,
    that is, the morphism $[u]\mapsto u_0$ from $H^q(X,K_X\otimes L\otimes\mathcal{I}(h))$ to $\bigcap_{c<+\infty}{\mathscr{H}^{n,q}_{h,\omega}(X_{c},L)}$ is well-defined.
    Then we get the surjectivity of the natural quotient map
    $$\iota:\bigcap_{c<+\infty}{\mathscr{H}^{n,q}_{h,\omega}(X_{c},L)}\to H^q(X,K_X\otimes L\otimes\mathcal{I}(h)).$$
    The injectivity of $\iota$ is obvious.
    
       For any $u\in\mathcal{H}^{n,q}(X,L,h,\Phi)$, Proposition~\ref{prop:weakly convergence 2} (5) and (9) implies that
    $$*u\in H^0(X,\Omega_X^{n-q}\otimes L\otimes\mathcal{I}(h)).$$
    By Proposition~\ref{prop:computation} (1),
    $$\omega^q\wedge*u=\frac{q!}{c_{n-q}}u\in\mathcal{H}^{n,q}(X,L,h,\Phi).$$
    Conversely, for any $v\in H^0(X,\Omega_X^{n-q}\otimes L\otimes \mathcal{I}(h))$ with $\omega^q\wedge v\in\mathcal{H}^{n,q}(X,L,h,\Phi)$, define
    $$u=\frac{c_{n-q}}{q!}\omega^q\wedge v.$$
    Then $u\in\mathcal{H}^{n,q}(X,L,h,\Phi)$ and 
    Proposition~\ref{prop:computation} (1) shows that $*u=v$.
    Hence $*$ is an isomorphism and the commutative diagram holds.
    
    Moreover, Proposition~\ref{prop:weakly convergence 2} (8)-(10) implies that $D'_hv=0$ and $\partial\Phi\wedge v=0$.
        
    (3) Consider the sublevel set $V_c:=\{\psi<c\}$.
    We now show that for any $u\in\mathcal{H}^{n,q}(X,L,h,\Phi)$, 
    $$u|_{f^{-1}(V_c)}\in \mathscr{H}^{n,q}_{h,\omega}(f^{-1}(V_c),L).$$
    Put $G_j:=(\pi\circ f)^*t^j\in\mathcal{O}(X)$.
    Define a smooth psh exhaustion function on $X$ by
    $$\Phi_{j,a}:=\Phi+|G_j-a|^2$$
    for any $a\in\mathbb{C}$.
    By (1) proved above, 
    $$u\in\mathcal{H}^{n,q}(X,L,h,\Phi)=\mathcal{H}^{n,q}(X,L,h,\Phi_{j,a}).$$
    Therefore, 
    $$\partial \Phi_{j,a}\wedge*_\omega u=0,$$
    that is, 
    $$(\partial\Phi+\overline{G_j-a}\partial G_j)\wedge*_\omega u=0.$$
    By taking $a=0$ and $a=1$, we obtain
    $$\partial G_j\wedge*_\omega u=0 \quad \text{for any } j=1,\ldots,N.$$
    Note that 
    $$\partial f^*\psi=\sum_{j=1}^{N}(\frac{\partial\psi}{\partial t^j}\circ\pi\circ f) \partial G_j.$$
    We have $\partial f^*\psi \wedge*_\omega u=0$ on $f^{-1}(V)$.
    
    Choose an arbitrary $v\in\operatorname{Dom}\bar\partial$ in $L^{n,q-1}_{(2)}(f^{-1}(V_c),L)_{h,\omega}$.
    Let $\chi_\nu$ be the cut-off function used in the proof of Proposition~\ref{prop:weakly convergence 2} (8). Define $\xi_\nu:=\chi_\nu(f^*\psi)$.
    Then $$\supp \xi_\nu v\subset \{f^*\psi\leq c-\frac{1}{\nu}\}\Subset f^{-1}(V_c).$$
    We may assume that 
    $$f^{-1}(V_c)\Subset X_d=\{\Phi<d\}$$
    for some sublevel set $X_d$.
    Then by the definition of $\mathcal{H}^{n,q}(X,L,h,\Phi)$, 
    $$u|_{X_d}\in\mathscr{H}^{n,q}_{h,\omega}(X_d,L).$$
    Therefore, we have 
    $$\llangle \bar\partial(\xi_\nu v),u \rrangle_{f^{-1}(V_c)}=\llangle \bar\partial(\xi_\nu v),u \rrangle_{X_d}=0.$$
    This implies that 
    $$\llangle \bar\partial\xi_\nu\wedge v,u \rrangle_{f^{-1}(V_c)}+\llangle \xi_\nu\bar\partial v,u \rrangle_{f^{-1}(V_c)}=0.$$
    Note that 
    $$\partial\xi_\nu=\chi_\nu'(f^*\psi)\partial f^*\psi.$$
    Thus,
    $$\partial\xi_\nu\wedge*_\omega u=\chi_\nu'(f^*\psi)\partial f^*\psi\wedge*_\omega u=0,$$
    that is, 
    $$(\bar\partial\xi_\nu)^*u=0.$$
    Hence, we have
    $$\llangle \bar\partial\xi_\nu\wedge v,u \rrangle_{f^{-1}(V_c)}=\llangle v,(\bar\partial\xi_\nu)^*u \rrangle_{f^{-1}(V_c)}=0.$$
    Therefore, we obtain
    $$\llangle \xi_\nu\bar\partial v,u \rrangle_{f^{-1}(V_c)}=0.$$
    By the dominated convergence theorem, 
    $$\llangle \bar\partial v,u \rrangle_{f^{-1}(V_c)}=\lim_{\nu\to\infty}\llangle \xi_\nu\bar\partial v,u \rrangle_{f^{-1}(V_c)}=0.$$
    Since $v$ is arbitrary, we have
    $$u|_{f^{-1}(V_c)}\in \mathscr{H}^{n,q}_{h,\omega}(f^{-1}(V_c),L).$$
    
    This completes the proof.
    
\end{proof}

\begin{remark}

From the preceding discussion, we obtain the following commutative diagram (cf. \cite[Theorem~1.1]{QZ26} and the paragraph immediately following it).

\begin{equation*}
	\begin{tikzcd}
		H^q(X, K_X\otimes L\otimes \mathcal{I}(h))  & \mathcal{H}^{n,q}(X,L,h,\Phi)
		\ar[l,"\iota","\simeq"']
		\ar[d,"\ast","\simeq"']
		\\
		&\{v\in H^0(X,\Omega_X^{n-q}\otimes L\otimes \mathcal{I}(h))~|~\omega^q\wedge v\in\mathcal{H}^{n,q}(X,L,h,\Phi)\}.
		\ar[ul,"\simeq"',"{v\mapsto[\frac{c_{n-q}}{q!}\omega^q\wedge v]}"]
	\end{tikzcd}
\end{equation*}

Moreover, every holomorphic $(n-q)$-form $v$ in the diagram satisfies $D'_hv=0$ and $\partial\Phi\wedge v=0$.

\end{remark}

\begin{lemma}\label{lemma:integral with compact supported form}
    Let $u\in L^{n,q}_{(2)}(X_c,L)_{h,\omega}$ be a smooth $L\otimes\mathcal{I}(h)$-valued $(n,q)$-form with
    $$\bar\partial u=0 \quad\text{and}\quad (\bar\partial\Phi)^*u=0.$$
    Here a smooth $L\otimes\mathcal{I}(h)$-valued $(n,q)$-form means a section of $\mathscr{E}^{n,q}\otimes L\otimes\mathcal{I}(h)$, that is, $u\in\Gamma(X_c,\mathscr{E}^{n,q}\otimes L\otimes\mathcal{I}(h))$.
    Assume that for any smooth compactly supported $L\otimes\mathcal{I}(h)$-valued $(n,q-1)$-form $\zeta$,
    $$\llangle u,\bar\partial\zeta\rrangle_{X_c,h,\omega}=0.$$
    Then $u\in\mathcal{H}^q_c(X,L,h)$.
\end{lemma}

\begin{proof}
    Let $u_0\in\mathcal{H}^q_c(X,L,h)$ be the harmonic projection constructed before.
    Then by Proposition~\ref{prop:weakly convergence 2} (6),
    $$[u-u_0]=0\in H^q(X_c,K_X\otimes L\otimes\mathcal{I}(h)).$$
    By Lemma~\ref{lemma:compute group by smooth forms}, there exists a smooth $L\otimes\mathcal{I}(h)$-valued $(n,q-1)$-form $\xi$ such that
    $$u-u_0=\bar\partial\xi.$$
    Let $\eta_{b,\nu}=\eta_{b,\nu}(\Phi)$ be smooth cutoff functions supported in $X_b$ for $b<c$ satisfying
    $$0\leq\eta_{b,\nu}\leq 1 \quad\text{and}\quad \lim_{\nu\to\infty}\eta_{b,\nu}=1.$$
    Since $(\bar\partial\Phi)^*u=0$,
    $$\partial\eta_{b,\nu}\wedge*u=\eta_{b,\nu}'(\Phi)\partial\Phi\wedge*u=0.$$
    Hence $(\bar\partial\eta_{b,\nu})^*u=0$.
    Then 
    \begin{align*}
        0=\llangle u,\bar\partial(\eta_{b,\nu}\xi)\rrangle_{X_b,h,\omega}
        &=\llangle u,\bar\partial\eta_{b,\nu}\wedge\xi\rrangle_{X_b,h,\omega}
        +\llangle u,\eta_{b,\nu}\bar\partial\xi\rrangle_{X_b,h,\omega}  \\
        &=\llangle (\bar\partial\eta_{b,\nu})^*u,\xi\rrangle_{X_b,h,\omega}
        +\llangle u,\eta_{b,\nu}\bar\partial\xi\rrangle_{X_b,h,\omega}  \\
        &=\llangle u,\eta_{b,\nu}(u-u_0)\rrangle_{X_b,h,\omega}.
    \end{align*}
    Dominated convergence theorem implies
    $$0=\llangle u,u-u_0\rrangle_{X_b,h,\omega}.$$
    Note that $u_0$ is harmonic on every $X_b$, $b<c$.
    Therefore, 
    $$0=\llangle u-u_0,u-u_0\rrangle_{X_c,h,\omega}.$$
    Hence $u=u_0\in\mathcal{H}^q_c(X,L,h)$.
    
\end{proof}

\begin{proposition}\label{prop:send harmonic to harmonic}
    If $u\in\mathcal{H}^q_c(X,L,h)$ and $s\in H^0(X_c,L^m)$ satisfies $M:=\sup_{X_c}|s|_{h^m}<+\infty$, then 
    $$su\in\mathcal{H}^q_c(X,L^{m+1},h^{m+1}).$$
\end{proposition}
\begin{proof}
    We first estimate the term
    $$\|\bar\partial^*_{\varepsilon,\delta}su_{\varepsilon,\delta}\|_{\varepsilon,\delta}.$$
    Note that $u_{\varepsilon,\delta}$ is harmonic. 
    The curvature condition $i\Theta_{L,h_\varepsilon}\geq-\varepsilon\omega\geq-\varepsilon\omega_{\varepsilon,\delta}$ and the Bochner--Kodaira--Nakano identity imply
    \begin{align*}
        \|\bar\partial^*_{\varepsilon,\delta}su_{\varepsilon,\delta}\|^2_{\varepsilon,\delta}&=
        \|D'^*_{\varepsilon,\delta}su_{\varepsilon,\delta}\|^2_{\varepsilon,\delta}+ \llangle  (m+1)i\Theta_{L,h_\varepsilon}\Lambda_{\varepsilon,\delta}su_{\varepsilon,\delta},su_{\varepsilon,\delta}\rrangle_{\varepsilon,\delta} \\
        &\leq \|\bar\partial *_{\varepsilon,\delta} su_{\varepsilon,\delta} \|^2_{\varepsilon,\delta} + (m+1)\llangle  (i\Theta_{L,h_\varepsilon}+\varepsilon\omega_{\varepsilon,\delta})\Lambda_{\varepsilon,\delta}su_{\varepsilon,\delta},su_{\varepsilon,\delta}\rrangle_{\varepsilon,\delta}\\
        &\leq (m+2)M^2q\varepsilon\|u\|^2_{h,\omega}
    \end{align*}
    Then for any smooth compactly supported $L^{m+1}\otimes\mathcal{I}(h^{m+1})$-valued $(n,q-1)$-form $\zeta$, 
    \begin{align*}
        |\llangle su_{\varepsilon,\delta},\bar\partial\zeta\rrangle_{\varepsilon,\delta}|^2
        \leq(m+2)M^2q\varepsilon\|u\|^2_{h,\omega}\cdot\|\zeta\|^2_{h^{m+1},\omega}.
    \end{align*}
    We then have 
    \begin{align*}
        |\llangle su,\bar\partial\zeta\rrangle_{\varepsilon,\delta}|^2
        \leq2(m+2)M^2q\varepsilon\|u\|^2_{h,\omega}\cdot\|\zeta\|^2_{h^{m+1},\omega}+2M^2\|u
        -u_{\varepsilon,\delta}\|^2_{\varepsilon,\delta}\|\bar\partial\zeta\|^2_{h^{m+1},\omega}.
    \end{align*}
    By the strong convergence Proposition~\ref{prop:strong convergence} (1), we obtain
    \begin{align*}
        \llangle su,\bar\partial\zeta\rrangle_{h^{m+1},\omega}=0.
    \end{align*}
    Then Lemma~\ref{lemma:integral with compact supported form} implies that
    $su\in\mathcal{H}^q_c(X,L^{m+1},h^{m+1})$.
    
\end{proof}

\subsection{The harmonic residue on a smooth hypersurface}

In this subsection, we consider the restriction of harmonic forms to hypersurfaces via Poincar\'e residue map (cf. \cite[Section 2.3, 2.4]{CCM23} and \cite[Section 4.1, 4.2]{CCM24}).

Let $E$ be a smooth hypersurface in $X$ and $E_c:=E\cap X_c$.
Assume that the pseudo-effective line bundle $(L,h)$ satisfies 
\begin{align*}
    h|_E\not\equiv+\infty, \quad 
    \mathcal{I}(h)\otimes_{\mathcal{O}_X}\mathcal{O}_E\cong\mathcal{I}(h|_E).
\end{align*}
Let $g$ be a fixed smooth metric on $\mathcal{O}_X(E)$ and $s_E$ the canonical section of $\mathcal{O}_X(E)$.
Denote $\psi=\log|s_E|^2_g$.
For a smooth $L$-valued $(n,q)$-form $u$, define
$$R_Eu:=\Res_E((\bar\partial\psi)^*u)$$
where $\Res$ is the Poincar\'e residue map (cf. \cite[p.147]{GHbook} and \cite[$\S$ 4.18]{Kol13}).

On a small coordinate polydisk, we may assume $E=\{t=0\}$ and $|s_E|^2_g=|t|^2e^{-\varphi_g}$.
    Then $$\partial\psi=\frac{dt}{t}-\partial\varphi_g \quad\text{and}\quad
    (\bar\partial\psi)^*u=\frac{1}{t}(d\bar{t})^*u-(\bar\partial\varphi_g)^*u.$$
By Lemma~\ref{lemma:computation}, we have
\begin{align*}
    (d\bar{t})^*u=-i[dt,\Lambda_\omega]u=-i\,dt\wedge\Lambda_\omega u, \qquad
    (\bar\partial\psi)^*u=-i\frac{dt}{t}\wedge\Lambda_\omega u+\text{ smooth term} 
\end{align*}
Then by Proposition~\ref{prop:computation},
\begin{align*}
    R_Eu&=\Res_E((\bar\partial\psi)^*u)=-i\,(\Lambda_\omega u)|_E=-i\frac{c_{n-q}}{(q-1)!}\omega|_E^{q-1}\wedge(*_\omega u)|_E, \\
    *_{\omega|_E}R_Eu&=-i(*_\omega u)|_E.
\end{align*}
It is easy to see that
$$|(d\bar{t})^*u|^2_{h,\omega}|_E=|dt|^2_{\omega}|R_Eu|^2_{h|_E,\omega|_E}.$$

\begin{proposition}\label{prop:Bounded harmonic residue}
    For $1\leq q\leq n$, the operator $R_E$ induces a bounded map 
    $$R_E:\mathcal{H}^q_c(X,L,h)\longrightarrow\mathcal{H}^{q-1}_c(E,L|_E,h|_E).$$
    More precisely, if $i\Theta_{E,g}\leq C\omega$ on $X_c$ for some constant $C$, then for $u\in\mathcal{H}^q_c(X,L,h)$,
    $$2\pi\|R_Eu\|^2_{E_c,h|_E,\omega|_E}\leq qC\|u\|^2_{X_c,h,\omega}.$$
\end{proposition}
\begin{proof}
    Let $\eta_{c,\nu}=\eta_{c,\nu}(\Phi)$ be smooth cutoff functions on $X_c$ satisfying
    $$0\leq\eta_{c,\nu}\leq 1, \quad \supp\eta_{c,\nu}\Subset X_c, 
    \quad\text{and}\quad \lim_{\nu\to\infty}\eta_{c,\nu}=1 \text{ on }X_c.$$
    According to the proof of Lemma~\ref{lemma:integral with compact supported form}, $(\bar\partial\eta_{c,\nu})^*u=0$.
    From the definition, we have 
    $$\partial\Phi|_E\wedge*_{\omega|_E}R_Eu=-i(\partial\Phi\wedge*_\omega u)|_E=0.$$
    This shows that $R_Eu$ is a smooth $L|_E\otimes\mathcal{I}(h|_E)$-valued form satisfying
    \begin{equation}
        \bar\partial R_Eu=0 \quad\text{and}\quad (\bar\partial\Phi|_E)^*R_Eu=0.
    \end{equation}
    
    We first establish a common limit formula. 
    Fix $\tau>0$ and $0<\lambda<1$. 
    Put $F_{\lambda,\tau}=(|s_E|^2_g+\tau)^\lambda/\lambda$ for $\tau>0$.
    For every smooth compactly supported $L\otimes\mathcal{I}(h)$-valued $(n-1,q-1)$-form $\theta$, we claim that 
    \begin{equation}\label{unified proof of convergence}
        \lim_{\lambda \to 0^+} \lim_{\tau \to 0^+}\llangle \ddbar F_{\lambda,\tau}\wedge\theta,u\rrangle_{X_c,h,\omega}=-2\pi i\llangle\theta|_E,R_Eu \rrangle_{E_c,h|_E,\omega|_E}-\llangle i\Theta_{E,g}\wedge\theta,u \rrangle_{X_c,h,\omega}.
    \end{equation}
    
    Indeed, by a direct computation, we have on $X\setminus E$,
    $$\ddbar F_{\lambda,\tau}=-|s_E|^2_{g}(|s_E|^2_{g}+\tau)^{\lambda-1}i\Theta_{E,g}
    +|s_E|^2_{g}(|s_E|^2_{g}+\tau)^{\lambda-2}(\tau+\lambda|s_E|^2_g)i\partial\psi\wedge\bar\partial\psi.$$
    Note that
    $$0\leq \frac{\tau+\lambda|s_E|^2_g}{|s_E|^2_{g}+\tau}\leq 1 \quad \text{and}\quad 
    |s_E|^2_{g}(|s_E|^2_{g}+\tau)^{\lambda-1}\leq |s_E|^{2\lambda}_g.$$
    On a small coordinate polydisk such that $E=\{t=0\}$ and $|s_E|^2_g=|t|^2e^{-\varphi_g}$, we have the pointwise inequality
    \begin{align*}
        |\langle \ddbar F_{\lambda,\tau}\wedge\theta,u\rangle_{h,\omega}|& \leq |s_E|^{2\lambda}_g (|\langle i\Theta_{E,g}\wedge\theta,u\rangle_{h,\omega}|+|\langle i\partial\psi\wedge\bar\partial\psi\wedge\theta ,u \rangle_{h,\omega}|)\\
            & \leq C_\lambda |s_E|^{2\lambda}_g (1+|\partial\psi|^2_\omega )|\theta|_{h,\omega}|u|_{h,\omega}\\
            &\leq \frac{C_\lambda}{2} (1+|t|^{-2+2\lambda})(|\theta|^2_{h,\omega}+ |u|^2_{h,\omega}).
    \end{align*}
    Proposition~\ref{prop:R1 stronger than S} implies that the right hand side is locally integrable.
    The dominated convergence theorem gives
    $$\lim_{\tau \to 0^+}\llangle \ddbar F_{\lambda,\tau}\wedge\theta,u\rrangle_{X_c,h,\omega}=-\llangle |s_E|^{2\lambda}_gi\Theta_{E,g}\wedge\theta,u \rrangle_{X_c,h,\omega}
    +\lambda\llangle|s_E|^{2\lambda}_g i\partial\psi\wedge\bar\partial\psi\wedge\theta ,u\rrangle_{X_c,h,\omega}.$$
    By the dominated convergence theorem again, we obtain 
    $$\lim_{\lambda \to 0^+}\llangle |s_E|^{2\lambda}_gi\Theta_{E,g}\wedge\theta,u \rrangle_{X_c,h,\omega}=\llangle i\Theta_{E,g}\wedge\theta,u \rrangle_{X_c,h,\omega}.$$
    We now consider the second term in the right hand side. 
    By a partition of unity, it suffices to work on a coordinate polydisc $U=\Delta\times E$, such that $E=\{t=0\}$ with a cutoff $\chi\in C_c^\infty(U)$. 
    Then 
    $$i\partial\psi\wedge\bar\partial\psi=\frac{i dt\wedge d\bar t}{|t|^2}-\frac{i dt}{t}\wedge\bar\partial\varphi_g -i\partial\varphi_g\wedge\frac{d\bar t}{\bar t}+i\partial\varphi_g\wedge\bar\partial\varphi_g.$$
    Consequently, 
    $$\lambda\llangle\chi|s_E|^{2\lambda}_g i\partial\psi\wedge\bar\partial\psi\wedge\theta ,u\rrangle_{X_c,h,\omega}
    =\lambda\int_U\chi e^{-\lambda\varphi_g}|t|^{-2+2\lambda}\langle idt\wedge d\bar{t}\wedge \theta,u \rangle_{h,\omega} dV_\omega + \mathcal E_{\lambda,\chi},$$
    where
    \begin{align*}
        \mathcal E_{\lambda,\chi}:=\lambda\int_U\chi|s_E|_g^{2\lambda}
        \langle\big(-\frac{i\,dt}{t}\wedge\bar\partial\varphi_g-i\partial\varphi_g\wedge\frac{d\bar t}{\bar t}
        +i\partial\varphi_g\wedge\bar\partial\varphi_g\big)\wedge\theta,u\rangle_{h,\omega}dV_\omega
    \end{align*}
    is the contribution of the remaining three terms.
    For $0<\lambda<1/2$, we have
    $$|\mathcal E_{\lambda,\chi}|\leq C\lambda\int_{\supp\chi}(1+|t|^{-1})(|\theta|_{h,\omega}^2+|u|_{h,\omega}^2)dV_\omega.$$
    The integral on the right hand side is finite by Proposition~\ref{prop:R1 stronger than S}, since the coefficients of both $\theta$ and $u$ belong to $\mathcal I(h)$. 
    Hence $\lim_{\lambda\rightarrow0}\mathcal E_{\lambda,\chi}=0$.
    
    Notice that $\chi e^{-\lambda\varphi_g}$ converges uniformly to $\chi$. 
    Apply Theorem~\ref{thm:unified generalized siu's Lemma} with $k_\lambda(t)=\frac{\lambda}{\pi}|t|^{-2+2\lambda}$ to the principal term. 
    We obtain
    \begin{align*}
         \lim_{\lambda\to0}\lambda\int_U\chi|s_E|^{2\lambda}_g\langle i\partial\psi\wedge\bar\partial\psi\wedge \theta,u \rangle_{h,\omega}dV_\omega &=2\pi\int_{E\cap U}\chi|_E\frac{1}{|dt|^2_\omega} \langle idt\wedge d\bar{t} \wedge \theta,u \rangle_{h,\omega}|_E dV_{\omega|_E}\\
         &=-2\pi i\int_{E\cap U}\chi|_E\langle \theta|_E,R_Eu\rangle_{h|_E,\omega|_E}dV_{\omega|_E}.
    \end{align*}
    Summing over the partition of unity therefore yields
    $$\lim_{\lambda \to 0^+}\lambda\llangle|s_E|^{2\lambda}_g i\partial\psi\wedge\bar\partial\psi\wedge\theta ,u\rrangle_{X_c,h,\omega} =-2\pi i\llangle\theta|_E,R_Eu \rrangle_{E_c,h|_E,\omega|_E}.$$
    This proves (\ref{unified proof of convergence}).
    
    We now show the $L^2$-estimate. 
    By Lemma~\ref{lemma:computation}, for any smooth real function $f$, 
    $\bar\partial((\bar\partial f)^*u)=[\ddbar f,\Lambda_\omega]u$. 
    The harmonicity of $u$ and $(\bar\partial\eta_{c,\nu})^*u=0$ implies
    $$0=\llangle \bar\partial(\eta_{c,\nu}(\bar\partial F_{\lambda,\tau})^*u),u \rrangle
    =\llangle\ddbar F_{\lambda,\tau}\wedge(\eta_{c,\nu}\Lambda_\omega u),u \rrangle.$$
    Applying (\ref{unified proof of convergence}) with $\theta=\eta_{c,\nu}\Lambda_\omega u$ and using $iR_Eu=(\Lambda_\omega u)|_E$, we obtain
     \begin{align*}
        2\pi\int_E\eta_{c,\nu}|R_Eu|^2_{h|_E,\omega|_E}dV_{\omega|_E} &=
        \int_{X_c}\eta_{c,\nu}\langle [i\Theta_{E,g},\Lambda_\omega]u,u \rangle_{h,\omega}dV_\omega         \\
        &\leq qC\int_{X_c}|u|^2_{h,\omega}dV_\omega.
    \end{align*}
    Letting $\nu$ tend to $\infty$, we obtain
    $$2\pi\|R_Eu\|^2_{E_c,h|_E,\omega|_E}\leq qC\|u\|^2_{X_c,h,\omega}.$$

    We now show that  $R_Eu\in\mathcal{H}^{q-1}_c(E,L|_E,h|_E)$. For $q=1$, $R_Eu$ is a holomorphic $(n-1,0)$-form on $E$.
    It is easy to see $$R_Eu\in\mathcal{H}^0_c(E,L|_E,h|_E).$$
    We may assume $q\geq 2$.
    Let $\zeta$ be a smooth compactly supported $L|_E\otimes\mathcal{I}(h|_E)$-valued $(n-1,q-2)$-form on $E_c$.
    Then by the restriction condition and the argument in Section~\ref{Subsec:Restriction condition}, 
    there is a smooth compactly supported $L\otimes\mathcal{I}(h)$-valued $(n-1,q-2)$-form $\widetilde{\zeta}$ on $X_c$ such that $\widetilde{\zeta}|_E=\zeta$. 
    The harmonicity of $u$ gives
    $$0=\llangle \bar\partial(\ddbar F_{\lambda,\tau}\wedge\widetilde{\zeta}),u \rrangle_{h,\omega}
    =\llangle \ddbar F_{\lambda,\tau}\wedge\bar\partial\widetilde{\zeta},u \rrangle_{h,\omega}.$$
    Notice that $\llangle i\Theta_{E,g}\wedge\bar\partial\widetilde{\zeta},u \rrangle_{h,\omega} = 0$. 
    Applying (\ref{unified proof of convergence}) with $\theta=\bar\partial\widetilde{\zeta}$ therefore gives
    $$\llangle \bar\partial\zeta,R_Eu\rrangle_{E_c,h|_E,\omega|_E}=0.$$
    Then by Lemma~\ref{lemma:integral with compact supported form}, 
    $$R_Eu\in\mathcal{H}^{q-1}_c(E,L|_E,h|_E).$$
\end{proof}

From now on, let $D=\sum_{i}D_i$ be a reduced SNC divisor on $X$ and $s_D$ the canonical section of $D$. 
Assume that the pseudo-effective line bundle $(L,h)$ satisfies the condition (\ref{Condition: R2}), that is,
\begin{align*}
    h|_Z\not\equiv+\infty, \quad 
    \mathcal{I}(h)\otimes_{\mathcal{O}_X}\mathcal{O}_Z\cong\mathcal{I}(h|_Z)
\end{align*}
for any lc center $Z$, where the isomorphism is induced by restriction of functions.
\begin{proposition}\label{prop:residue computation from X to D}
    Let $v$ be a smooth $\mathcal{O}_X(D)\otimes L\otimes\mathcal{I}(h)$-valued $(n,q-1)$-form on $X_c$.
    Let $u\in\mathcal{H}^q_c(X,L,h)$.
    Then for every cutoff function $\eta=\eta_{c,\nu}(\Phi)$, 
    \begin{equation*}
        \llangle \eta\frac{\bar\partial v}{s_D},u \rrangle_{X_c,h,\omega}=
        -2\pi\sum_{i}\llangle \eta\,\Res_{D_i}(\frac{v}{s_D}),R_{D_i}u \rrangle_{D_i\cap X_c,h|_{D_i},\omega|_{D_i}}.
    \end{equation*}
\end{proposition}
\begin{proof}
    On a small coordinate polydisk $U$, we may assume
    $$D=\{t_1\cdots t_N=0\}, \quad D_i=\{t_i=0\}, \quad\text{and}\quad h=e^{-\varphi_L}.$$
    By Proposition~\ref{prop:R1 stronger than S}, 
    $$\mathcal{I}(\varphi_L+\frac{1}{2}\sum_{i=1}^N\log|t_i|^2)=\mathcal{I}(\varphi_L).$$
    Therefore, for any $f\in\mathcal{I}(\varphi_L)$ and any compact subset $K$,
    $$\int_K|f|^2e^{-\varphi_L}\prod_{i=1}^N|t_i|^{-1}d\lambda_n<+\infty.$$
    Then for any $g\in\mathcal{I}(\varphi_L)$, Cauchy--Schwarz inequality implies 
    \begin{equation}\label{formula:absolutely integrable}
        \int_K|fg|e^{-\varphi_L}\prod_{i=1}^N|t_i|^{-1}d\lambda_n<+\infty.
    \end{equation}
    Since $u\in\mathcal{H}^q_c(X,L,h)$ and $v$ is a smooth $\mathcal{O}_X(D)\otimes L\otimes\mathcal{I}(h)$-valued $(n,q-1)$-form with $\bar\partial v \in L^{n,q}_{(2,\loc)}(X_c,\mathcal{O}_X(D)\otimes L)_{h,\omega}$,
    (\ref{formula:absolutely integrable}) shows that 
    \begin{align}
        \int_K|\langle \eta\frac{\bar\partial v}{s_D},u \rangle_{h,\omega}|dV_\omega<+\infty.
    \end{align}
    Again, since 
    $R_{D_i}u\in\mathcal{H}^{q-1}_c(D_i,L,h)$, (\ref{formula:absolutely integrable}) shows that 
    $$\int_K|\langle \eta\,\Res_{D_i}(\frac{v}{s_D}),R_{D_i}u \rangle_{h,\omega}|dV_{\omega|_{D_i}}<+\infty.$$  
    
    Let $g$ be a smooth metric on $\mathcal{O}_X(D)$ and $s_D^*=|s_D|^2_g/s_D$ the corresponding dual section of $s_D$ with respect to $g$.
    For $0<\lambda<1/2$ and $\tau>0$, set
    $b_{\lambda,\tau}:=s_D^*(|s_D|^2_g+\tau)^{\lambda-1}$.
    The harmonicity of $u$ and $(\bar\partial\eta_{c,\nu})^*u=0$ implies
    \begin{equation}
        \begin{aligned}
            0&=\llangle \bar\partial(b_{\lambda,\tau}\eta v),u \rrangle \\ 
            &=\llangle \eta b_{\lambda,\tau}\bar\partial v,u \rrangle 
            +\llangle \eta \bar\partial b_{\lambda,\tau}\wedge v,u \rrangle.
        \end{aligned}
    \end{equation}
    By a direct computation, on $X_c\setminus D$ we have 
    $$\bar\partial b_{\lambda,\tau}=s_D^*(|s_D|^2_g+\tau)^{\lambda-2}(\tau+\lambda|s_D|^2_g)\bar\partial\log|s_D|^2_g.$$
    On a small coordinate polydisk $U$, we have 
    $$g=e^{-\varphi_g} \quad\textit{and}\quad \bar\partial\log|s_D|^2_g=\sum\frac{d\bar{t}_i}{\bar{t}_i}-\bar\partial\varphi_g.$$
    Note that 
    $$(|s_D|^2_g+\tau)^{\lambda-1}\leq|s_D|^{2\lambda-2}_g \quad\text{and}\quad 
    0\leq\frac{\tau+\lambda|s_D|^2_g}{|s_D|^2_g+\tau}\leq 1.$$
    
    Hence, we have $|b_{\lambda,\tau}|_{g^*,\omega}\leq C\prod_{j}|t_j|^{-1+2\lambda}$ and
    $$|\bar\partial b_{\lambda,\tau}|_{g^*,\omega}\leq C_\lambda\left( 
    \prod_{j}|t_j|^{-1+2\lambda}+\sum_i|t_i|^{-2+2\lambda}\prod_{j\neq i}|t_j|^{-1+2\lambda} \right).$$
    Since $0<\lambda<1/2$, we have $1-\lambda\in[0,1)$ and $1/2-\lambda\in[0,1)$.
    Then by Proposition~\ref{prop:R1 stronger than S} and Cauchy--Schwarz inequality, 
    $$|\llangle \eta b_{\lambda,\tau}\bar\partial v,u \rrangle|<+\infty,
    \qquad
    |\llangle \eta \bar\partial b_{\lambda,\tau}\wedge v,u \rrangle|<+\infty,$$
    and the uniform bound is independent of $\tau$.
    The dominated convergence theorem implies
    \begin{equation}\label{formula:integral with lambda}
        0=\llangle \eta |s_D|^{2\lambda}_g \,\frac{\bar\partial v}{s_D},u \rrangle 
        +\lambda\llangle \eta |s_D|^{2\lambda}_g \,\bar\partial\log|s_D|^2_g\wedge\frac{v}{s_D},u \rrangle.
    \end{equation}
    Since $|s_D|^{2\lambda}_g$ is uniformly bounded on $\supp\eta$, we have 
    \begin{equation}
        \lim_{\lambda\to0}\llangle \eta |s_D|^{2\lambda}_g \,\frac{\bar\partial v}{s_D},u \rrangle
        =\llangle \eta\frac{\bar\partial v}{s_D},u \rrangle.
    \end{equation}
    
    For any fixed smooth local cutoff $\chi$, (\ref{formula:absolutely integrable}) also gives
    \begin{equation}
        \lim_{\lambda\to0}\lambda\llangle\chi\eta |s_D|^{2\lambda}_g \, \bar\partial\varphi_g\wedge\frac{v}{s_D},u \rrangle_U=0.
    \end{equation}
    We now consider 
    \begin{align*}
        N_{i,\lambda}&:=\lambda\llangle\chi \eta |s_D|^{2\lambda}_g \, \frac{d\bar{t}_i}{\bar{t}_i}\wedge\frac{v}{s_D},u \rrangle_U   \\
        &=\lambda\int_U\chi\eta e^{-\lambda\varphi_g}|t_i|^{-2+2\lambda}\prod_{j\neq i}\frac{|t_j|^{2\lambda}}{t_j}\langle \hat{v},(d\bar{t}_i)^*u\rangle_{h,\omega} dV_\omega.
    \end{align*}
    where $v=e_D\otimes\hat{v}$ and $\hat{v}$ is an $L\otimes\mathcal{I}(h)$-valued $(n,q-1)$-form.
    Define 
    $$\varphi_i:=\varphi_L+\frac{3}{4}\sum_{j\neq i}\log|t_j|^2 
    \quad\text{and}\quad
    a_{i,\lambda}:=e^{-\lambda\varphi_g}\prod_{j\neq i}\frac{|t_j|}{t_j}|t_j|^{1/2+2\lambda}.$$
    Then 
    $$e^{-\varphi_i}a_{i,\lambda}=e^{-\varphi_L}e^{-\lambda\varphi_g}\prod_{j\neq i}\frac{|t_j|^{2\lambda}}{t_j}.$$
    It is easy to see that 
    $a_{i,\lambda}$ converges to $a_{i,0}:=\prod_{j\neq i}|t_j|^{3/2}/{t_j}$ uniformly on every compact subset of $U$. Since the coefficients of $\hat{v}$ and $(d\bar{t}_i)^*u$ are smooth linear combinations of holomorphic functions belonging to $\mathcal{I}(\varphi_L)$, $N_{i,\lambda}$ can be written as the sum of terms of the form:
    $$\lambda\int\rho f\bar{g}e^{-\varphi_i}|t_i|^{-2+2\lambda}a_{i,\lambda}d\lambda_n,$$
    where $\rho$ is a smooth compactly supported function, and $f,g$ are holomorphic sections of $\mathcal{I}(\varphi_L)$.
    
    Note that by Proposition~\ref{prop:R1 stronger than S},
    $$\mathcal{I}(\varphi_i)=\mathcal{I}(\varphi_L) \quad\text{and}\quad \mathcal{I}(\varphi_i|_{D_i})=\mathcal{I}(\varphi_L|_{D_i}).$$
    Thus $\varphi_i$ satisfies the restriction condition (\ref{Condition: R2}) along $D_i$. 
    Apply Theorem~\ref{thm:unified generalized siu's Lemma}  with 
    $$k_\lambda(t_i)=\frac{\lambda}{\pi}|t_i|^{-2+2\lambda}\quad\text{and}\quad  \rho_\lambda=\rho a_{i,\lambda}.$$
    We have
    \begin{align*}
        \lim_{\lambda\to 0}\lambda\int\rho f\bar{g}e^{-\varphi_i}|t_i|^{-2+2\lambda}a_{i,\lambda}d\lambda_n &=\pi \int_{D_i\cap U}\rho|_{D_i} f|_{D_i} \overline{g|_{D_i}}e^{-\varphi_i}|_{D_i}a_{i,0}d\lambda_{n-1}  \\
        &=\pi\int_{D_i\cap U}\frac{\rho|_{D_i} f|_{D_i} \overline{g|_{D_i}}}{\prod_{j\neq i}t_j}e^{-\varphi_L|_{D_i}}d{\lambda_{n-1}}.
    \end{align*}
    
    Note that on $D_i$, 
    $$\langle \hat{v},(d\bar{t}_i)^*u \rangle_{h,\omega}|_{D_i}=|dt_i|^2_\omega
    \langle \Res_{D_i}(\frac{\hat{v}}{t_i}),R_{D_i}u \rangle_{h|_{D_i},\omega|_{D_i}}.$$
    Therefore, by Remark~\ref{Rk:volume form}, we obtain
    \begin{equation}\label{formula:Estimate N i lambda}
        \begin{aligned}
            \lim_{\lambda\to 0}N_{i,\lambda}&=2\pi\int_{D_i\cap U}\frac{\chi\eta|_{D_i}}{\prod_{j\neq i}t_j}\frac{\langle \hat{v},(d\bar{t}_i)^*u \rangle_{h,\omega}|_{D_i}}{|dt_i|^2_\omega}dV_{\omega|_{D_i}}  \\
        &=2\pi\llangle \chi\eta\,\Res_{D_i}(\frac{v}{s_D}),R_{D_i}u \rrangle_{D_i\cap U,h|_{D_i},\omega|_{D_i}}.
        \end{aligned}
    \end{equation}
    Finally, by a partition of unity, we obtain
    \begin{equation*}
        \llangle \eta\frac{\bar\partial v}{s_D},u \rrangle_{X_c,h,\omega}=
        -2\pi\sum_{i}\llangle \eta\,\Res_{D_i}(\frac{v}{s_D}),R_{D_i}u \rrangle_{D_i\cap X_c,h|_{D_i},\omega|_{D_i}}.
    \end{equation*}
    
\end{proof}

\section{Injectivity Theorem} \label{Sec:Inj}

In this section, we use the harmonic representatives and the harmonic residue obtained in Section~\ref{Sec:Surj} to prove Theorem~\ref{MainThm1}, following the inductive arguments in \cite{CCM23,CCM24}.

We fix the following setting and notation.

Let $r$ be the largest codimension of an lc center of $(X,D)$ in $X$.
If $D=0$, put $r=0$.
Denote by $\lc^\sigma_X(D)$ the collection of lc centers of $(X,D)$ of codimension $\sigma$.
Let $\mathcal{I}_\sigma$ be the reduced ideal of the union of the lc centers of codimension $\sigma+1$.
Then $$\mathcal{I}_0=\mathcal{O}_X(-D), \qquad \mathcal{I}_r=\mathcal{O}_X.$$
For $0\leq\sigma\leq r$, define 
$$A_\sigma=K_X\otimes D\otimes F\otimes\mathcal{I}(h)\cdot\mathcal{I}_\sigma
\quad\text{and}\quad
A_\sigma^+=K_X\otimes D\otimes F^{m+1}\otimes\mathcal{I}(h^{m+1})\cdot\mathcal{I}_\sigma.$$
Put $A_{-1}=A^+_{-1}=0$. 
Write 
$$G_\sigma=A_\sigma/{A_{\sigma-1}}
\quad\text{and}\quad
G^+_\sigma=A^+_\sigma/{A^+_{\sigma-1}}.$$
Under the condition (\ref{Condition: R1}), we have 
$$\mathcal{I}(h)\otimes\mathcal{I}_\sigma\simeq\mathcal{I}(h)\cdot\mathcal{I}_\sigma
\quad\text{and}\quad
\mathcal{I}(h^{m+1})\otimes\mathcal{I}_\sigma\simeq\mathcal{I}(h^{m+1})\cdot\mathcal{I}_\sigma.$$
The Poincar\'e residue map and adjunction formula induce
$$G_\sigma\simeq\bigoplus_{Z\in\lc^\sigma_X(D)}(K_Z\otimes F\otimes\mathcal{I}(h|_Z))
\quad\text{and}\quad
G^+_\sigma\simeq\bigoplus_{Z\in\lc^\sigma_X(D)}(K_Z\otimes F^{m+1}\otimes\mathcal{I}(h^{m+1}|_Z)).$$
Define the Hilbert spaces
\begin{align*}
    \mathcal{H}^q_{\sigma,c}=\bigoplus_{Z\in\lc^\sigma_X(D)}\mathcal{H}^q_c(Z,F|_Z,h|_Z) \quad\text{with}\quad
    \|u\|^2_{\sigma,c}=\frac{(2\pi)^\sigma}{(\sigma-1)!}\sum_Z\|u_Z\|^2_{Z_c,h|_Z},  \\
    \mathcal{H}^{q,+}_{\sigma,c}=\bigoplus_{Z\in\lc^\sigma_X(D)}\mathcal{H}^q_c(Z,F^{m+1},h^{m+1}) \quad\text{with}\quad
    \|u\|^2_{\sigma,c,+}=\frac{(2\pi)^\sigma}{(\sigma-1)!}\sum_Z\|u_Z\|^2_{Z_c,h^{m+1}},
\end{align*}
while $\frac{(2\pi)^\sigma}{(\sigma-1)!}=1$ for $\sigma=0$ and $Z_c=Z\cap X_c$. For the lc center $W\subset Z$, choose the sign $\sgn(W,Z)$ such that 
$$\Res_W=\sgn(W,Z)\Res_{W\subset Z}\circ\Res_Z.$$
Define the residue map
$$(R_\sigma u)_W=\sum_{W\subset Z\in\lc^\sigma_X(D)}\sgn(W,Z)R_Wu_Z.$$
By Proposition~\ref{prop:Bounded harmonic residue},
$$R_\sigma:\mathcal{H}^q_{\sigma,c}\longrightarrow\mathcal{H}^{q-1}_{\sigma+1,c}$$
is a bounded map.
The map commutes with restriction and $R_\sigma(su)=sR_\sigma(u)$.

Let $\mathcal{U}=\{U_i\}_{i\in I}$ be a Stein covering of $X$, and let $\{\rho_i\}_{i\in I}$ be a partition of unity subordinate to $\mathcal{U}$.
For each $q$-cocycle $a_Z=\{a_{Z;i_0\cdots i_q}\}$, denote
\begin{align}
    P_q(a_Z)=(-1)^q\sum_{i_0,\ldots,i_q} a_{Z;i_0\cdots i_q}\bar\partial\rho_{i_q}\wedge\cdots\wedge\bar\partial\rho_{i_1}\rho_{i_0}
\end{align}
the smooth $\bar\partial$-closed Dolbeault representative.
For $0\leq\sigma\leq r$, consider maps
\begin{align*}
    \tau_{\sigma,c}&:H^q(X_c,G_\sigma)\longrightarrow H^q(X_c,A_r/{A_{\sigma-1}}),       \\
    \nu_{\sigma,c}&:H^q(X_c,G_\sigma)\longrightarrow H^q(X_c,A_r/{A_{\sigma-1}})\xrightarrow{ \otimes s }H^q(X_c,A^+_r/{A^+_{\sigma-1}}).
\end{align*}
We have the following result (cf. \cite[Proposition~4.1.2 and Section 5.2, Step 3]{CCM24}).

\begin{proposition}\label{prop:residue computation from codim sigma to sodim sigma+1}
    Let $u=(u_Z)\in\mathcal{H}^q_{\sigma,c}$ satisfy $\nu_{\sigma,c}([u])=0$.
    Write 
    $$D_W:=\sum_{j\notin I(W)}D_j|_W \quad\text{where } I(W):=\{j~|~ W\subset D_j\}.$$ 
    Let $\eta_{c,\nu}=\eta_{c,\nu}(\Phi)$ be smooth cutoff functions on $X_c$ satisfying
    $$0\leq\eta_{c,\nu}\leq 1, \quad \supp\eta_{c,\nu}\Subset X_c, 
    \quad\text{and}\quad \lim_{\nu\to\infty}\eta_{c,\nu}=1 \text{ on }X_c.$$
    There are smooth $\mathcal{O}_W(D_W)\otimes F^{m+1}|_W\otimes\mathcal{I}(h^{m+1}|_W)$-valued forms $v_W$ such that
    \begin{align*}
        \sum_{Z\in\lc^\sigma_X(D)}\int_{Z_c}\eta_{c,\nu}|su_Z|^2_{h^{m+1}}dV_{\omega|_Z}  =2\pi\sum_{W\in\lc^{\sigma+1}_X(D)}
        \llangle \eta_{c,\nu}\,\frac{v_W}{s_{D_W}},s(R_\sigma u)_W \rrangle_{W_c,h^{m+1}}
    \end{align*}
    for every $\nu$. 
    Here $s_{D_W}$ is the canonical section of $D_W$.
    In particular, $u=0$ if $R_\sigma u=0$.
\end{proposition}

\begin{proof}
    Sometimes we use the notation $I$ to denote the multi-index $i_0\cdots i_q$ if it causes no confusion.
    By Lemma~\ref{lemma:topo}, each $u_Z$ can be represented by a $q$-cocycle $a_Z=\{a_{Z;i_0\cdots i_q}\}$ such that 
    $$u_Z=\bar\partial v_{Z;(2)}+P_q(a_Z)$$
    for some form $v_{Z;(2)}$.
    By the exact sequence 
    $$0\rightarrow A^+_{\sigma-1}\rightarrow A^+_\sigma\rightarrow G^+_\sigma\rightarrow 0,$$
    one can lift $(sa_Z)_Z$ to $A^+_\sigma$-valued $q$-cochain $f=(f_I)$.
    Via the inclusion $A^+_\sigma\subset A^+_r$, we may assume that $[f]$ is then a \v{C}ech $q$-cocycle representing $\nu_{\sigma,c}([u])$ in $H^q(X_c,A^+_r/{A^+_{\sigma-1}})$.
    The assumption $\nu_{\sigma,c}([u])=0$ means that 
    $$[f]=0\in H^q(X_c,A^+_r/{A^+_{\sigma-1}}).$$
    Therefore, there is an $A^+_r$-valued $(q-1)$-cochain $\lambda=(\lambda_J)$ such that
    $$f_I-(\delta\lambda)_I\in A^+_{\sigma-1}.$$
    For $T\in\lc^\sigma_X(D)\cup\lc^{\sigma+1}_X(D)$, define
    \begin{align*}
        \widetilde{\lambda}_{T;J}:=s_{D_T}\Res_T\left(\frac{\lambda_J}{s_D}\right) \quad \text{and} \quad
        v_T:=(-1)^{n-\sigma}\sum_{i_1,\ldots,i_q}\widetilde{\lambda}_{T;i_1\cdots i_q}\bar\partial\rho_{i_q}\wedge\cdots\wedge\bar\partial\rho_{i_2}\rho_{i_1}.
    \end{align*}
    Then $v_Z$ is a smooth $\mathcal{O}_Z(D_Z)\otimes F^{m+1}\otimes\mathcal{I}(h^{m+1}|_Z)$-valued $(\dim Z,q-1)$-form on $Z_c$.
    Note that 
    $$\Res_Z(\frac{g}{s_D})=0 \quad\text{for any } g\in A^+_{\sigma-1} 
    \quad\text{and}\quad
    \Res_Z(\frac{f_I}{s_D})=sa_{Z;I}.$$
    Therefore, 
    $$sa_{Z;I}=\frac{(\delta\widetilde{\lambda}_Z)_I}{s_{D_Z}}.$$
    Here, 
    $$(\delta\widetilde{\lambda}_Z)_{i_0\cdots i_q}=\sum_{j=0}^q(-1)^j\widetilde{\lambda}_{Z;i_0\cdots\widehat{i}_j\cdots i_q}.$$
    Note that 
    $$\sum_{i_j}\bar\partial\rho_{i_j}=0
    \quad\text{and}\quad\sum_{i_0}\rho_{i_0}=1.$$
    We then obtain
    $$P_q(sa_Z)=\frac{(-1)^q}{s_{D_Z}}\sum_{i_1,\ldots,i_q}\widetilde{\lambda}_{Z;i_1\cdots i_q}
    \bar\partial\rho_{i_q}\wedge\cdots\wedge\bar\partial\rho_{i_1}
    =-\frac{\bar\partial v_Z}{s_{D_Z}}.$$
    Let $\xi_Z=sv_{Z;(2)}$. 
    We then have
    $$su_Z=-\frac{\bar\partial v_Z}{s_{D_Z}}+\bar\partial\xi_Z.$$
    
    By Proposition~\ref{prop:send harmonic to harmonic}, $su_Z\in\mathcal{H}^q_c(Z,F^{m+1}|_Z,h^{m+1}|_Z)$.
    Thus $(\bar\partial\eta)^*su_Z=0$.
    Then 
    $$\llangle \eta\bar\partial\xi_Z,su_Z \rrangle_{h^{m+1}}=
    \llangle \bar\partial(\eta\xi_Z),su_Z \rrangle_{h^{m+1}}=0.$$
    Therefore, we have 
    $$\int_{Z_c}\eta|su_Z|^2_{h^{m+1}}dV_\omega=-\llangle \eta\frac{\bar\partial v_Z}{s_{D_Z}},su_Z \rrangle_{h^{m+1}}.$$
    By Proposition~\ref{prop:residue computation from X to D},
    \begin{align*}
        \llangle \eta\frac{\bar\partial v_Z}{s_{D_Z}},su_Z \rrangle_{Z_c}=-2\pi
        \sum_{\substack{W\subset Z\\
                \codim_Z W=1\\
                W\subset D_Z}}
        \llangle \eta\Res_{W\subset Z}(\frac{v_Z}{s_{D_Z}}),R_{W\subset Z}su_Z \rrangle_{W_c}.
    \end{align*}
    Since $\Res_W=\sgn(W,Z)\Res_{W\subset Z}\circ\Res_Z$, we have 
    $$\Res_{W\subset Z}(\frac{v_Z}{s_{D_Z}})=\sgn(W,Z)\frac{v_W}{s_{D_W}}.$$
    Therefore, for fixed $W$, 
    \begin{align*}
        \sum_{Z\supset W}\llangle \eta\,\sgn(W,Z)\frac{v_W}{s_{D_W}},sR_{W\subset Z}u_Z \rrangle 
        =\llangle \eta\,\frac{v_W}{s_{D_W}},s(R_\sigma u)_W \rrangle.
    \end{align*}
    Hence, we obtain
    \begin{align*}
        \sum_{Z\in\lc^\sigma_X(D)}\int_{Z_c}\eta_{c,\nu}|su_Z|^2_{h^{m+1}}dV_{\omega|_Z}  =2\pi\sum_{W\in\lc^{\sigma+1}_X(D)}
        \llangle \eta_{c,\nu}\,\frac{v_W}{s_{D_W}},s(R_\sigma u)_W \rrangle_{W_c,h^{m+1}}.
    \end{align*}
    
    This completes the proof of Proposition~\ref{prop:residue computation from codim sigma to sodim sigma+1}.
    
\end{proof}

Consider the exact sequence 
$$0\rightarrow G_\sigma\rightarrow A_{\sigma+1}/{A_{\sigma-1}}\rightarrow G_{\sigma+1}\rightarrow 0$$
and the connecting morphism
$$\delta_c:H^{q-1}(X_c,G_{\sigma+1})\longrightarrow H^q(X_c,G_\sigma).$$
We have $\tau_{\sigma,c}\circ\delta_c=0$. 
Define a vector subspace
$$\Gamma_{\sigma+1,c}:=\bigcup_{c'>c}\jmath^{c'}_c\mathcal{H}^{q-1}_{\sigma+1,c'}\subset\mathcal{H}^{q-1}_{\sigma+1,c},$$
where $\jmath^{c'}_c$ is the canonical restriction map.
Then for $w\in\Gamma_{\sigma+1,c}$, choose an extension $\widetilde{w}$ to $X_{c'}$.
The class 
$$\delta_{c'}([\widetilde{w}])\in H^q(X_{c'},G_\sigma)$$
admits a locally $L^2$ representative $u=(u_Z)_Z$ on $X_{c'}$.
Let $H$ be the projection from $\operatorname{Ker}\bar\partial$ in $L^2$ space to harmonic space constructed in Section~\ref{Sec:Surj}. 
Define 
$$\delta_H w:=\big((-1)^{n-\sigma+q-1}H(u_Z|_{X_c})\big)_Z.$$
By Theorem~\ref{thm:relative compact}, one can check that $\delta_Hw$ is well-defined.
By the definition, one can check that each component of $\delta_Hw$ can extend to a harmonic form on some $X_{c'}$ with $c'>c$, and
$$[\delta_Hw]=(-1)^{n-\sigma+q-1}\delta_c[w], \qquad [\delta_Hw]\in\Ker\,\tau_{\sigma,c}.$$
By Proposition~\ref{prop:Bounded harmonic residue}, we also have 
$$R_\sigma\delta_Hw\in\Gamma_{\sigma+1,c}.$$
By Proposition~\ref{prop:residue computation from X to D} and the similar proof of Proposition~\ref{prop:residue computation from codim sigma to sodim sigma+1}, 
one can prove the following adjoint relation (cf. \cite[Theorem 4.2.2]{CCM24}).
\begin{theorem} \label{thm:adjoint relation of delta H}
    For every $w\in\Gamma_{\sigma+1,c}$ and  $u=(u_Z)\in\mathcal{H}^q_{\sigma,c}$, one has
    $$\llangle \delta_Hw,u \rrangle_{\sigma,c}=\max\{1,\sigma\}\llangle w,R_\sigma u \rrangle_{\sigma+1,c}.$$
\end{theorem}
\begin{proof}
    Choose $c'>c$ and $\widetilde{w}\in\mathcal{H}^{q-1}_{\sigma+1,c'}$ such that $\jmath^{c'}_c\widetilde{w}=w$.
    We use the notation in Proposition~\ref{prop:residue computation from codim sigma to sodim sigma+1}.
    By Lemma~\ref{lemma:topo}, for every $W\in\lc^{\sigma+1}_X(D)$, there is a $(q-1)$-cocycle $a_W=\{a_{W;i_1\cdots i_q}\}$ such that
    \begin{equation}\label{formula:adjoint representative of w}
        \widetilde{w}_W
        =\bar\partial v_{W;(2)}+P_{q-1}(a_W)
        \quad\text{on }W\cap X_{c'},
    \end{equation}
    where $v_{W;(2)}$ is locally $L^2$ with respect to $h|_W$ and $\omega|_W$.

    By the exact sequence
    \begin{equation*}
        0\longrightarrow A_\sigma\longrightarrow A_{\sigma+1}
        \longrightarrow G_{\sigma+1}\longrightarrow0,
    \end{equation*}
    one can lift $a=(a_W)_W$ to an $A_{\sigma+1}$-valued $(q-1)$-cochain $\lambda=(\lambda_J)$, where $J$ denotes the multi-index $i_1\cdots i_q$.
    Since $a$ is a cocycle, $(\delta\lambda)_I$ takes values in $A_\sigma$, where $I=i_0\cdots i_q$.
    For $Z\in\lc^\sigma_X(D)$, put
    \begin{equation*}
        a_{Z;I}:=\Res_Z\left(\frac{(\delta\lambda)_I}{s_D}\right).
    \end{equation*}
    Then $(a_Z)_Z$ is a $G_\sigma$-valued $q$-cocycle representing $\delta_{c'}([\widetilde{w}])$.

    For $T\in\lc^\sigma_X(D)\cup\lc^{\sigma+1}_X(D)$, define
    \begin{align*}
        \widetilde{\lambda}_{T;J}:=s_{D_T}\Res_T\left(\frac{\lambda_J}{s_D}\right) \quad \text{and} \quad
        v_T:=(-1)^{n-\sigma}\sum_{i_1,\ldots,i_q}\widetilde{\lambda}_{T;i_1\cdots i_q}\bar\partial\rho_{i_q}\wedge\cdots\wedge\bar\partial\rho_{i_2}\rho_{i_1}.
    \end{align*}
    Here $D_T$ is defined as in Proposition~\ref{prop:residue computation from codim sigma to sodim sigma+1}.
    By the restriction condition, $v_T$ is a smooth $\mathcal{O}_T(D_T)\otimes F|_T\otimes\mathcal{I}(h|_T)$-valued $(\dim T,q-1)$-form.

    Since $\Res_Z$ vanishes on $A_{\sigma-1}$, we have
    \begin{equation*}
        a_{Z;I} =\frac{(\delta\widetilde{\lambda}_Z)_I}{s_{D_Z}}
        \quad\text{and}\quad
        (\delta\widetilde{\lambda}_Z)_{i_0\cdots i_q} =\sum_{j=0}^q(-1)^j \widetilde{\lambda}_{Z;i_0\cdots\widehat{i}_j\cdots i_q}.
    \end{equation*}
    We obtain
    \begin{align*}
        P_q(a_Z) &=\frac{(-1)^q}{s_{D_Z}} \sum_{i_1,\ldots,i_q} \widetilde{\lambda}_{Z;i_1\cdots i_q} \bar\partial\rho_{i_q}\wedge\cdots\wedge \bar\partial\rho_{i_1},     \\
        \bar\partial v_Z &=(-1)^{q-1}\sum_{i_1,\ldots,i_q} \widetilde{\lambda}_{Z;i_1\cdots i_q} \bar\partial\rho_{i_q}\wedge\cdots\wedge \bar\partial\rho_{i_1}.
    \end{align*}
    Consequently,
    \begin{equation}\label{formula:adjoint connecting representative}
        \alpha_Z:=P_q(a_Z)=-\frac{\bar\partial v_Z}{s_{D_Z}}.
    \end{equation}
    Note that $\alpha=(\alpha_Z)_Z$ represents $\delta_{c'}([\widetilde{w}])$.
    By the definition of $\delta_H$, we have
    \begin{equation}\label{formula:adjoint harmonic projection}
        \delta_Hw
        =\big((-1)^{n-\sigma+q-1}H(\alpha_Z|_{Z\cap X_c})\big)_Z.
    \end{equation}

    On the other hand, $\lambda$ lifts $(a_W)_W$.
    Thus we have
    \begin{equation*}
        \frac{\widetilde{\lambda}_{W;J}}{s_{D_W}}=a_{W;J},
        \quad\text{and}\quad
        \frac{v_W}{s_{D_W}}=(-1)^{n-\sigma+q-1}P_{q-1}(a_W).
    \end{equation*}
    Then we obtain
    \begin{equation}\label{formula:adjoint residue of lift}
        \Res_{W\subset Z}(\frac{v_Z}{s_{D_Z}})
        =\sgn(W,Z)\frac{v_W}{s_{D_W}}
        =\sgn(W,Z)(-1)^{n-\sigma+q-1}P_{q-1}(a_W).
    \end{equation}

    Let $\eta=\eta_{c,\nu}(\Phi)$ be a cutoff function as in Proposition~\ref{prop:residue computation from codim sigma to sodim sigma+1}.
    Applying Proposition~\ref{prop:residue computation from X to D} on each $Z_c:=Z\cap X_c$ and using (\ref{formula:adjoint connecting representative}), we have
    \begin{align*}
        \llangle\eta\alpha_Z,u_Z\rrangle_{Z_c,h|_Z,\omega|_Z}
        &=-\llangle\eta\frac{\bar\partial v_Z}{s_{D_Z}},u_Z\rrangle_{Z_c,h|_Z,\omega|_Z}   \\
        &=2\pi\sum_{\substack{W\subset Z\\ \codim_ZW=1\\ W\subset D_Z}}
        \llangle\eta\Res_{W\subset Z}(\frac{v_Z}{s_{D_Z}}),R_{W\subset Z}u_Z\rrangle_{W_c,h|_W,\omega|_W}.
    \end{align*}
    By summing over $Z$, we obtain
    \begin{equation}\label{formula:adjoint cutoff identity}
        (-1)^{n-\sigma+q-1}\sum_{Z\in\lc^\sigma_X(D)}\llangle\eta\alpha_Z,u_Z\rrangle_{Z_c,h,\omega} 
        =2\pi\sum_{W\in\lc^{\sigma+1}_X(D)}\llangle\eta P_{q-1}(a_W),(R_\sigma u)_W\rrangle_{W_c,h,\omega}.
    \end{equation}

    By Proposition~\ref{prop:Bounded harmonic residue}, $(R_\sigma u)_W$ is harmonic and satisfies
    \begin{equation*}
        (\bar\partial\eta)^*(R_\sigma u)_W=\eta_{c,\nu}'(\Phi)(\bar\partial\Phi|_W)^*(R_\sigma u)_W=0.
    \end{equation*}
    Hence, we have
    \begin{align*}
        \llangle\eta\bar\partial v_{W;(2)},(R_\sigma u)_W\rrangle=\llangle\bar\partial(\eta v_{W;(2)}),(R_\sigma u)_W\rrangle
        -\llangle\bar\partial\eta\wedge v_{W;(2)},(R_\sigma u)_W\rrangle=0.
    \end{align*}
    By (\ref{formula:adjoint representative of w}), this implies
    \begin{equation*}
        \llangle\eta P_{q-1}(a_W),(R_\sigma u)_W\rrangle
        =\llangle\eta w_W,(R_\sigma u)_W\rrangle.
    \end{equation*}
    Thus (\ref{formula:adjoint cutoff identity}) becomes
    \begin{align*}
        (-1)^{n-\sigma+q-1}\sum_Z\llangle\eta_{c,\nu}\alpha_Z,u_Z\rrangle_{Z_c,h|_Z,\omega|_Z}
        =2\pi\sum_W\llangle\eta_{c,\nu}w_W,(R_\sigma u)_W\rrangle_{W_c,h|_W,\omega|_W}.
    \end{align*}
    Then the dominated convergence theorem yields
    \begin{equation*}
        (-1)^{n-\sigma+q-1}\sum_Z\llangle\alpha_Z,u_Z\rrangle_{Z_c,h|_Z,\omega|_Z}
        =2\pi\sum_W\llangle w_W,(R_\sigma u)_W\rrangle_{W_c,h|_W,\omega|_W}.
    \end{equation*}
    By Lemma~\ref{lemma:topo}, there is a locally $L^2$ form $\beta_Z$ such that
    \begin{equation*}
        \alpha_Z-H(\alpha_Z)=\bar\partial\beta_Z.
    \end{equation*}
    As above, since $u_Z$ is harmonic and $(\bar\partial\eta_{c,\nu})^*u_Z=0$, we have
    \begin{equation*}
        \llangle\eta_{c,\nu}(\alpha_Z-H(\alpha_Z)),u_Z\rrangle_{Z_c,h|_Z,\omega|_Z}=0.
    \end{equation*}
    Letting $\nu\to\infty$, we obtain
    \begin{equation*}
        \llangle H(\alpha_Z),u_Z\rrangle_{Z_c,h|_Z,\omega|_Z}
        =\llangle\alpha_Z,u_Z\rrangle_{Z_c,h|_Z,\omega|_Z}.
    \end{equation*}
    Together with (\ref{formula:adjoint harmonic projection}), this yields
    \begin{align*}
        \llangle\delta_Hw,u\rrangle_{\sigma,c}
        &=(-1)^{n-\sigma+q-1}\frac{(2\pi)^\sigma}{(\sigma-1)!}\sum_Z\llangle H(\alpha_Z),u_Z\rrangle_{Z_c,h|_Z,\omega|_Z}    \\
        &=(-1)^{n-\sigma+q-1}\frac{(2\pi)^\sigma}{(\sigma-1)!}\sum_Z\llangle\alpha_Z,u_Z\rrangle_{Z_c,h|_Z,\omega|_Z}   \\
        &=2\pi\frac{(2\pi)^\sigma}{(\sigma-1)!}\sum_W\llangle w_W,(R_\sigma u)_W\rrangle_{W_c,h|_W,\omega|_W}   \\
        &=\max\{1,\sigma\}\llangle w,R_\sigma u\rrangle_{\sigma+1,c}.
    \end{align*}
    This completes the proof.

\end{proof}

We can now prove Theorem~\ref{MainThm1 relative version}.
Let $\pi:X\rightarrow S$ be a proper locally K\"ahler morphism from a complex manifold $X$ to a complex analytic space $S$.
Let $D,F,h,m,s$ satisfy the local assumptions in Theorem~\ref{MainThm1}.
Consider the sheaf morphisms
\begin{align*}
    \tau_\sigma&:R^q\pi_*G_\sigma\longrightarrow R^q\pi_*(A_r/{A_{\sigma-1}}),  \\
    \nu_\sigma&:R^q\pi_*G_\sigma\longrightarrow R^q\pi_*(A_r/{A_{\sigma-1}})\xrightarrow{ \otimes s }R^q\pi_*(A^+_r/{A^+_{\sigma-1}}).
\end{align*}
We prove the following result.
\begin{theorem}\label{thm:Ker nu = Ker tau}
    For $q\geq1$ and $0\leq\sigma\leq r$, one has 
    $$\Ker\,\nu_\sigma=\Ker\,\tau_\sigma.$$
\end{theorem}
\begin{proof}
    It is obvious that $\Ker\,\tau_\sigma\subset\Ker\,\nu_\sigma$.
    Fix a germ $\alpha_y\in(\Ker\,\nu_\sigma)_y$.
    It suffices to prove that $\alpha_y\in(\Ker\,\tau_\sigma)_y$.
    As the problem is local on $S$, we can shrink $S$ to a sufficiently small Stein open neighborhood of $y\in S$ such that $\alpha_y$ is lifted to a section $\alpha\in\Ker\,\nu_\sigma$.
    
    Since $G_\sigma\simeq\bigoplus_{Z\in\lc^\sigma_X(D)}(K_Z\otimes F\otimes\mathcal{I}(h|_Z))$, by Theorem~\ref{thm:structure theorem}, 
    $\alpha$ admits a harmonic representative $u=(u_Z)$ on the smooth lc centers of codimension $\sigma$.
    Choose a finite $c$ with $\pi^{-1}(y)\subset X_c$.
    For every $c'>c$, $u|_{X_{c'}}$ is globally $L^2$ and harmonic.
    In particular, $u|_{X_c}\in\mathcal{H}^q_{\sigma,c}$ is extendible.
    
    Consider the closure of the subspace in Hilbert space $\mathcal{H}^q_{\sigma,c}$
    $$\overline{\delta_H\Gamma_{\sigma+1,c}}\subset\Ker\,\tau_{\sigma,c}.$$
    Then, we decompose $u$ orthogonally as
    $$u|_{X_c}=u^\perp+\mu\in(\delta_H\Gamma_{\sigma+1,c})^\perp\oplus\overline{\delta_H\Gamma_{\sigma+1,c}}.$$
    Thus we have 
    $$\tau_{\sigma,c}[u^\perp]=\tau_{\sigma,c}[u] \quad\text{and}\quad \nu_{\sigma,c}[u^\perp]=0.$$
    Therefore, it suffices to show that $u^\perp=0$.
    By Theorem~\ref{thm:adjoint relation of delta H}, for every $w\in\Gamma_{\sigma+1,c}$,
    $$0=\llangle \delta_Hw,u^\perp \rrangle_{\sigma,c}=\max\{1,\sigma\}\llangle w,R_\sigma u^\perp \rrangle_{\sigma+1,c}.$$
    This means that 
    \begin{equation}\label{formula:R sigma u perb 1}
        R_\sigma u^\perp\in (\overline{\Gamma_{\sigma+1,c}})^\perp.
    \end{equation}
    
    Since $u|_{X_c}$ is extendible, Proposition~\ref{prop:Bounded harmonic residue} implies that 
    $$R_\sigma(u|_{X_c})\in\Gamma_{\sigma+1,c}.$$
    Choose $w_j\in\Gamma_{\sigma+1,c}$ such that $\delta_Hw_j$ converges to $\mu$ in $\mathcal{H}^q_{\sigma,c}$.
    By the definition of $\delta_H$, $\delta_Hw_j$ can extend to a harmonic form on some $X_{c_j}$ with $c_j>c$ and 
    $$R_\sigma\delta_Hw_j\in\Gamma_{\sigma+1,c}.$$
    Since $R_\sigma$ is a bounded map, we have 
    $$R_\sigma\delta_Hw_j\longrightarrow R_\sigma\mu \quad\text{in }\mathcal{H}^{q-1}_{\sigma+1,c}.$$
    This shows that 
    $R_\sigma\mu\in\overline{\Gamma_{\sigma+1,c}}$.
    Therefore, 
    \begin{equation}\label{formula:R sigma u perb 2}
        R_\sigma u^\perp=R_\sigma(u|_{X_c})-R_\sigma\mu\in \overline{\Gamma_{\sigma+1,c}}.
    \end{equation}
    Then by (\ref{formula:R sigma u perb 1}), $R_\sigma u^\perp=0$.
    
    Let $\eta_{c,\nu}=\eta_{c,\nu}(\Phi)$ be smooth cutoff functions on $X_c$ satisfying
    $$0\leq\eta_{c,\nu}\leq 1, \quad \supp\eta_{c,\nu}\Subset X_c, 
    \quad\text{and}\quad \lim_{\nu\to\infty}\eta_{c,\nu}=1 \text{ on }X_c.$$
    Apply Proposition~\ref{prop:residue computation from codim sigma to sodim sigma+1} to $u^\perp$.
    For every $\nu$, we have 
    \begin{align*}
        \sum_{Z\in\lc^\sigma_X(D)}\int_{Z_c}\eta_{c,\nu}|su^\perp_Z|^2_{h^{m+1}}dV_{\omega|_Z}=0.
    \end{align*}
    This implies that $u^\perp_Z=0$ since $s^{-1}(0)$ contains no lc centers of $(X,D)$.
    Thus $u^\perp=0$ and $\tau_\sigma(\alpha)=0$.
    
    This completes the proof of Theorem~\ref{thm:Ker nu = Ker tau}.
    
\end{proof}

We can now prove injectivity theorems.
\begin{theorem}[=Theorem~\ref{MainThm1 relative version}]\label{MainThm1' relative version}
    Let $\pi:X\rightarrow S$ be a proper locally K\"ahler morphism from a complex manifold $X$ to a complex analytic space $S$.
    Let $D,F,h,m,s$ satisfy the local assumptions in Theorem~\ref{MainThm1}.
    Then, the multiplication map induced by the tensor product with $s$ 
    $$ \otimes s: R^q\pi_*(K_X\otimes D\otimes F\otimes\mathcal{I}(h))\longrightarrow
    R^q\pi_*(K_X\otimes D\otimes F^{m+1}\otimes\mathcal{I}(h^{m+1}))$$
    is injective for every $q\geq 0.$
\end{theorem}
\begin{proof}
    For $q = 0$, it is obvious. We therefore assume $q\geq 1$. Consider $\beta_y\in (R^q\pi_*A_r)_y$ satisfying $s\beta_y=0$.
    Note that we have the natural morphism induced by the inclusion
    $$I_{\sigma}:(R^q\pi_*A_\sigma)_y\rightarrow(R^q\pi_*A_r)_y.$$
    We prove that $\beta_y\in\operatorname{Im}I_\sigma$ for each $\sigma$ by descending induction.
    This is true for $\sigma=r$.
    Suppose that $I_\sigma(\alpha_\sigma)=\beta_y$.
    Consider the commutative diagram
    \begin{equation*}
        \begin{tikzcd}
            R^q\pi_*A_\sigma\ar[r,"I_\sigma"]\ar[d,"Q_\sigma"']&
            R^q\pi_*A_r\ar[r,"\otimes s"]\ar[d,"p_{\sigma-1}"] &
            R^q\pi_*A_r^+\ar[d,"p_{\sigma-1}^+"]      \\
            R^q\pi_*G_\sigma\ar[r,"\tau_\sigma"']\ar[rr,bend right=24,"\nu_\sigma"']&
            R^q\pi_*(A_r/A_{\sigma-1})\ar[r,"\otimes s"']&
            R^q\pi_*(A_r^+/A_{\sigma-1}^+).
        \end{tikzcd}
    \end{equation*}
    Here $Q_\sigma,p_{\sigma-1}$ and $p^+_{\sigma-1}$ are induced by quotient maps.
    Since $s\beta_y=0$, we have 
    $$p^+_{\sigma-1}(sI_\sigma(\alpha_\sigma))=0.$$
    This implies that 
    $$\nu_\sigma(Q_\sigma(\alpha_\sigma))=0.$$
    Then by Theorem~\ref{thm:Ker nu = Ker tau}, $\tau_\sigma(Q_\sigma(\alpha_\sigma))=0$, that is, $p_{\sigma-1}(\beta_y)=0$.
    Consider the long exact sequence associated with
    $$0\rightarrow A_{\sigma-1}\rightarrow A_r\rightarrow A_r/{A_{\sigma-1}}\rightarrow 0.$$
    Then we obtain $\beta_y\in\operatorname{Im}I_{\sigma-1}$.
    
    The descending induction gives $\beta_y\in\operatorname{Im}I_{-1}$.
    Since $A_{-1}=0$, we have $\beta_y=0$.
    This shows that $\otimes s$ is injective.
    
\end{proof}

\begin{theorem}[=Theorem~\ref{MainThm1}]\label{MainThm1'}
    Let $X$ be a holomorphically convex K\"ahler manifold of dimension $n$ and
    $D$ a reduced divisor on $X$ with simple normal crossings.
    Suppose that $(F,h)$ is a pseudo-effective line bundle on $X$. 
    
    Let $s$ be a nonzero holomorphic section of $F^m$ for some $m\in\mathbb{N}$ such that $\sup_{K}|s|_{h^m}<+\infty$ for any compact subset $K\subset X$
    and $s^{-1}(0)$ contains no lc centers of the lc pair $(X,D)$.
    
    Assume that for any lc center $Z$, the multiplier ideal sheaves satisfy
    \begin{align*}
        h|_Z\not\equiv+\infty, \quad 
        \mathcal{I}(h^k)\otimes_{\mathcal{O}_X}\mathcal{O}_Z\cong\mathcal{I}(h^k|_Z) \quad \text{for } k=1,m+1, \tag{R1}
    \end{align*}
    where the isomorphism is induced by restriction of functions.
    Then, the multiplication map induced by the tensor product with $s$
    $$ \otimes s: H^q(X, K_X\otimes D\otimes F\otimes\mathcal{I}(h))\longrightarrow
    H^q(X, K_X\otimes D\otimes F^{m+1}\otimes\mathcal{I}(h^{m+1}))$$
    is injective for every $q\geq 0.$
\end{theorem}
\begin{proof}
    Let $\pi:X\rightarrow S$ be the Remmert reduction to a Stein space $S$.
    Then by Theorem~\ref{MainThm1 relative version}, 
    $$\otimes s:R^q\pi_*A_r\rightarrow R^q\pi_*A^+_r$$
    is injective.
    By the isomorphisms 
    $$H^q(X,A_r)\cong H^0(S,R^q\pi_*A_r) \quad\text{and}\quad H^q(X,A^+_r)\cong H^0(S,R^q\pi_*A^+_r),$$
    we know that 
    the multiplication map induced by the tensor product with $s$
    $$ \otimes s: H^q(X, K_X\otimes D\otimes F\otimes\mathcal{I}(h))\longrightarrow
    H^q(X, K_X\otimes D\otimes F^{m+1}\otimes\mathcal{I}(h^{m+1}))$$
    is injective for every $q\geq 0.$
     
\end{proof}

\section{Examples} \label{Sec:Examples}
In this section, we collect some examples, which help us understand our results and conditions in Theorem~\ref{MainThm1}. 

The first example shows that the assumption that $s^{-1}(0)$ contains no lc centers of the lc pair $(X,D)$ cannot be dropped in general.
\begin{example}\label{Example:lc center}
    Let 
    $$\pi:X=\mathbb{F}_2=\mathbb{P}_{\mathbb{P}^1}
    \left(\mathcal{O}_{\mathbb{P}^1}\oplus\mathcal{O}_{\mathbb{P}^1}(2)\right)
    \longrightarrow \mathbb{P}^1$$
    be the second Hirzebruch surface. 
    Let $D\simeq \mathbb{P}^1$ be the negative section, which is the unique irreducible $(-2)$-curve on $X$, and let $F$ denote the class in $\Pic(X)$ of a fiber of $\pi$. 
    Since $X$ and $D$ are smooth, the pair $(X,D)$ is purely log terminal. 
    In particular, $D$ is its unique log canonical center.
    
    We have $\operatorname{Pic}(X)=\mathbb{Z}D\oplus \mathbb{Z}F,$
    with intersection numbers
    $$D^2=-2,\qquad F^2=0,\qquad D\cdot F=1.$$
    Consider the line bundle $L:=\mathcal{O}_X(D+2F).$ We have
    $$L\cdot D=0,\qquad L\cdot F=1,\qquad (L)^2=2.$$
    Thus, $L$ is nef and big, but not ample. 
    The canonical divisor of $X$ is
    $$K_X=-2D-4F.$$
    By base point free theorem, $L$ is semi-ample. 
    Consequently, $L$ admits a smooth Hermitian metric with semi-positive curvature.
    
    Choose two distinct fibers $F_1,F_2\sim F$. 
    Let
    $$\sigma_D\in H^0\bigl(X,\mathcal{O}_X(D)\bigr)\quad\text{and}\quad\sigma_i\in H^0\bigl(X,\mathcal{O}_X(F_i)\bigr),\quad i=1,2$$
    be their canonical sections. 
    Then $s:=\sigma_D\otimes\sigma_1\otimes\sigma_2\in H^0(X,L)$
    satisfies
    $$\operatorname{div}(s)=D+F_1+F_2.$$
    In particular, $D\subset Z(s).$
    Thus the zero locus of $s$ contains the unique log canonical center of $(X,D)$.
    Identifying line bundles with their divisor classes, we obtain
    \begin{align*}
        K_X+D+L&=(-2D-4F)+D+(D+2F)=-2F, \\
        K_X+D+2L&=(-2D-4F)+D+2(D+2F)=D.
    \end{align*}
    Therefore, multiplication by $s$ induces the map
    $$\mu_s: H^1\bigl(X,\mathcal{O}_X(-2F)\bigr)\longrightarrow H^1\bigl(X,\mathcal{O}_X(D)\bigr).$$
    
    We first compute $H^1\bigl(X,\mathcal{O}_X(-2F)\bigr)$. 
    Since 
    $$\mathcal{O}_X(F)\simeq\pi^*\mathcal{O}_{\mathbb{P}^1}(1),\quad\pi_*\mathcal{O}_X\simeq\mathcal{O}_{\mathbb{P}^1}\quad\text{and}\quad R^1\pi_*\mathcal{O}_X=0,$$
    the Leray spectral sequence and the projection formula give
    $$H^1\bigl(X,\mathcal{O}_X(-2F)\bigr)\simeq H^1\bigl(\mathbb{P}^1,\mathcal{O}_{\mathbb{P}^1}(-2)\bigr)\simeq\mathbb{C}.$$
    
    Next, consider the restriction sequence
    $$0\longrightarrow\mathcal{O}_X\longrightarrow\mathcal{O}_X(D)\longrightarrow\mathcal{O}_D(D)\longrightarrow0.$$
    Since $\mathcal{O}_D(D)\simeq N_{D/X}\simeq\mathcal{O}_{\mathbb{P}^1}(-2)$
    and $X$ is a rational surface, we have
    $$H^1(X,\mathcal{O}_X)=H^2(X,\mathcal{O}_X)=0.$$
    It follows that
    $$H^1\bigl(X,\mathcal{O}_X(D)\bigr)\simeq H^1\bigl(D,\mathcal{O}_D(D)\bigr)
    \simeq H^1\bigl(\mathbb{P}^1,\mathcal{O}_{\mathbb{P}^1}(-2)\bigr)
    \simeq\mathbb{C}.$$
    Finally, set $\tau:=\sigma_1\otimes\sigma_2\in H^0\bigl(X,\mathcal{O}_X(2F)\bigr).$
    Since $s=\sigma_D\otimes\tau$, multiplication by $s$ factors at the sheaf level as
    $$\mathcal{O}_X(-2F)\xrightarrow{\ \otimes\tau\ }
    \mathcal{O}_X\xrightarrow{\ \otimes\sigma_D\ }
    \mathcal{O}_X(D).$$
    Consequently, the induced map on first cohomology factors as
    $$H^1\bigl(X,\mathcal{O}_X(-2F)\bigr)\longrightarrow H^1(X,\mathcal{O}_X)\longrightarrow H^1\bigl(X,\mathcal{O}_X(D)\bigr).$$
    Since $H^1(X,\mathcal{O}_X)=0$, the multiplication map on first cohomology is the zero map. 
    On the other hand,
    $$H^1\bigl(X,\mathcal{O}_X(-2F)\bigr)\simeq\mathbb{C}\neq 0.$$
    Hence $\mu_s$ is not injective.
\end{example}

We next examine condition (\ref{Condition: S})
\begin{align*}
    \mathcal{I}(h)=\mathcal{I}(hg_0^{1-\varepsilon}) \text{ for all } \varepsilon\in(0,1). 
\end{align*}

One can easily obtain the following vanishing theorem for lc pairs by Nadel's vanishing theorem.
\begin{theorem} \label{thm:Nadel vanishing}
    Let $X$ be a compact K\"ahler manifold and $D$ a reduced SNC divisor on $X$. Suppose that $(F,h)$ is a big line bundle on $X$. 
    Assume that the condition (\ref{Condition: S}) holds, that is,
    \begin{align*}
        \mathcal{I}(h)=\mathcal{I}(hg_0^{1-\varepsilon}) \text{ for all } \varepsilon\in(0,1), 
    \end{align*}
    where $g_0$ is the metric induced by the canonical section of $D$.
    Then for any $q\geq 1$, 
    $$H^q(X,K_X\otimes D\otimes F\otimes\mathcal{I}(h))=0.$$
\end{theorem}
\begin{proof}
    Let $g$ be a smooth Hermitian metric on the line bundle $\mathcal{O}_X(D)$. Define a new metric $g_\delta:=g^{1-\delta}g_0^\delta$ for some $\delta\in(0,1)$. 
    We have $i\Theta_{D,g_\delta}=(1-\delta)i\Theta_{D,g}$+$\delta i\Theta_{D,g_0}$.
    Thus $(D\otimes F,g_\delta h)$ is a big line bundle if $1-\delta$ is small enough.
    Then by Nadel's vanishing theorem, one has
    $$H^q(X,K_X\otimes D\otimes F\otimes\mathcal{I}(h))=H^q(X,K_X\otimes D\otimes F\otimes\mathcal{I}(h\cdot g_0^\delta))=0.$$
\end{proof}

The second example shows that condition (\ref{Condition: S}) in Theorem~\ref{thm:Nadel vanishing} cannot be dropped in general.

\begin{example}
    Let $\pi:X=\Bl_p\mathbb{P}^2\rightarrow\mathbb{P}^2$ be the blow up of $\mathbb{P}^2$ at some point $p$ and $E$ the exceptional divisor.
    Write $H=\pi^*\mathcal{O}_{\mathbb{P}^2}(1)$.
    Let $l$ be a line in $\mathbb{P}^2$ which does not contain $p$ and $C=\pi^*l$ which is linearly equivalent to $H$.
    Let $D=E+C$ be a reduced simple normal crossings divisor and $L=\mathcal{O}_X(D)=\mathcal{O}_X(H+E)$.
    
    Now we construct a singular metric on $L$.
    Note that $H-\frac{1}{2}E$ is an ample $\mathbb{Q}$-divisor. 
    There is a smooth positive metric $h_{2H-E}$ on line bundle $\mathcal{O}_X(2H-E)$ with $\theta:=i\Theta_{2H-E,h_{2H-E}}>0$.
    Let $h_H$ be the smooth metric on $H$ satisfying $i\Theta_{H,h_H}=\pi^*\omega_{\textup{FS}}$.
    Then one can define a smooth metric on $\mathcal{O}_X(E)$ by $h_E:=h_H^2h_{2H-E}^{-1}$.
    Let $s_E$ (resp. $s_C$) be the canonical section of $E$ (resp. $C$). Denote $s_D=s_Es_C$.
    
    Then we can define metrics on $L$ by 
    $$h_1:=h_Hh_E(|s_E|_{h_E}^2)^{-3/2} \quad \text{and} \quad h:=h_1(|s_D|_{h_1}^2)^{-1/4}.$$
    By the Poincar\'e-Lelong formula, we have
    $$i\Theta_{L,h_1}=i\Theta_{H,h_H}+i\Theta_{E,h_E}+\frac{3}{2}(2\pi[E]-i\Theta_{E,h_E})=\frac{1}{2}\theta+3\pi[E]\geq\frac{1}{2}\theta$$
    and 
    $$i\Theta_{L,h}=i\Theta_{L,h_1}+\frac{1}{4}(2\pi[D]-i\Theta_{L,h_1})=\frac{3}{8}\theta+\frac{11\pi}{4}[E]+\frac{\pi}{2}[C]\geq \frac{3}{8}\theta.$$
    
    As $h$ and $g_0$ have analytic singularities and $D$ has simple normal crossings, it is easy to check that 
    $$\mathcal{I}(hg_0^{2/3})=\mathcal{O}_X(-2E)\neq\mathcal{O}_X(-E)=\mathcal{I}(h),$$
    that is, the big line bundle $(L,h)$ does not satisfy the condition (\ref{Condition: S}).
    
    We finally compute the cohomology groups.
    By the formula $K_X=\mathcal{O}_X(-3H+E)$ and $\mathcal{I}(h)=\mathcal{O}_X(-E)$, we have
    $$K_X\otimes\mathcal{O}_X(D)\otimes L\otimes\mathcal{I}(h)=\mathcal{O}_X(-3H+E+2H+2E-E)=\mathcal{O}_X(-H+2E).$$
    Consider the short exact sequence
    $$0\rightarrow\mathcal{O}_X(-H+E)\rightarrow\mathcal{O}_X(-H+2E)\rightarrow\mathcal{O}_E(-H+2E)\rightarrow 0,$$
    where 
    $\mathcal{O}_E(-H+2E)\cong\mathcal{O}_E(2E)\cong\mathcal{O}_{\mathbb{P}^1}(-2)$.
    We have the corresponding long exact sequence
    \begin{align*}
        H^1(X,\mathcal{O}_X(-H+E))\rightarrow H^1(X,\mathcal{O}_X(-H+2E))&\rightarrow H^1(\mathbb{P}^1,\mathcal{O}_{\mathbb{P}^1}(-2)) \\ &\rightarrow H^2(X,\mathcal{O}_X(-H+E)).
    \end{align*}
    Since $E$ is the exceptional divisor, one has 
    $$R^i\pi_*\mathcal{O}_X(E)=0 \text{ for } i\geq 1 \quad \text{and}\quad \pi_*\mathcal{O}_X(E)=\mathcal{O}_{\mathbb{P}^2}.$$
    By the projection formula, 
    $$\pi_*(\pi^*\mathcal{O}_{\mathbb{P}^2}(-1)\otimes\mathcal{O}_X(E))=\mathcal{O}_{\mathbb{P}^2}(-1)\otimes \pi_*\mathcal{O}_X(E)=\mathcal{O}_{\mathbb{P}^2}(-1).$$
    Therefore, 
    $$H^i(X,\mathcal{O}_X(-H+E))=H^i(\mathbb{P}^2,\mathcal{O}_{\mathbb{P}^2}(-1))=0 \quad \text{for } i=0,1,2.$$
    Hence, we have
    $$H^1(X,\mathcal{O}_X(-H+2E))= H^1(\mathbb{P}^1,\mathcal{O}_{\mathbb{P}^1}(-2))\cong\mathbb{C}.$$
    This implies that
    $$H^1(X,K_X\otimes\mathcal{O}_X(D)\otimes L\otimes\mathcal{I}(h))\neq 0.$$
    
\end{example}

In the proof of Theorem~\ref{MainThm2}, the condition (\ref{Condition: R2}) seems to be a very technical condition.
However, the third example shows that this condition cannot be dropped in general.
\begin{example} \label{Example: R2 necessary}
    Let $\beta:Y=\Bl_p\mathbb{P}^2\rightarrow\mathbb{P}^2$ be the blow up of $\mathbb{P}^2$ at some point $p$ and $E$ the exceptional divisor.
    Write $H=\beta^*\mathcal{O}_{\mathbb{P}^2}(1)$ and $T=H-E$.
    Then $K_Y=\mathcal{O}_Y(-3H+E)$.
    Consider the vector bundle $V=\mathcal{O}_Y\oplus\mathcal{O}_Y(E)$ and the associated projective bundle 
    $$\pi:X=\mathbb{P}(V)\rightarrow Y.$$
    By the correspondence between the quotient line bundles of $V$ and the sections of $\pi$, the quotient $V \rightarrow \mathcal{O}_Y (E) \rightarrow 0$ gives a section $j: Y \rightarrow X$. We have 
    $$j^*\mathcal{O}_{\mathbb{P}(V)}(1) = \mathcal{O}_Y (E),$$
    where $\mathcal{O}_{\mathbb{P}(V)}(1)$ is the tautological line bundle.
    
    Let $e_1 =(1,0)\in H^0(Y,V)$ be a global section of $V$ and $u_1\in H^0(X,\mathcal{O}_{\mathbb{P}(V)}(1))$ the induced section.
    Define $D=\{u_1=0\}$. Then $D\cong Y$. Thus the pair $(X,D)$ is purely log terminal, and its unique log canonical center is $D$.
   
    Let $s_E$ be the canonical section of $\mathcal{O}_Y(E)$ and $e_2 = (0,s_E)$ the section of $V$.
    Let $u_2\in H^0(X,\mathcal{O}_{\mathbb{P}(V)}(1))$ be the induced section of $e_2$. Under the identification \(D\simeq Y\), one has $u_2|_D=s_E$, $\{u_1=u_2=0\}=j(E)\subset D$. In what follows, we identify $D$ with $Y$ via $j$, and
    $j(E)\subset D$ with $E\subset Y$. With this convention, we have $\{u_1=u_2=0\}=E\subset D$.
    
    Consider the singular semi-positive metric $h_1$ on $\mathcal{O}_{\mathbb{P}(V)}(1)$ given by 
    $$h_1=\frac{1}{|u_1|^2+|u_2|^2}.$$
    Let $h_H$ be the smooth semi-positive metric on $H$ induced by the pullback of the positive metric on $\mathcal{O}_{\mathbb{P}^2}(1)$.
    Define 
    $$M=\pi^*H, \quad F=\mathcal{O}_{\mathbb{P}(V)}(1)\otimes \pi^*H \quad \text{and} \quad h=h_1\otimes\pi^*h_H.$$
    Then $$i\Theta_{F,h}\geq 0 \quad \text{and} \quad i\Theta_{F,h}-i\Theta_{M,\pi^*h_H}\geq 0.$$
    By a direct computation, it is easy to see that (cf. \cite{Gua20})
    $$\mathcal{I}(h)=\mathcal{I}(hg_0^{1-\varepsilon})=\mathcal{O}_X \text{ for every } \varepsilon\in(0,1).$$
    On the other hand, we have 
    $$h|_D\not\equiv+\infty \quad \text{and} \quad \mathcal{O}_D\otimes\mathcal{I}(h)=\mathcal{O}_D\neq\mathcal{O}_D(-E)=\mathcal{I}(h|_D).$$
    Therefore, we obtain a pseudo-effective line bundle $(F,h)$ satisfying condition (\ref{Condition: S}) but not condition (\ref{Condition: R2}).
    
    Let $l$ be a line in $\mathbb{P}^2$ containing $p$ and $C=\beta^*l$. 
    This induces a section $$\tau\in H^0(Y,H) \quad \text{with} \quad \textup{div}(\tau)=E+T_0,$$ where $T_0\in|T|$.
    Put $s=\pi^*\tau\in H^0(X,M)$.
    Then $s|_D=\tau\not\equiv 0$, which means that $s^{-1}(0)$ contains no lc center of the plt pair $(X,D)$.
    
    By the formula $$K_X=\mathcal{O}_{\mathbb{P}(V)}(-2)\otimes\pi^*(K_Y\otimes\mathcal{O}_Y(E)),$$
    we obtain 
    $$K_X\otimes\mathcal{O}_X(D)\otimes F\otimes\mathcal{I}(h)=\pi^*\mathcal{O}_Y(-2T),$$
    and
    $$K_X\otimes\mathcal{O}_X(D)\otimes F\otimes\mathcal{I}(h)\otimes M=\pi^*\mathcal{O}_Y(E-T).$$
    Note that $\pi_*\mathcal{O}_X=\mathcal{O}_Y$ and $R^i\pi_*\mathcal{O}_X=0$ for every $i\geq1$.
    Thus, the projection formula implies that 
    $$\pi_*(\pi^*\mathcal{O}_Y(-2T))=\mathcal{O}_Y(-2T)\otimes \pi_*\mathcal{O}_X=\mathcal{O}_Y(-2T).$$
    Then we have the isomorphism 
    $$H^q(X,K_X\otimes\mathcal{O}_X(D)\otimes F\otimes\mathcal{I}(h))\cong H^q(Y,\mathcal{O}_Y(-2T)).$$
    Similarly, we also have 
    $$H^q(X,K_X\otimes\mathcal{O}_X(D)\otimes F\otimes M\otimes\mathcal{I}(h))\cong H^q(Y,\mathcal{O}_Y(E-T)).$$
    Therefore, the map induced by the tensor product with $s$ can be seen as 
    $$H^1(Y,\mathcal{O}_Y(-2T))\xrightarrow{\otimes\tau}H^1(Y,\mathcal{O}_Y(E-T))$$
    when $q=1$.
    By $\textup{div}(\tau)=E+T_0$, the map factors as
    $$H^1(Y,\mathcal{O}_Y(-2T))\xrightarrow{\otimes s_{T_0}}H^1(Y,\mathcal{O}_Y(-T))\xrightarrow{s_E}H^1(Y,\mathcal{O}_Y(E-T)),$$
    where $s_{T_0}$ is the canonical section of $T_0$.
    
    Note that $r:Y=\Bl_p\mathbb{P}^2=\mathbb{P}(\mathcal{O}_{\mathbb{P}^1}\oplus\mathcal{O}_{\mathbb{P}^1}(-1))=\mathbb{F}_1\rightarrow\mathbb{P}^1$
    is the first Hirzebruch surface.
    One can obtain that 
    $$\mathcal{O}_Y(T)=r^*\mathcal{O}_{\mathbb{P}^1}(1).$$
    In this way, we have
    $$H^1(Y,\mathcal{O}_Y(-2T))\cong H^1(\mathbb{P}^1,\mathcal{O}_{\mathbb{P}^1}(-2))\cong\mathbb{C},$$
    and 
    $$H^1(Y,\mathcal{O}_Y(-T))\cong H^1(\mathbb{P}^1,\mathcal{O}_{\mathbb{P}^1}(-1))=0.$$
    This means that the map induced by the tensor product with $s$ is a zero map from $\mathbb{C}$, which cannot be injective.
    
    This shows that condition (\ref{Condition: R2}) cannot in general be omitted from Theorem~\ref{MainThm2}.
    
\end{example}
We next modify the construction above to obtain a counterexample when condition (\ref{Condition: R1}) in Theorem~\ref{MainThm1} is omitted
from Theorem~\ref{MainThm1}.

\begin{example}\label{Example: R1 necessary}
    Retain the notation and setup of Example~\ref{Example: R2 necessary}.
    According to the argument above, $(F,h)$ satisfies the condition (\ref{Condition: S}) but not (\ref{Condition: R1}). 
    By a direct computation, one has $$\mathcal{I}(h^2)=\mathcal{I}_E,$$
    where $\mathcal{I}_E$ is the ideal sheaf associated to the curve $E$.
    
    Put $s=u_2\otimes\pi^*\tau\in H^0(X,F).$
    We have $s|_D=s_E\otimes\tau\not\equiv 0$, which means that $s^{-1}(0)$ contains no lc center of the plt pair $(X,D)$, and $\sup_X|s|_h<+\infty$.
    
    By the argument in Example~\ref{Example: R2 necessary},
    $$H^1(X,K_X\otimes \mathcal{O}_X(D)\otimes F\otimes\mathcal{I}(h))\cong \mathbb{C}.$$
    By a direct computation,
    $$K_X\otimes \mathcal{O}_X(D)\otimes F^2=\mathcal{O}_{\mathbb{P}(V)}(1)\otimes\pi^*\mathcal{O}_Y(E-T).$$
    Since $E=\{u_1=u_2=0\}$ is a complete intersection, we have the Koszul sequence
    $$0\rightarrow\mathcal{O}_{\mathbb{P}(V)}(-2)\rightarrow\mathcal{O}_{\mathbb{P}(V)}(-1)^{\oplus 2}\rightarrow \mathcal{I}_E\rightarrow 0.$$
    Then we obtain the following exact sequence by tensoring $K_X\otimes\mathcal{O}_X(D)\otimes F^2$:
    $$0\rightarrow\mathcal{O}_{\mathbb{P}(V)}(-1)\otimes\pi^*\mathcal{O}_Y(E-T)\rightarrow\pi^*\mathcal{O}_Y(E-T)^{\oplus 2}\rightarrow\mathcal{O}_{\mathbb{P}(V)}(1)\otimes\pi^*\mathcal{O}_Y(E-T)\otimes\mathcal{I}_E\rightarrow 0.$$
    Note that 
    $$R^i\pi_*(\mathcal{O}_{\mathbb{P}(V)}(-1)\otimes\pi^*\mathcal{O}_Y(E-T))=0 \quad \text{ for } i=0,1,$$
    since $\mathcal{O}_{\mathbb{P}(V)}(-1)|_{\pi^{-1}(y)} \cong \mathcal{O}_{\mathbb{P}^1}(-1)$ for every $y \in Y$.
    Therefore, 
    $$H^1(X,K_X\otimes\mathcal{O}_X(D)\otimes F^2\otimes\mathcal{I}(h^2))\cong H^1(Y,\mathcal{O}_Y(E-T))^{\oplus 2}.$$
    Then the map induced by the tensor product with $s$ can be seen as 
    $$H^1(Y,\mathcal{O}_Y(-2T))\rightarrow H^1(Y,\mathcal{O}_Y(E-T))^{\oplus 2}, \quad \alpha\mapsto(0,\tau\alpha)$$
    when $q=1$. 
    By $\textup{div}(\tau)=E+T_0$, the map induced by the tensor product with $\tau$ factors as
    $$H^1(Y,\mathcal{O}_Y(-2T))\xrightarrow{\ \otimes s_{T_0}\ }H^1(Y,\mathcal{O}_Y(-T))\xrightarrow{\ \otimes s_E\ }H^1(Y,\mathcal{O}_Y(E-T)),$$
    where $s_{T_0}$ is the canonical section of $T_0$.
    By the computation in Example~\ref{Example: R2 necessary}, we know that 
    $$\tau\alpha=0 \quad \text{ for all } \alpha\in H^1(Y,\mathcal{O}_Y(-2T))$$
    This means that the map induced by the tensor product with $s$ is a zero map from $\mathbb{C}$, which cannot be injective.
    
    This shows that condition (\ref{Condition: R1}) in Theorem~\ref{MainThm1} cannot be dropped in general.
    This gives a negative answer to Question~1.3 of Cao and P\u{a}un \cite{CP23}.
\end{example}


\begin{thebibliography}{99}
    
    \bibitem{BS76} Constantin B\u{a}nic\u{a} and Octavian St\u{a}n\u{a}\c{s}il\u{a}, \textit{Algebraic methods in the global theory of complex spaces}, Academiei, Bucharest; John Wiley \& Sons, London-New York-Sydney, 1976.
    
    \bibitem{CDM17} Junyan Cao, Jean-Pierre Demailly, and Shin-ichi Matsumura, \textit{A general extension theorem for cohomology classes on non reduced analytic subspaces}, Sci. China Math. {\bf 60} (2017), no. 6, 949--962.
    
    \bibitem {CP23} Junyan Cao and Mihai P\u{a}un, \textit{$\partial\bar\partial$-lemmas and a conjecture of O. Fujino}, Preprint, arXiv:2303.16239 (2023).
    
    \bibitem{CC23} Tsz On Mario Chan and Young-Jun Choi, \textit{On an injectivity theorem for log-canonical pairs with analytic adjoint ideal sheaves}, Trans. Amer. Math. Soc. {\bf 376} (2023), no. 12, 8337--8381.
    
    \bibitem{CCM23} Tsz On Mario Chan, Young-Jun Choi, and Shin-ichi Matsumura, \textit{An injectivity theorem on snc compact K\"ahler spaces: an application of the theory of harmonic integrals on log-canonical centers via adjoint ideal sheaves}, Preprint, arXiv:2307.12025 (2023).
    
    \bibitem{CCM24} Tsz On Mario Chan, Young-Jun Choi, and Shin-ichi Matsumura, \textit{Injectivity theorems for higher direct images under proper K\"ahler morphisms on snc spaces}, Preprint, arXiv:2409.14100v2 (2026). To appear in Ann. Inst. Fourier.
    
    \bibitem{Dem82} Jean-Pierre Demailly, \textit{Estimations  $L^2$  pour l'op\'erateur  $\bar\partial$  d'un fibr\'e vectoriel holomorphe semi-positif au-dessus d'une vari\'et\'e k\"ahl\'erienne compl\`ete}, Ann. Sci. \'Ecole Norm. Sup. (4) {\bf 15} (1982), no. 3, 457--511.

    \bibitem{Dem00} Jean-Pierre Demailly, \textit{On the Ohsawa-Takegoshi-Manivel $L^2$ extension theorem}, in {\it Complex analysis and geometry (Paris, 1997)}, 47--82, Progr. Math., 188, Birkh\"auser, Basel, 2000.
    
    \bibitem{DemSmall} Jean-Pierre Demailly, \textit{Analytic methods in algebraic geometry}, Surveys of Modern Mathematics {\bf 1}, International Press, Somerville, MA; Higher Education Press, Beijing, 2012.
    
    \bibitem{DemBig} Jean-Pierre Demailly, \textit{Complex analytic and differential geometry}, available at \url{https://www-fourier.univ-grenoble-alpes.fr/~demailly/manuscripts/agbook.pdf}.
    
    \bibitem{DPS01} Jean-Pierre Demailly, Thomas Peternell, and Michael Schneider, \textit{Pseudo-effective line bundles on compact K\"{a}hler manifolds}, Internat. J. Math. {\bf 12} (2001), no. 6, 689--741.
    
    \bibitem{Eno93} Ichiro Enoki, \textit{Kawamata-Viehweg vanishing theorem for compact K\"{a}hler manifolds},  Einstein metrics and Yang-Mills connections (Sanda, 1990), Lecture Notes in Pure and Appl. Math. {\bf 145}, Dekker, New York, 1993, 59--68.
    
    \bibitem{FN80} John Erik Forn\ae ss and Raghavan Narasimhan, \textit{The Levi problem on complex spaces with singularities}, Math. Ann. {\bf 248} (1980), no.~1, 47--72.
    
    \bibitem{Fuj12} Osamu Fujino, \textit{A transcendental approach to Koll\'{a}r's injectivity theorem}, Osaka J. Math. {\bf 49} (2012), no. 3, 833--852.
    
    \bibitem{Fuj13} Osamu Fujino, \textit{A transcendental approach to Koll\'{a}r's injectivity theorem II}, J. Reine Angew. Math. {\bf 681} (2013), 149--174.
    
    \bibitem{Fuj17} Osamu Fujino, \textit{On semipositivity, injectivity and vanishing theorems}, Adv. Lect. Math. (ALM), 39, International Press, Somerville, MA, 2017, 245--282.
    
    \bibitem{FM21} Osamu Fujino and Shin-ichi Matsumura, \textit{Injectivity theorem for pseudo-effective line bundles and its applications}, Trans. Amer. Math. Soc. Ser. B {\bf 8} (2021), 849--884.

    \bibitem{GM17} Yoshinori Gongyo and Shin-ichi Matsumura, \textit{Versions of injectivity and extension theorems}, Ann. Sci. \'Ec. Norm. Sup\'er. (4) {\bf 50} (2017), no.~2, 479--502.
    
    \bibitem{GR:Coh} Hans Grauert and Reinhold Remmert, \textit{Coherent analytic sheaves}, Grundlehren Math. Wiss., 265 [Fundamental Principles of Mathematical Sciences], Springer-Verlag, Berlin, 1984.
    
    \bibitem{GR:Stein} Hans Grauert and Reinhold Remmert, \textit{Theory of Stein spaces}, Classics Math. Springer-Verlag, Berlin, 2004.
    
    \bibitem{GHbook} Phillip Griffiths and Joseph Harris, \textit{Principles of algebraic geometry}, Pure and Applied Mathematics, Wiley-Intersci., New York, 1978.
    
    \bibitem{Gua20} Qi'an Guan, \textit{Decreasing equisingular approximations with analytic singularities}, J. Geom. Anal. {\bf 30} (2020), no.~1, 484--492.
    
    \bibitem{GZ15-a} Qi'an Guan and Xiangyu Zhou, \textit{A proof of Demailly's strong openness conjecture}, Ann. of Math. (2) {\bf 182} (2015), no. 2, 605--616.
    
    \bibitem{GZ15-b} Qi'an Guan and Xiangyu Zhou, \textit{A solution of an $L^2$ extension problem with an optimal estimate and applications}, Ann. of Math. (2) {\bf 181} (2015), no.~3, 1139--1208.
    
    \bibitem{GZ20} Qi'an Guan and Xiangyu Zhou, \textit{Restriction formula and subadditivity property related to multiplier ideal sheaves}, J. Reine Angew. Math. {\bf 769} (2020), 1--33.
    
    
    \bibitem{Kol86-a} J\'anos Koll\'ar, \textit{Higher direct images of dualizing sheaves. I}, Ann. of Math. (2) {\bf 123} (1986), no. 1, 11--42.
    
    \bibitem{Kol86-b} J\'anos Koll\'ar, \textit{Higher direct images of dualizing sheaves. II}, Ann. of Math. (2) {\bf 124} (1986), no. 1, 171--202.
    
    \bibitem{Kol13} J\'anos Koll\'ar, \textit{Singularities of the minimal model program}, Cambridge Tracts in Mathematics, 200, Cambridge Univ. Press, Cambridge, 2013.
    
    \bibitem{LXYZ26} Zhuo Liu, Bo Xiao, Hui Yang, and Xiangyu Zhou, \textit{Multiplier submodule sheaves, $L^2$ extension and a problem of Lempert}, J. Reine Angew. Math. {\bf 833} (2026), 111--157.
    
    \bibitem{LQ25} Zhuo Liu and Chenghao Qing, \textit{Extension of cohomology classes for vector bundles with singular Hermitian metrics}, Nagoya Math. J. {\bf 259} (2025), 562--580.
    
    \bibitem{Mat18} Shin-ichi Matsumura, \textit{An injectivity theorem with multiplier ideal sheaves of singular metrics with transcendental singularities}, J. Algebraic Geom. {\bf 27} (2018), no. 2, 305--337.
    
    \bibitem{Mat19} Shin-ichi Matsumura, \textit{A transcendental approach to injectivity theorem for log canonical pairs}, Ann. Sc. Norm. Super. Pisa Cl. Sci. (5) {\bf 19} (2019), no. 1, 311--334.
    
    \bibitem{Mat22} Shin-ichi Matsumura, \textit{Injectivity theorems with multiplier ideal sheaves for higher direct images under K\"ahler morphisms}, Algebr. Geom. {\bf 9} (2022), no. 2, 122--158.
    
    \bibitem{MZ19} Xiankui Meng and Xiangyu Zhou, \textit{Pseudo-effective line bundles over holomorphically convex manifolds}, J. Algebraic Geom. {\bf 28} (2019), no. 1, 169--200.
    
    \bibitem{Nad90} Alan Michael Nadel, \textit{Multiplier ideal sheaves and K\"ahler-Einstein metrics of positive scalar curvature}, Ann. of Math. (2) {\bf 132} (1990), no. 3, 549--596.
    
    \bibitem{Nar62} Raghavan Narasimhan, \textit{The Levi problem for complex spaces. II}, Math. Ann. {\bf 146} (1962), 195--216. 
    
    \bibitem{Ohs05} Takeo Ohsawa, \textit{On a curvature condition that implies a cohomology injectivity theorem of Koll\'{a}r-Skoda type}, Publ. Res. Inst. Math. Sci. {\bf 41} (2005), no. 3, 565--577.
    
    \bibitem{Pri71} David Prill, \textit{The divisor class groups of some rings of holomorphic functions}, Math. Z. {\bf 121} (1971), 58--80.
    
    \bibitem{QZ26} Chenghao Qing and Xiangyu Zhou, \textit{Structure theorem, injectivity theorem and vanishing theorem for the cohomology groups of pseudo-effective line bundles}, J. Algebraic Geom. {\bf 35} (2026), no.~2, 369--408.
    
    \bibitem{Tak95} Kensh\={o} Takegoshi, \textit{Higher direct images of canonical sheaves tensorized with semi-positive vector bundles by proper K\"{a}hler morphisms}, Math. Ann. {\bf 303} (1995), no. 3, 389--416.
    
    \bibitem{Tak97} Kensh\={o} Takegoshi, \textit{On cohomology groups of nef line bundles tensorized with multiplier ideal sheaves on compact K\"{a}hler manifolds}, Osaka J. Math. {\bf 34} (1997), no. 4, 783--802.

    \bibitem{ZZ18} Xiangyu Zhou and Langfeng Zhu, \textit{An optimal $L^2$ extension theorem on weakly pseudoconvex K\"ahler manifolds}, J. Differential Geom. {\bf 110} (2018), no.~1, 135--186.

    \bibitem{ZZ20} Xiangyu Zhou and Langfeng Zhu, \textit{Siu's lemma, optimal $L^2$ extension and applications to twisted pluricanonical sheaves}, Math. Ann. {\bf 377} (2020), no.~1-2, 675--722. 
    
    \bibitem{ZZ22} Xiangyu Zhou and Langfeng Zhu, \textit{Extension of cohomology classes and holomorphic sections defined on subvarieties}, J. Algebraic Geom. {\bf 31} (2022), no. 1, 137--179.
    
    \bibitem{ZGZ12} Langfeng Zhu, Qi'an Guan, and Xiangyu Zhou, \textit{On the Ohsawa-Takegoshi $L^2$ extension theorem and the Bochner-Kodaira identity with non-smooth twist factor}, J. Math. Pures Appl. (9) {\bf 97} (2012), no.~6, 579--601.
    
    
\end{thebibliography}
\end{document}